\documentclass[11pt]{article}
\usepackage[margin=1.1in]{geometry}
\usepackage{amsmath,amssymb,amsthm,mathtools}
\usepackage{enumitem}
\usepackage[hidelinks]{hyperref}
\usepackage{graphicx}
\usepackage{array}
\usepackage{xcolor}

\newtheorem{theorem}{Theorem}[section]
\newtheorem{proposition}[theorem]{Proposition}
\newtheorem{lemma}[theorem]{Lemma}
\newtheorem{corollary}[theorem]{Corollary}
\theoremstyle{definition}
\newtheorem{definition}[theorem]{Definition}
\newtheorem{remark}[theorem]{Remark}

\newcommand{\R}{\mathbb R}
\newcommand{\K}{\mathcal K}
\newcommand{\HH}{\mathbb H}
\newcommand{\LL}{\mathcal L}
\newcommand{\dist}{\operatorname{dist}}
\newcommand{\rank}{\operatorname{rank}}
\DeclareMathOperator{\diag}{diag}
\newcommand{\U}{\mathbf U}
\newcommand{\dd}{\,\mathrm d}
\newcommand{\off}{\operatorname{off}}
\newcommand{\red}{\operatorname{red}}

\title{Convex integration solutions to the $p$-system with one entropy}
\author{Andrew Lorent \and Guanying Peng}
\date{December 29, 2026}

\begin{document}
\maketitle

\begin{abstract}
We study the differential inclusion $D\psi\in\K_a\subset\R^{3\times2}$ of Kirchheim, M\"uller
and \v Sver\'ak \cite{KMS}, whose solutions are the bounded weak solutions of the Lagrangian $p$-system
that conserve energy. In the strictly hyperbolic and genuinely nonlinear case, we show that the rank-one convex hull of $\K_a$ is highly nontrivial: near every point at which $a$ is not locally of $\gamma=3$ type, i.e. $a(v)=C(v-c)^{-3}+d$ with constants $C<0$, $c$ and $d$, it has nonempty interior in the five-dimensional linear space containing $\K_a$. For $a$ of $\gamma=3$ type it has empty interior there; after a change to Eulerian variables, it has nonempty interior relative to a lower-dimensional subspace.  Following the classical method of M\"uller
and \v Sver\'ak \cite{MS99}, this leads to the construction of convex integration solutions of the $p$-system with affine boundary conditions that conserve energy. As a consequence, in nondegenerate cases there are Riemann data with infinitely many solutions that conserve energy,
and infinitely many that dissipate it.
\end{abstract}

\section{Introduction}\label{sec:intro}

The theory of entropy solutions has achieved great success for scalar conservation laws, but is underdeveloped for systems of conservation laws. The following simple system
\begin{equation}\label{eq:intro-system}
	\begin{cases}
		v_t-u_x=0,\\
		u_t-a(v)_x=0,
	\end{cases}
\end{equation}
where $I\subset\R$ is an open interval, $a:I\to\R$ is a given sufficiently regular function and $u:\R^2\to\R$, $v:\R^2\to I$, functions of $(t,x)$, are the unknowns, has received significant attention \cite{DiP85,KMS} and served as a model problem to understand the scope of entropy conditions for general systems of conservation laws. Note that the system \eqref{eq:intro-system} coincides with the classical $p$-system by identifying $a=-p$ for a function $p$.

The study of the system \eqref{eq:intro-system} has its origins in the classical paper of DiPerna \cite{DiP85}. In that work, DiPerna considered the case 
\begin{equation}\label{eq:intro-a}
	a'(v)>0, \qquad a''(v)>0\qquad(v\in I),
\end{equation}
i.e. the system \eqref{eq:intro-system} is strictly hyperbolic and genuinely nonlinear, and introduced a natural physical entropy and entropy flux pair
\begin{equation}\label{eq:intro-entropy}
	\eta(u,v)=\frac12u^2+F(v),\qquad
	q(u,v)=u a(v),\qquad F'(v)=a(v),
\end{equation}
together with a dual pair. Among other things, he proved local existence of solutions to \eqref{eq:intro-system} satisfying these two entropy conditions using the compensated compactness method. This raises the question of what compactness
can be obtained from the physical entropy alone. Indeed, many physical systems admit only one entropy and entropy flux pair. Hence understanding this question and related ones will shed light on a large class of problems.

Kirchheim, M\"uller
and \v{S}ver\'ak proposed a geometric approach to the above mentioned question in
\cite[\S7]{KMS}. Replacing the entropy inequality by
equality leads, locally, to the differential inclusion for a potential $\psi:\Omega\subset\R^2\to\R^3$
\begin{equation}\label{eq:intro-inclusion}
	D\psi=(\partial_t\psi,\partial_x\psi)\in \K_a\subset\R^{3\times 2},
\end{equation}
where
\begin{equation}\label{eq:intro-Ka}
	\K_a=\left\{
	X(u,v)=
	\begin{pmatrix}
		a(v)&u\\
		u&v\\
		u a(v)&\frac12u^2+F(v)
	\end{pmatrix}:u\in\R,\ v\in I
	\right\},
\end{equation}
with $F$ a primitive of $a$ as in \eqref{eq:intro-entropy}.
Indeed, if $\psi:\Omega\subset\R^2\to\R^3$ is Lipschitz and $D\psi\in\K_a$ a.e., writing $D\psi=X(u,v)$, equality of mixed derivatives of
$\psi_2,\psi_1,\psi_3$ gives, in $\mathcal D'(\Omega)$,
\begin{equation}\label{eq:psystem}
v_t=u_x,\qquad u_t=a(v)_x,\qquad
\big(\tfrac12u^2+F(v)\big)_t=\big(u\,a(v)\big)_x .
\end{equation}
This is the system \eqref{eq:intro-system} together with
the entropy equality for its mechanical energy. Conversely, bounded weak solutions of
\eqref{eq:psystem} on simply connected domains, with the values of $v$ in a compact subset of $I$,
arise in this way, with $\psi$ locally Lipschitz. Kirchheim, M\"uller and \v Sver\'ak~\cite[\S7]{KMS} proposed to study
compactness properties of $L^\infty$ solutions of \eqref{eq:psystem} through the
geometry of $\K_a$ under the assumptions \eqref{eq:intro-a}. They asked, among other things, whether the local
rank-one convex hull of $\K_a$ and the local class of laminates are trivial (their
properties (P1), (P2)). For a point $X(u_*,v_*)$ of $\K_a$ ($u_*\in\R$, $v_*\in I$) we use them in the following local form. 
\begin{itemize}
	\item (P1): there is a neighborhood $\mathcal N$ of $X(u_*,v_*)$ in $\R^{3\times2}$ such that every compact $K\subset\K_a\cap\mathcal N$ equals its rank-one convex hull, the set of $Y\in\R^{3\times2}$ with $f(Y)\le\max_{K}f$ for every rank-one convex $f$ (Definition~\ref{def:laminates}). 
	\item (P2): there is a neighborhood $\mathcal N$ of $X(u_*,v_*)$ in $\R^{3\times2}$ such that every laminate (Definition~\ref{def:laminates}) supported in a compact subset of $\K_a\cap\mathcal N$ is a Dirac mass. 
\end{itemize}
They note that (P1), (P2) hold near a smooth set whose tangent spaces contain no rank-one directions; the tangent spaces of $\K_a$ contain two (the
characteristic directions), and they speculate that some natural ``higher order'' condition might imply (P1), (P2) and related properties~\cite[\S7]{KMS}. We show that there is no such condition on $a$: for every $a\in C^3(I)$ with $a'(v)>0$ for $v\in I$, (P1) and (P2) fail at every point of $\K_a$. Let $\Delta$ be the quantity of \eqref{eq:Delta}. If every neighborhood of $v_*$ contains a point
with $\Delta\ne0$, this is part of Theorem~\ref{thm:hulls}. When $\Delta\equiv0$ near $v_*$, $a$ is affine or of $\gamma=3$ type \eqref{eq:gamma3} there (Lemma~\ref{lem:degenerate}); then (P1) and (P2) fail as well (Remark~\ref{rmk:P12}), but the local hull has empty
interior in $\HH$ (see \eqref{eq:H}) (Remark~\ref{rem:nointerior}). Non-triviality of the hull is an obstruction to compactness and is necessary for classical convex integration methods, and
a strong enough form of it is sufficient for the latter. We refer the reader to \cite{KMS} for more details on these aspects.

The known results are exclusions of the usual sources of non-triviality. For $a$ satisfying \eqref{eq:intro-a}:
\begin{itemize}
\item $\K_a$ has no rank-one connections~\cite[Prop.~4]{LP20} and no $T_4$ configurations~\cite{LP20}, and no
$T_5$ configurations~\cite{JT};
\item there are no $T_4$ configurations under the Liu entropy condition~\cite{KSz};
\item there are no $T_N$ configurations for any $N$~\cite[Thm.~10.1, stated for the $p$-system with $p$ defined on $(0,\infty)$ and $p''>0$; as a $T_N$ configuration involves only finitely many values of $v$, the case of an interval $I$ follows by translating $v$ and extending $a$ from a compact subinterval, and the case $a''>0$ by
Lemma~\ref{lem:sym}(b)]{Kr}, and no
embedded (Iqbal-type) $T_\infty$ configurations for genuinely nonlinear
systems~\cite[Thm.~11.1]{Kr}.
\end{itemize}
We again refer the reader to \cite{KMS} for detailed information about $T_N$ configurations and their significance in classical convex integration constructions. On the other hand:
\begin{itemize}
\item the polyconvex hull of $\K_a$, which contains its rank-one convex hull, is highly nontrivial~\cite{LP19};
\item Krupa~\cite{Kr} found a function $a$ (again stated for the $p$-system) with {$a''(v)$} changing sign for which $\K_a$ contains
$T_6$ configurations and convex integration applies;
\item near an inflection point of $a$ the set $\K_a$ has rank-one connections, and simple
laminates already give non-uniqueness~\cite[Prop.~4, Remark~2]{LP20}.
\end{itemize}

That a rank-one convex hull can be nontrivial without rank-one connections and without $T_N$
configurations is known in general~\cite[\S3.6]{KMS}. Examples are a six-point set in
$\R^{3\times2}$~\cite[Prop.~22]{KMS}, and laminates of infinite order supported on three
segments~\cite[Prop.~26]{KMS} and on a Lipschitz curve~\cite[Example~24]{KMS}. Another set without rank-one
connections that supports a laminate of infinite order is the evolute of a suitable closed curve with rank-one tangents~\cite{Iq}. In $\R^{2\times2}$ a compact set
without rank-one connections and without $T_4$ configurations has a trivial hull~\cite{Sz05}. All of these are statements about hulls,
and none is followed by a construction of solutions of the inclusion. Laminates and their
relation to rank-one convex hulls go back to Pedregal~\cite{Pe}. For convex integration via
in-approximations see~\cite{MS99,MS03,Ki,FSz,Kim,ST}, and for background on the $p$-system
see~\cite{Da}.

For other $2\times2$ systems in one space dimension, Chen, Vasseur and Yu~\cite{CVY} construct non-unique continuous weak
solutions by a convex integration scheme in the style of De Lellis and Sz\'ekelyhidi; these solutions have no shocks, so they satisfy the Liu entropy condition trivially, and no entropy inequality is imposed. Their
hypothesis forces the quadratic part of the flux at the given state to have a two-dimensional range~\cite[Lemma~2.1]{CVY}. So it
fails at every state of the $p$-system, whose first equation is linear.

The main results of this paper establish non-triviality of the rank-one convex hull of $\K_a$ and convex integration solutions to the differential inclusion \eqref{eq:intro-inclusion} (see Theorems~\ref{thm:hulls} and \ref{thm:main}). In the authors' opinion the results of this paper come from the application of the classical
methods of Kirchheim, M\"uller and \v Sver\'ak (building on earlier work and ideas of
Pedregal~\cite{Pe}, Kinderlehrer~\cite{KP91,KP94}, Ball~\cite{Ba90} and Tartar~\cite{Ta79}),
specifically those of~\cite{KMS} and the earlier
results~\cite{MS03,MS96,MS99,Pe}. The
question asked in~\cite[\S7]{KMS} was motivated by compactness; it also bears on whether convex integration
results can be established for $\K_a$, and this has been open for a while.  However,
the majority of the methods needed to establish such a result are in~\cite{KMS}, and it is only due to
the recent powerful developments in the application of AI to mathematics that the somewhat delicate
calculations required could be completed (see \S\ref{sec:ai}).

\subsection{Main results}

Our main result establishes convex integration solutions to the differential inclusion \eqref{eq:intro-inclusion} subject to affine boundary conditions. Although significant interest has been devoted to understanding the system under the assumptions \eqref{eq:intro-a}, in particular, under the strict convexity assumption on $a$, we present our result in full generality to cover the linear case without much extra effort. Note that $\K_a$ lies in the five-dimensional subspace
\begin{equation}\label{eq:H}
	\HH=\{N\in\R^{3\times2}:N_{12}=N_{21}\}.
\end{equation}

We write the points of $\R^2$ as $(t,x)$, the independent variables of \eqref{eq:intro-system}, and $\partial_1=\partial_t$, $\partial_2=\partial_x$. For a map $\psi$ from an open subset of $\R^2$ to $\R^3$, $D\psi$ denotes its derivative (pointwise where it exists, or in the sense of distributions), the $3\times2$ matrix with entries $(D\psi)_{ij}=\partial_j\psi_i$ for $i=1,2,3$ and $j=1,2$; its rows are the gradients of $\psi_1,\psi_2,\psi_3$. For $N\in\R^{3\times2}$, $N(t,x)^{\mathsf T}\in\R^3$ denotes the product of $N$ with the column vector $(t,x)^{\mathsf T}$; so $(t,x)\mapsto N(t,x)^{\mathsf T}$ is the linear map with derivative $N$.

\begin{theorem}[exact solutions]\label{thm:main}
Let $I\subset \R$ be an open interval and let $a\in C^3(I)$ with $a'(v)>0$ for $v\in I$. Further, let $u_*\in\R$ and $v_*\in I$, and, recalling \eqref{eq:intro-Ka}, put $X_*=X(u_*,v_*)$.
\begin{enumerate}[label=(\alph*)]
\item If $a$ is not affine on any neighborhood of $v_*$, then for every $\varepsilon>0$
there exists $X_0\in\HH\setminus\K_a$ with $|X_0-X_*|<\varepsilon$ such
that the following holds. For every nonempty bounded open $\Omega\subset\R^2$ there is a non-affine Lipschitz map
$\psi:\overline\Omega\to\R^3$ with
\begin{equation*}
D\psi\in\K_a\cap B_\varepsilon(X_*)\ \text{ a.e.},\qquad \psi=X_0(t,x)^{\mathsf T}\ \text{ on }\partial\Omega .
\end{equation*}
\item If $a$ is affine on a neighborhood of $v_*$, then there exists $\varepsilon_0>0$ with the
following property. Let $\Omega$ be nonempty, bounded and open, $X_0\in\R^{3\times2}$, and let
$\psi:\overline\Omega\to\R^3$ be Lipschitz with $D\psi\in\K_a\cap B_{\varepsilon_0}(X_*)$ a.e.\ and
$\psi=X_0(t,x)^{\mathsf T}$ on $\partial\Omega$. Then
$\psi$ is affine and $X_0\in\K_a$.
\end{enumerate}
\end{theorem}

The assumption $a\in C^3$ is what is needed to define the quantity $\Delta$ of \eqref{eq:Delta} below, on which the proof rests.  Without boundary conditions in part (b) there are many non-affine solutions, for instance simple waves, on which one Riemann invariant $u-\sqrt{p_1}\,v$ (where $a(v)=p_1v+p_0$ near $v_*$) is constant; so the rigidity comes from the affine boundary data.

It is well known that through an Eulerian--Lagrangian transformation one can transform the isentropic Euler system
\begin{equation}\label{eq:intro-Euler}
	\begin{cases}
		\rho_t+(\rho u)_x=0,\\
		(\rho u)_t+[\rho u^2+P(\rho)]_x=0,
	\end{cases}
\end{equation}
for the density $\rho>0$ and the velocity $u$, with the pressure law $P$, to the system \eqref{eq:intro-system}, where $v=1/\rho$ is the specific volume and $a(v)=-P(v^{-1})$; the same transformation changes a natural entropy and entropy flux pair for the isentropic Euler system to one in the form of \eqref{eq:intro-entropy}; see e.g. \cite[\S 3.3]{KSz} for more details. Among various pressure laws $P$, the one $P(\rho) = \kappa_\gamma\rho^\gamma$ for a constant $\kappa_\gamma>0$ and for $\gamma>1$ (the \emph{$\gamma$-law gas}, for which $a(v)=-\kappa_\gamma v^{-\gamma}$) describes the rectilinear isentropic flow of an ideal gas (see \cite[p. 230]{Da}) and has received significant attention.

The convex integration solutions produced in part (a) translate to bounded non-constant weak solutions of \eqref{eq:psystem} with energy \emph{equality}
and affine boundary potentials near every $X(u_*,v_*)$ such that $a$ is not affine near
$v_*$; for instance at every $X(u_*,v_*)$ for $a=e^v$ and for every $\gamma$-law gas with
$\gamma>1$ (see \eqref{eq:intro-Euler}). When $a''(v_*)\ne0$ and $\varepsilon$ is small, these solutions violate the entropy equality of the dual entropy pair of DiPerna~\cite{DiP85} recalled below (Corollary~\ref{cor:muL}). So they do not satisfy the entropy inequalities of all entropies that are convex near $(u_*,v_*)$: for a small constant $\tau>0$, the two entropies $\frac12u^2+F(v)\pm\tau uv$ are convex near $(u_*,v_*)$, where $(u,v)$ takes its values, and, as the energy is conserved, their entropy productions are $\pm\tau\mu_L$, where $\mu_L\ne0$ is the entropy production of the dual pair; so at least one of these two entropy inequalities is violated. Whether one of them can hold is open.

Keep $a''(v_*)\ne 0$ and $\varepsilon$ small. Then the state $(u,v)$ of these solutions is not in $\mathrm{BV}_{\mathrm{loc}}(\Omega)$; in particular $\partial_tu$ and $\partial_xu$ are not both bounded from one side in $\mathcal D'(\Omega)$, and neither are the $x$-derivatives of the two Riemann invariants $u\pm\int\sqrt{a'}\dd v$ (Remark~\ref{rem:noBV}).  Compare the $p$-Laplace equation, where one-sided bounds on all partial derivatives of a very weak solution give finite energy and a staircase laminate shows that a bound on one of them does not~\cite{CT}.  There the solutions fail to be regular by concentration of an unbounded gradient; here they fail by oscillation of a bounded one.

The main new ingredient behind the proof of Theorem~\ref{thm:main}(a) involves the construction of in-approximations of the set $\K_a$. Theorem \ref{thm:main}(a) has a degenerate case corresponding to the $\gamma$-law gas for $\gamma=3$, i.e. $a(v) = -\kappa_\gamma v^{-3}$. More generally, we say a function $a$ is \emph{of $\gamma=3$ type} on an interval $I$ if
\begin{equation}\label{eq:gamma3}
	a(v)=C(v-c)^{-3}+d\qquad \text{on }I, 
\end{equation}
with $C<0$ and $c\notin I$.
There are thus three cases: $a$ is affine near $v_*$, $a$ is of $\gamma=3$ type near $v_*$, and all other cases. To provide a geometric distinction among these three cases, we define a \emph{polyaffine} function on $\R^{3\times2}$ to be  one that is in the form of a constant plus a linear function plus a linear combination of $2\times2$ minors. The above mentioned three
cases differ in the polyaffine functions that are constant on $\K_a$ near $X_*$:
\begin{itemize}
\item if $a(v)=p_1v+p_0$ near $v_*$, an affine function that is nonconstant on $\HH$, namely $N\mapsto N_{11}-p_1N_{22}$, is constant on $\K_a$ near $X_*$;
\item if $a$ is of $\gamma=3$ type near $v_*$, a quadratic polyaffine function is constant on $\K_a$ near $X_*$
(Remark~\ref{rem:nointerior}), so the barycenters of laminates on $\K_a$ near $X_*$ lie
in a quadric, a level set of this function;
\item for every other case, the barycenters of laminates on $\K_a$ near $X_*$ contain a nonempty open
subset of $\HH$ (see \eqref{eq:H} and Theorem~\ref{thm:hulls}), so no polyaffine function that is nonconstant on
$\HH$ is constant on $\K_a$ near $X_*$.
\end{itemize}
In the second case the obstruction is only apparent: it disappears in Eulerian variables, where
the quadric becomes a linear space. In the first it is real, because the Riemann invariants
$u\pm\sqrt{p_1}\,v$ are transported.

The in-approximations also provide nontrivial elements in the rank-one convex hull of $\K_a$, and they answer the question of~\cite[\S7]{KMS} about (P1) and (P2)
for every function $a$ outside the above two exceptional classes; for these two classes see Remark~\ref{rmk:P12}. To state our next main result, put 
\begin{equation}\label{eq:Delta}
	\Delta(v)=5a''(v)^2-4a'(v)a'''(v).
\end{equation}
For the isentropic gas corresponding to $a(v) = -\kappa_\gamma v^{-\gamma}$,
one computes $\Delta(v)=\kappa_\gamma^2\gamma^2(\gamma+1)(\gamma-3)v^{-2\gamma-4}$, so, for these laws, $\Delta$ vanishes identically exactly when $\gamma=3$. In general, $\Delta\equiv0$ near $v_*$ exactly when $a$ is affine or of $\gamma=3$ type there (Remark~\ref{rem:nointerior}), and $\Delta$ is used throughout to single out these two exceptional classes.

\begin{theorem}[local rank-one convex hulls]\label{thm:hulls}
Let $I\subset\R$ be an open interval and let $a\in C^3(I)$ with $a'(v)>0$ for $v\in I$. Further, let $v_*\in I$ be such that every neighborhood of $v_*$
contains some $v$ with $\Delta(v)\neq0$, let $u_*\in\R$ and $X_*=X(u_*,v_*)$. For a
neighborhood $\mathcal N$ of $X_*$ in $\HH$ let $\LL(\mathcal N)$ be the set of barycenters of
laminates supported in compact subsets of $\K_a\cap\mathcal N$. Then $\LL(\mathcal N)$
contains a nonempty open subset of $\HH$; in particular it contains points that are not in
$\K_a$. So the properties (P1) and (P2) of~\cite[\S7]{KMS} fail at $X_*$.
\end{theorem}

We prove Theorem~\ref{thm:hulls} in \S\ref{sec:affine}, following the in-approximation of Proposition~\ref{prop:inapprox}. A similar conclusion also holds for functions of $\gamma=3$ type \eqref{eq:gamma3}, but in Eulerian variables; see Remark~\ref{rmk:K_E}.

\subsection{Ideas and organization}
Section~\ref{sec:prelim} collects preliminaries: laminates, five coordinates on $\HH$ in which $\K_a$ is the set where the first three are $0$ (\S\ref{ss:excess}), and the symmetries of $\K_a$ (\S\ref{ss:sym}).\footnote{A video explaining the main ideas is available at \url{https://alorent-mathcodes.github.io/p-system/}.}
Section~\ref{sec:existence} recalls the theorem of Sorella and Tione~\cite{ST} that turns an in-approximation relative to a linear space into exact solutions, for the two linear spaces $\HH$ and $V'$ that we use, each with an explicit potential (see \eqref{eq:QH} and \eqref{eq:QV}).
The in-approximation in the case $\Delta(v_*)\ne0$ is built forward: a point to be split is written as a combination of points of the same kind, closer to $\K_a$.
Section~\ref{sec:family} proves one theorem. Let $\Delta(v_*)\ne0$. Theorem~\ref{thm:onestep} says that every $N\in\HH$ with $|v_N-v_*|$ and $\mathsf e(N)>0$ small, $|\mathsf f(N)|\le\alpha\,\mathsf e(N)^{3/2}$ and $|\off(N)|\le\alpha\,\mathsf e(N)$, with a constant $\alpha>0$, lies in $L_2(\{N_1,N_2,N_3,N_4\})$ (Definition~\ref{def:laminates}) for four points $N_i$ of the same kind with $0<\mathsf e(N_i)\le\frac14\mathsf e(N)$; here $\mathsf e(N)$, $\mathsf f(N)$, $\off(N)$, $u_N$, $v_N$ are the five coordinates of \S\ref{ss:excess}. The point $N$ is split first along $E_{31}$ (the matrix unit with $1$ in position $(3,1)$) and then along two rank-one segments, into four points of offset $0$ (Lemma~\ref{lem:segment}). Their energy excesses $\mathsf e$ are found by Taylor's formula; their numbers $\mathsf f$ are found from the height above the osculating plane of the image of $\K_a$ in a three-dimensional reduced space, which a split conserves on average (Lemma~\ref{lem:osc} and Remark~\ref{rem:osc}), and $\Delta(v_N)\ne0$ allows us to make them much smaller than $\mathsf e(N)^{3/2}$.
Section~\ref{sec:inapprox} iterates Theorem~\ref{thm:onestep}. The sets of the resulting in-approximation relative to $\HH$ (Proposition~\ref{prop:inapprox}) are given by explicit inequalities for the five coordinates.
Section~\ref{sec:gamma3} treats $a$ of $\gamma=3$ type in Eulerian variables, where $\K_a$ becomes a part of a subset $\K_E$ of a four-dimensional linear space $V'$. The points of $\K_E$ are given by the integrals of $1,\sigma,\sigma^2,\sigma^3$ over an interval, whose ends are the Riemann invariants. The values of these four functions at a point $\sigma$ give a matrix of rank one in $V'$. If $\sigma$ is an end of the interval, then adding a small multiple of this matrix moves this end, up to an error of order two. This gives an in-approximation relative to $V'$ with an elementary proof that does not use \S\ref{sec:family}.
Section~\ref{sec:affine} completes the proofs of Theorems~\ref{thm:main} and~\ref{thm:hulls}; in the affine case $a(v)=p_1v+p_0$, Theorem~\ref{thm:main}(b), the top two rows of $D\psi=X(u,v)$ give two
transport equations, and affine boundary data force the Riemann invariants $u\pm\sqrt{p_1}\,v$ of $(u,v)$ to be constant.
Section~\ref{sec:consequences} derives two corollaries, including non-uniqueness of the Riemann problem.

\subsection{AI disclosure}\label{sec:ai}
The initial proofs were found largely by Claude Code (Anthropic; Opus 5.5 and Fable 5.1) and ChatGPT (GPT-6 Astra), drawing on notes from their earlier work with the authors on closely related problems. A.L.’s role has mostly been to rework and substantially simplify the proofs. G.P.’s contributions include earlier explorations of the rank-one structure of the set $\K_a$, which, with the help of ChatGPT in the later stage, led to the proof of a special case of Theorem~\ref{thm:hulls}. The authors take full responsibility for the content.

\subsection{Acknowledgments.}
The authors are grateful to Xavier Lamy for numerous helpful comments throughout the development of this work. A.L.  was supported in part by NSF grant DMS-2406283. 
G.P. was supported in part by NSF grant DMS-2206291. 

\section{Preliminaries}\label{sec:prelim}

\subsection{Laminates}
We first collect some definitions about laminates. The matrix space $\R^{m\times n}$ carries the Frobenius norm; $\Lambda$ is the set of matrices of rank at
most one.

\begin{definition}[laminates and in-approximations]\label{def:laminates}
A continuous $f$ is \emph{rank-one convex} if $t\mapsto f(A+tM)$ is convex
for all $A\in\R^{m\times n}$ and $M\in\Lambda$. A compactly supported probability measure $\nu$ with
barycenter $\bar\nu=\int N\dd\nu$ is a \emph{laminate} if
$\int f\dd\nu\ge f(\bar\nu)$ for every rank-one convex $f$.

\emph{Splitting} a Dirac mass {$\varrho\,\delta_P$} means
replacing it by {$\varrho\,(\lambda\delta_A+(1-\lambda)\delta_B)$} with
$P=\lambda A+(1-\lambda)B$, $\lambda\in(0,1)$, $A-B\in\Lambda$; a \emph{prelaminate} is
obtained from a Dirac mass by finitely many splittings. For a set $\mathcal U$, $L_0(\mathcal U)=\mathcal U$,
$L_{\ell+1}(\mathcal U)$ is $L_{\ell}(\mathcal U)$ together with all points of rank-one segments with endpoints
in $L_{\ell}(\mathcal U)$, and $\mathcal U^{lc}=\bigcup_{\ell}L_{\ell}(\mathcal U)$. Let $\mathbb V\subset\R^{m\times n}$ be a linear
subspace and $\K'\subset\mathbb V$ compact. Following M\"uller--\v Sver\'ak~\cite{MS99,MS03}, an
\emph{in-approximation} of $\K'$ relative to $\mathbb V$ is a sequence of sets
$\mathcal U_1,\mathcal U_2,\dots\subset\mathbb V$, relatively open in $\mathbb V$ and contained in a fixed ball, with
$\mathcal U_j\subset \mathcal U_{j+1}^{lc}$ for every $j$ and $\sup_{\mathcal U_j}\dist(\cdot,\K')\to0$.
\end{definition}

\begingroup
\begin{lemma}[prelaminates]\label{lem:prelam}
Let $\mathcal U\subset\R^{m\times n}$ and $\ell\ge0$. Every $X\in L_\ell(\mathcal U)$ is the barycenter of a prelaminate supported in a finite subset of $\mathcal U$, all of whose splittings are along rank-one segments with endpoints in $L_\ell(\mathcal U)$.
\end{lemma}

\begin{proof}
By induction on $\ell$. For $\ell=0$, $X\in\mathcal U$ by Definition~\ref{def:laminates}, and we take the Dirac mass $\delta_X$, with no splitting. Let the claim hold for $\ell$, and let $X\in L_{\ell+1}(\mathcal U)$. If $X\in L_\ell(\mathcal U)$, the claim for $\ell$ gives the prelaminate, as $L_\ell(\mathcal U)\subset L_{\ell+1}(\mathcal U)$. Otherwise, by Definition~\ref{def:laminates}, $X=\lambda A+(1-\lambda)B$ with $A,B\in L_\ell(\mathcal U)$, $A-B\in\Lambda$ and $\lambda\in(0,1)$. We split $\delta_X$ into $\lambda\delta_A+(1-\lambda)\delta_B$, and then split $\lambda\delta_A$ and $(1-\lambda)\delta_B$ as in the prelaminates that the claim for $\ell$ gives for $A$ and for $B$, with all masses multiplied by $\lambda$ and by $1-\lambda$. The result is a prelaminate with barycenter $X$, supported in a finite subset of $\mathcal U$, and the endpoints of all its splittings lie in $L_\ell(\mathcal U)\subset L_{\ell+1}(\mathcal U)$.
\end{proof}

By Lemma~\ref{lem:prelam}, every point of a set $\mathcal U_j$ of an in-approximation is reached from $\mathcal U_{j+1}$ by finitely many rank-one splittings, and the sets approach $\K'$.
\endgroup The existence theorem of \S\ref{sec:existence} turns an in-approximation into
solutions of $D\psi\in\K'$ with affine boundary data.

\subsection{\texorpdfstring{The space $\HH$ and five coordinates}{The space H and five coordinates}}\label{ss:excess}
Let $N_{ij}$ denote the $(i,j)$ entry of a matrix $N$, that is, the entry in row $i$ and column $j$. Recall the space $\HH$ of \eqref{eq:H}, a five-dimensional subspace of $\R^{3\times2}$ containing $\K_a$: it consists of the matrices $N$ with $N_{12}=N_{21}$. For $N\in\HH$ we write $u_N$ for this number and $v_N$ for $N_{22}$, because these are the places of $u$ and $v$ in the matrix $X(u,v)$ of \eqref{eq:intro-Ka}. So
\begin{equation}\label{eq:coords}
	N=\begin{pmatrix}N_{11}&u_N\\u_N&v_N\\N_{31}&N_{32}\end{pmatrix}\qquad\big(N\in\HH\big).
\end{equation}

$\mathrm{Id}$ denotes the $3\times3$ identity matrix. Let $E_{ij}\in\R^{3\times2}$ denote the matrix
unit with $1$ in position $(i,j)$ and $0$ elsewhere, and let $\mathbf E_{ij}\in\R^{3\times3}$ denote the $3\times3$ matrix with $1$ in position $(i,j)$ and $0$ elsewhere; $\mathbf E_{ij}$ multiplies matrices $N\in\R^{3\times2}$ from the left.

We call the quadratic function
\begin{equation}\label{eq:offset}
\off(N)=N_{31}-u_N\,N_{11}\qquad\big(N\in\HH\big)
\end{equation}
the \emph{offset} of $N${, and we put}
{\begin{equation}\label{eq:kdef}
\mathsf k(N)=N_{32}-\tfrac12u_N^2\qquad\big(N\in\HH\big).
\end{equation}}

Let $I\subset\R$ be an open interval, $a\in C^3(I)$ with $a'(v)>0$ for $v\in I$, and $F$ a primitive of $a$ ($F'(v)=a(v)$ for $v\in I$). So a point $N\in\HH$ with $v_N\in I$ lies in $\K_a$ if and only if $N=X(u_N,v_N)$, that is, $N_{11}=a(v_N)$, $N_{31}=u_N\,a(v_N)$ and $N_{32}=F(v_N)+\frac12u_N^2$. If $N_{11}=a(v_N)$, then the second equation says $N_{31}=u_N\,N_{11}$, which is $\off(N)=0$ by \eqref{eq:offset}. So a point $N\in\HH$ with $v_N\in I$ lies in $\K_a$ if and only if $\mathsf k(N)=F(v_N)$, $N_{11}=a(v_N)$ and $\off(N)=0$.

{We measure the distance from these three conditions by the offset and two numbers $\mathsf e(N)$ and $\mathsf f(N)$: for $N\in\HH$ with $v_N\in I$ we define
\begin{equation}\label{eq:efX}
\begin{gathered}
\mathsf e(N)=\mathsf k(N)-F(v_N),\qquad\mathsf f(N)=N_{11}-a(v_N)-\mathsf w(v_N)\,\mathsf e(N),\\
\text{where}\quad\mathsf w(v)=\frac{a''(v)}{2a'(v)}\quad(v\in I).
\end{gathered}
\end{equation}
}
The number $\mathsf e(N)$ is the difference of the $(3,2)$ entries of $N$ and of the point $X(u_N,v_N)$ of $\K_a$, which is $F(v_N)+\frac12u_N^2$ by \eqref{eq:intro-Ka}; we call it the \emph{energy excess} of $N$. The term $\mathsf w(v_N)\,\mathsf e(N)$ is there because the points that we split in \S\ref{sec:family} have $\mathsf e(N)$ small and $N_{11}-a(v_N)$ close to $\mathsf w(v_N)\,\mathsf e(N)$; so $\mathsf f(N)$ is much smaller than $\mathsf e(N)$.

\begin{lemma}[the coordinates $\mathsf e$, $\mathsf f$, $\off$, $u$, $v$]\label{lem:excess}
The map
\[
N\mapsto\big(\mathsf e(N),\ \mathsf f(N),\ \off(N),\ u_N,\ v_N\big)
\]
is a homeomorphism of $\{N\in\HH:v_N\in I\}$ onto $\R^4\times I$. For $(e,f,\theta,u)\in\R^4$ and $v\in I$ we denote by $(e,f,\theta,u,v)_a$ the point $N$ with $\mathsf e(N)=e$, $\mathsf f(N)=f$, $\off(N)=\theta$, $u_N=u$ and $v_N=v$; it is
\begin{equation}\label{eq:exrest}
(e,\ f,\ \theta,\ u,\ v)_a=\begin{pmatrix}z&u\\u&v\\\theta+u\,z&F(v)+e+\frac12u^2\end{pmatrix}\qquad\text{with}\quad z=a(v)+\mathsf w(v)\,e+f .
\end{equation}
In particular $X(u,v)=(0,0,0,u,v)_a$, and a point $N\in\HH$ with $v_N\in I$ lies in $\K_a$ if and only if $\mathsf e(N)=\mathsf f(N)=\off(N)=0$.
\end{lemma}

\begin{proof}
{Let $(e,f,\theta,u)\in\R^4$ and $v\in I$. For $N\in\HH$ with $u_N=u$ and $v_N=v$, by \eqref{eq:efX}, \eqref{eq:kdef} and \eqref{eq:offset}, the three equations $\mathsf e(N)=e$, $\mathsf f(N)=f$ and $\off(N)=\theta$ are equivalent to $N_{32}=F(v)+e+\frac12u^2$, $N_{11}=a(v)+\mathsf w(v)\,e+f=z$ and $N_{31}=\theta+u\,N_{11}=\theta+u\,z$ (the second uses $\mathsf e(N)=e$, the third uses $N_{11}=z$). So exactly one $N$ has these five coordinates, namely the right side of \eqref{eq:exrest}. So the map is a bijection; it is continuous by \eqref{eq:efX} and \eqref{eq:offset}, and its inverse is continuous by \eqref{eq:exrest}, as $F$, $a$ and $\mathsf w$ are continuous. For $e=f=\theta=0$, $z=a(v)$, and the right side of \eqref{eq:exrest} is the matrix $X(u,v)$ of \eqref{eq:intro-Ka}. Finally, by \eqref{eq:efX}, $\mathsf e(N)=\mathsf f(N)=0$ if and only if $\mathsf k(N)=F(v_N)$ and $N_{11}=a(v_N)$; by the paragraph before \eqref{eq:efX}, together with $\off(N)=0$ this says $N\in\K_a$.}
\end{proof}

\subsection{\texorpdfstring{Symmetries of $\K_a$}{Symmetries of K\_a}}\label{ss:sym}

We record two kinds of affine maps that map $\K_a$ onto sets of the same kind; they are used in \S\ref{sec:gamma3}, \S\ref{sec:affine} and \S\ref{sec:consequences}. When more than one function $a$ appears, we write $X_a$ for the map $X$ of \eqref{eq:intro-Ka} built from $a$ and its primitive $F$, so that $\K_a=X_a(\R\times I)$; likewise $X_{\tilde a}$ is built from $\tilde a$ and $\tilde F$, and $X_{\hat a}$ from $\hat a$ and $\hat F$. For $g=(g_1,g_2,g_3)\in\R^3$, let $\mathcal T_g$ be the affine map of $\R^{3\times2}$
\begin{equation}\label{eq:Tdef}
\mathcal T_g(N)=\big(\mathrm{Id}+g_1\mathbf E_{32}\big)N+\begin{pmatrix}g_1&0\\0&g_2\\0&g_3+\frac12g_1g_2\end{pmatrix}\qquad\big(N\in\R^{3\times 2}\big).
\end{equation}

\begin{lemma}[symmetries]\label{lem:sym}
\begin{enumerate}[label=(\alph*)]
\item \emph{(Translations.)} Let $g\in\R^3$. {The map $\mathcal T_g$ is a bijection of $\R^{3\times2}$ that maps $\HH$ onto $\HH$, and $\rank\big(\mathcal T_g(B)-\mathcal T_g(A)\big)=\rank(B-A)$ for $A,B\in\R^{3\times2}$.} Let
\begin{equation}\label{eq:atilde}
\tilde a(y)=a(y-g_2)+g_1,\qquad\tilde F(y)=F(y-g_2)+g_1y+g_3-\tfrac12g_1g_2\qquad(y\in I+g_2).
\end{equation}
Then $\tilde a\in C^3(I+g_2)$, $\tilde a'(y)=a'(y-g_2)>0$ and $\tilde F'(y)=\tilde a(y)$ for $y\in I+g_2$, and
\begin{equation}\label{eq:TX}
\mathcal T_g\big(X_a(u,v)\big)=X_{\tilde a}(u,\ v+g_2)\qquad(u\in\R,\ v\in I);
\end{equation}
so $\mathcal T_g$ maps $\K_a$ onto $\K_{\tilde a}$.
\item \emph{(Orientation; the sign of $a''(v)$.)} Let $\Phi=\diag(-1,-1,1)$, $\hat a(y)=-a(-y)$ and $\hat F(y)=F(-y)$ for $y\in-I$. Then, for $u\in\R$ and $y\in-I$,
\begin{equation*}
X_{\hat a}(u,y)=\Phi\,X_a(-u,-y);
\end{equation*}
the map $N\mapsto\Phi N$ is linear, preserves the rank and maps $\HH$ onto $\HH$ and $\K_a$ onto $\K_{\hat a}$; and $\hat a''(y)=-a''(-y)$ for $y\in-I$.
\end{enumerate}
\end{lemma}

\begin{proof}
{(a) Put $\Pi=\mathrm{Id}+g_1\mathbf E_{32}$. Left multiplication by $\Pi$ leaves the first two rows of a matrix unchanged and adds $g_1$ times the second row to the third row; left multiplication by $\mathrm{Id}-g_1\mathbf E_{32}$ undoes this, so $\Pi$ is invertible. So $\mathcal T_g$ is a bijection of $\R^{3\times2}$, and $\mathcal T_g(B)-\mathcal T_g(A)=\Pi(B-A)$ has the rank of $B-A$. By \eqref{eq:Tdef}, the $(1,2)$ and $(2,1)$ entries of $\mathcal T_g(N)$ are those of $N$; so $\mathcal T_g(N)\in\HH$ if and only if $N\in\HH$, and $\mathcal T_g$ maps $\HH$ onto $\HH$.

By \eqref{eq:atilde} and $F'(v)=a(v)$ for $v\in I$, $\tilde F'(y)=a(y-g_2)+g_1=\tilde a(y)$ and $\tilde a'(y)=a'(y-g_2)>0$ for $y\in I+g_2$; and $\tilde a\in C^3(I+g_2)$, as $a\in C^3(I)$. Let $u\in\R$ and $v\in I$. By \eqref{eq:Tdef} and \eqref{eq:intro-Ka},
\[
\mathcal T_g\big(X_a(u,v)\big)=\begin{pmatrix}a(v)+g_1&u\\u&v+g_2\\u\,a(v)+g_1u&F(v)+\frac12u^2+g_1v+g_3+\frac12g_1g_2\end{pmatrix}.
\]
By \eqref{eq:atilde}, $\tilde a(v+g_2)=a(v)+g_1$ and $\tilde F(v+g_2)=F(v)+g_1(v+g_2)+g_3-\frac12g_1g_2=F(v)+g_1v+g_3+\frac12g_1g_2$; so the matrix is $X_{\tilde a}(u,v+g_2)$, by \eqref{eq:intro-Ka} for $\tilde a$. This is \eqref{eq:TX}. As $(u,v)\mapsto(u,v+g_2)$ maps $\R\times I$ onto $\R\times(I+g_2)$, $\mathcal T_g(\K_a)=\K_{\tilde a}$.}

(b) We have $\hat F'(y)=-F'(-y)=-a(-y)=\hat a(y)$ and $\hat a'(y)=a'(-y)>0$, and, for $u\in\R$ and $y\in-I$, by \eqref{eq:intro-Ka},
\begin{equation*}
\Phi X_a(-u,-y)=\begin{pmatrix}
	-a(-y)&u\\
	u&y\\
	-u\,a(-y)&\frac12u^2+F(-y)
\end{pmatrix} = X_{\hat a}(u,y).
\end{equation*}
Left multiplication by $\Phi$ changes the signs of the first two rows; so it is linear, preserves the rank, and maps $\HH$ onto $\HH$ (the $(1,2)$ and $(2,1)$ entries change sign together). As $(u,y)$ runs through $\R\times(-I)$, $(-u,-y)$ runs through $\R\times I$; so the identity shown gives $\K_{\hat a}=\Phi\K_a$. Finally, $\hat a''(y)=-a''(-y)$ by the definition of $\hat a$.
\end{proof}

{\begin{remark}[transfer by affine maps]\label{rem:transfer}
Let $\mathcal J(N)=A_1N+A_0$ with an invertible $A_1\in\R^{3\times3}$ and $A_0\in\R^{3\times2}$, for instance a composite of the maps of Lemma~\ref{lem:sym}. As $\mathcal J(B)-\mathcal J(A)=A_1(B-A)$, the map $\mathcal J$ maps rank-one lines onto rank-one lines; so a function $f$ is rank-one convex if and only if $f\circ\mathcal J^{-1}$ is, and $\mathcal J$ maps $L_{\ell}(\mathcal U)$ onto $L_{\ell}(\mathcal J(\mathcal U))$ for every set $\mathcal U$ and $\ell\ge0$. If $\nu$ is a laminate, then its push-forward $\mathcal J_\#\nu$ is a laminate with barycenter $\mathcal J(\bar\nu)$: the barycenter is $\mathcal J(\bar\nu)$ because $\mathcal J$ is affine, and $\int f\dd(\mathcal J_\#\nu)=\int f\circ\mathcal J\dd\nu\ge f(\mathcal J(\bar\nu))$ for every rank-one convex $f$, as $f\circ\mathcal J$ is rank-one convex. So $\mathcal J$ maps rank-one convex hulls onto rank-one convex hulls, and barycenters of laminates supported in a set $K$ onto barycenters of laminates supported in $\mathcal J(K)$.
\end{remark}}

\section{From in-approximations to exact solutions}\label{sec:existence}

Exact solutions of Theorem~\ref{thm:main}(a) are obtained from in-approximations by the method of M\"uller and
\v Sver\'ak~\cite{MS96,MS99,MS03}. For gradients constrained to a hyperplane
$\{N\in\R^{m\times2}:{\langle L_K,N\rangle}=c_K\}$ of $\R^{m\times2}$, where $L_K\in\R^{m\times2}\setminus\{0\}$, $c_K\in\R$ and $\langle L,N\rangle=\sum_{i,j}L_{ij}N_{ij}$, with $L_Kb\ne0$ for $b\in\R^2\setminus\{0\}$ this was done by
Kim~\cite[Thm~1.3]{Kim}, on bounded Lipschitz domains; with $L_K=E_{12}-E_{21}$, so that
$L_Kb=(b_2,-b_1,0)$, this covers $\HH$, and Krupa~\cite[\S9 and App.~D]{Kr} uses it in this way. In
\S\ref{sec:gamma3} the constraint is a linear space of codimension two. We therefore use the
theorem of Sorella and Tione~\cite[Thm~4.14]{ST} (Thm~4.13 in arXiv v1). We need it only for two linear spaces, each with an explicit potential \eqref{eq:QH}, \eqref{eq:QV}, and we state it only in this case (Theorem~\ref{thm:ST}).

\emph{The two constraint spaces and their potentials.} The two linear subspaces of $\R^{3\times2}$ that we use are $\HH$ of \eqref{eq:H} and
\begin{equation}\label{eq:MV'}
V'=\{M\in\R^{3\times2}:\ M_{21}=-M_{12},\ M_{22}=-2M_{31}\},
\end{equation}
a linear space of dimension four, which appears in \S\ref{sec:gamma3}. In this section, and wherever its results are used, $\mathbb V$ is one of these two spaces, and the numbers $k$, $n'$ and the operator $\mathcal Q$ are
\begin{align}
&\text{if }\mathbb V=\HH:&&\mathcal Q(\Sigma)=\big(\partial_1\Sigma_1,\ \partial_2\Sigma_1,\ \partial_1\Sigma_2+\partial_2\Sigma_3\big),&&k=2,\ n'=3,\label{eq:QH}\\
&\text{if }\mathbb V=V':&&\mathcal Q(\Sigma)=\big(2\partial_1^2\Sigma,\ -2\partial_1\partial_2\Sigma,\ \partial_2^2\Sigma\big),&&k=3,\ n'=1.\label{eq:QV}
\end{align}
Here $\Sigma$ is a map from an open subset of $\R^2$ to $\R^{n'}$, with components $\Sigma_1,\Sigma_2,\Sigma_3$ if $\mathbb V=\HH$ and real-valued if $\mathbb V=V'$. Each component of $\mathcal Q(\Sigma)$ is a sum of constant multiples of derivatives of order $k-1$ of the components of $\Sigma$. We write $\mathcal B=D\circ\mathcal Q$, that is,
\begin{equation}\label{eq:BDQ}
\mathcal B(\Sigma)=D\big(\mathcal Q(\Sigma)\big).
\end{equation}
For $\Sigma$ with $k$ continuous derivatives, $\mathcal B(\Sigma)$ is a map with values in $\R^{3\times2}$, whose entries are sums of constant multiples of derivatives of order $k$ of the components of $\Sigma$. If $\Sigma$ has only $k-1$ continuous derivatives, then $\mathcal Q(\Sigma)$ is continuous, and the derivative in \eqref{eq:BDQ} is understood in the sense of distributions.

We call $\mathcal Q$ a \emph{potential} for $\mathbb V$ because, for every $\Sigma$, the map $\psi=\mathcal Q(\Sigma)$ has $D\psi=\mathcal B(\Sigma)\in\mathbb V$ (Lemma~\ref{lem:STHyp}(a)): the constraint holds automatically. The scheme of~\cite{ST} modifies $\Sigma$ rather than $\psi$, and so keeps the constraint exactly. Lemma~\ref{lem:twopot} gives the affine boundary data in this form, and Lemma~\ref{lem:STHyp} the hypotheses of~\cite{ST}.

\begin{lemma}[affine maps]\label{lem:twopot}
Let $\mathbb V$, $\mathcal Q$, $k$ and $n'$ be as in \eqref{eq:QH} or \eqref{eq:QV}. For every matrix $N\in\mathbb V$, the polynomial map $\Sigma_N:\R^2\to\R^{n'}$ given by
\begin{align*}
\Sigma_N(t,x)&=\Big(\tfrac12\big(N_{11}t^2+2N_{12}tx+N_{22}x^2\big),\ \tfrac12N_{31}t^2,\ \tfrac12N_{32}x^2\Big)&&\text{if }\mathbb V=\HH,\\
\Sigma_N(t,x)&=\tfrac1{12}N_{11}t^3+\tfrac14N_{12}t^2x+\tfrac12N_{31}tx^2+\tfrac16N_{32}x^3&&\text{if }\mathbb V=V',
\end{align*}
satisfies $\mathcal Q(\Sigma_N)(t,x)=N(t,x)^{\mathsf T}$ for all $(t,x)\in\R^2$. That is, $\mathcal Q(\Sigma_N)$ is the linear map with derivative $N$, and $\mathcal B(\Sigma_N)=N$.
\end{lemma}

\begin{proof}
If $\mathbb V=\HH$, let $\Sigma=\Sigma_N$, with components $\Sigma_1,\Sigma_2,\Sigma_3$. Then
\begin{equation*} 
	\partial_1\Sigma_1=N_{11}t+N_{12}x,\qquad \partial_2\Sigma_1=N_{12}t+N_{22}x,\qquad \partial_1\Sigma_2+\partial_2\Sigma_3=N_{31}t+N_{32}x. 
\end{equation*}	
As $N_{21}=N_{12}$, these are the three components of $N(t,x)^{\mathsf T}$. If $\mathbb V=V'$, then
\[
2\partial_1^2\Sigma_N=N_{11}t+N_{12}x,\qquad -2\partial_1\partial_2\Sigma_N=-N_{12}t-2N_{31}x,\qquad \partial_2^2\Sigma_N=N_{31}t+N_{32}x .
\]
As $N_{21}=-N_{12}$ and $N_{22}=-2N_{31}$, these are the three components of $N(t,x)^{\mathsf T}$. In both cases $\mathcal B(\Sigma_N)=D\big(N(t,x)^{\mathsf T}\big)=N$.
\end{proof}

\emph{The operators of~\cite{ST}.} We identify $\mathbb V$ with $\R^{\dim\mathbb V}$ by a basis; the notions used below (rank-one segments, open sets, laminates) do not depend on the basis. For maps $\Psi$ from an open set $\Omega\subset\R^2$ to $\mathbb V$, let $\mathcal A\Psi=(\partial_2\Psi_{i1}-\partial_1\Psi_{i2})_{i=1,2,3}$, the curl of the rows, so that $\mathcal A(D\psi)=0$ for every $\psi$. Then $\mathcal A$ is a homogeneous first-order operator with constant coefficients, from $\mathbb V$-valued to $\R^3$-valued maps, and $\mathcal B$ in \eqref{eq:BDQ} is homogeneous of order $k$ with constant coefficients, from $\R^{n'}$-valued to $\R^{3\times2}$-valued maps. For $\xi\in\R^2$ their \emph{symbols} are the linear maps $\mathcal A(\xi)$ and $\mathcal B(\xi)$ defined, for every matrix $M\in\mathbb V$ and every vector $\Theta\in\R^{n'}$, by
\begin{align*}
&\mathcal A(\xi):\mathbb V\to\R^3,&&\mathcal A(\xi)M=\mathcal A\big(\langle(t,x),\xi\rangle M\big)=M\xi^\perp,\\
&\mathcal B(\xi):\R^{n'}\to\R^{3\times2},&&\mathcal B(\xi)\Theta=\mathcal B\big(\Theta\,\langle(t,x),\xi\rangle^k/k!\big),
\end{align*}
where $\xi^\perp=(\xi_2,-\xi_1)$. Here $\langle(t,x),\xi\rangle M$ is the $\mathbb V$-valued map $(t,x)\mapsto(t\xi_1+x\xi_2)M$, and $\Theta\,\langle(t,x),\xi\rangle^k/k!$ is the $\R^{n'}$-valued polynomial map $(t,x)\mapsto(t\xi_1+x\xi_2)^k\,\Theta/k!$. The right sides are constant maps, which we identify with their values: the first derivatives of $\langle(t,x),\xi\rangle M$ are constant, and every derivative of order $k$ of $\langle(t,x),\xi\rangle^k/k!$ is a monomial in $\xi$. The \emph{wave cone} of~\cite{ST} is $\Lambda_{\mathcal A}=\bigcup_{\xi\ne0}\operatorname{Ker}\mathcal A(\xi)$, and for $\xi\ne0$ we put $\mathcal R_{\mathbb V}(\xi)=\{r\in\R^3:\ r\otimes\xi\in\mathbb V\}$.

\begin{lemma}[the hypotheses of~\cite{ST}]\label{lem:STHyp}
Let $\mathbb V$, $\mathcal Q$, $k$ and $n'$ be as in \eqref{eq:QH} or \eqref{eq:QV}, let $\mathcal B$ be given by \eqref{eq:BDQ}, and let $\xi\in\R^2\setminus\{0\}$.
\begin{enumerate}[label=(\alph*)]
\item For every open $\Omega\subset\R^2$, every $\Sigma\in C^k(\Omega;\R^{n'})$ and every $(t,x)\in\Omega$, $\mathcal B(\Sigma)(t,x)\in\mathbb V$.
\item $\operatorname{Ker}\mathcal A(\xi)=\{r\otimes\xi:\ r\in\mathcal R_{\mathbb V}(\xi)\}$, where
\[
\mathcal R_{\HH}(\xi)=\operatorname{span}\{(\xi_1,\xi_2,0),\,(0,0,1)\},\qquad \mathcal R_{V'}(\xi)=\operatorname{span}\{(2\xi_1^2,\,-2\xi_1\xi_2,\,\xi_2^2)\}.
\]
The rank of $\mathcal A(\xi)$ is $3$, and $\Lambda_{\mathcal A}$ is the set of matrices of rank at most one in $\mathbb V$.
\item $\operatorname{Im}\mathcal B(\xi)=\operatorname{Ker}\mathcal A(\xi)$.
\item $\Lambda_{\mathcal A}$ spans $\mathbb V$.
\end{enumerate}
\end{lemma}

In the terminology of~\cite[\S3]{ST}, (b) says that $\mathcal A$ has constant rank, (c) that $\mathcal B$ is a potential for $\mathcal A$~\cite[(3.4)]{ST}, and (d) that $\mathcal A$ is balanced~\cite[Def.~3.1]{ST}. These are the standing assumptions of~\cite[\S4]{ST}. By (b), a $\Lambda_{\mathcal A}$-segment of~\cite{ST}, that is a segment whose endpoints differ by an element of $\Lambda_{\mathcal A}$, is a rank-one segment in $\mathbb V$.

\begin{proof}
Recall that $(D\psi)_{ij}=\partial_j\psi_i$ and $(r\otimes\xi)_{ij}=r_i\xi_j$.

(a) If $\mathbb V=\HH$, the $(1,2)$ and $(2,1)$ entries of $D\,\mathcal Q(\Sigma)$ are $\partial_2\partial_1\Sigma_1$ and $\partial_1\partial_2\Sigma_1$. They are equal, so the matrix lies in $\HH$ by \eqref{eq:H}. If $\mathbb V=V'$, let $M=D\,\mathcal Q(\Sigma)$. Then $M_{12}=2\partial_1^2\partial_2\Sigma$ and $M_{21}=-2\partial_1^2\partial_2\Sigma$, so $M_{21}=-M_{12}$; and $M_{22}=-2\partial_1\partial_2^2\Sigma$ and $M_{31}=\partial_1\partial_2^2\Sigma$, so $M_{22}=-2M_{31}$. So $M\in V'$ by \eqref{eq:MV'}.

(b) Let $M\in\mathbb V$. The $i$-th entry of $M\xi^\perp$ is $M_{i1}\xi_2-M_{i2}\xi_1$. As $\xi\ne0$, it vanishes exactly when the $i$-th row of $M$ is a multiple $r_i\xi$ of $\xi$. So $M\xi^\perp=0$ exactly when $M=r\otimes\xi$ for some $r\in\R^3$, and then $r\in\mathcal R_{\mathbb V}(\xi)$ as $M\in\mathbb V$. This is the first claim, once $\mathcal R_{\mathbb V}(\xi)$ is computed.

If $\mathbb V=\HH$: by \eqref{eq:H}, $r\otimes\xi\in\HH$ exactly when $r_1\xi_2=r_2\xi_1$. As $\xi\ne0$, this says that $(r_1,r_2)$ is a multiple of $\xi$, while $r_3$ is free; this is the formula for $\mathcal R_{\HH}(\xi)$. If $\mathbb V=V'$: by \eqref{eq:MV'}, $r\otimes\xi\in V'$ exactly when
\[
r_2\xi_1=-r_1\xi_2\qquad\text{and}\qquad r_2\xi_2=-2r_3\xi_1 .
\]
If $\xi_1\ne0$, these give $r_2=-r_1\xi_2/\xi_1$ and $r_3=-r_2\xi_2/(2\xi_1)=r_1\xi_2^2/(2\xi_1^2)$, so $r$ is the multiple $r_1/(2\xi_1^2)$ of $(2\xi_1^2,-2\xi_1\xi_2,\xi_2^2)$; conversely, every multiple of this vector satisfies both equations. If $\xi_1=0$, then $\xi_2\ne0$, and the equations say $r_1=r_2=0$, so $r$ is the multiple $r_3/\xi_2^2$ of $(0,0,\xi_2^2)$. The vector $(2\xi_1^2,-2\xi_1\xi_2,\xi_2^2)$ is not $0$, as $2\xi_1^2+\xi_2^2>0$.

As $\xi\ne0$, the map $r\mapsto r\otimes\xi$ is injective. So $\operatorname{Ker}\mathcal A(\xi)$ has dimension $2$ if $\mathbb V=\HH$ and $1$ if $\mathbb V=V'$, and the rank of $\mathcal A(\xi)$ is $5-2=3$, respectively $4-1=3$. Every element $r\otimes\xi$ of a kernel has rank at most one. Conversely, a matrix $M\in\mathbb V$ of rank one has all its rows multiples of one nonzero vector $\xi\in\R^2$, so $M=r\otimes\xi$ with $r\in\mathcal R_{\mathbb V}(\xi)$, and $M\in\operatorname{Ker}\mathcal A(\xi)$; and $0$ lies in every kernel. So $\Lambda_{\mathcal A}$ is the set of matrices of rank at most one in $\mathbb V$.

(c) For a polynomial $p$ of one variable, $\partial_jp(\langle(t,x),\xi\rangle)=\xi_j\,p'(\langle(t,x),\xi\rangle)$ for $j=1,2$. Let $r\in\mathcal R_{\mathbb V}(\xi)$. We will show that there is $\Theta\in\R^{n'}$ with
\begin{equation}\label{eq:planewave}
\mathcal Q\big(\Theta\,\langle(t,x),\xi\rangle^k/k!\big)=\langle(t,x),\xi\rangle\,r .
\end{equation}
Here $k=2$ if $\mathbb V=\HH$ and $k=3$ if $\mathbb V=V'$, by \eqref{eq:QH}, \eqref{eq:QV}. This suffices: the $i$-th row of the derivative of $(t,x)\mapsto\langle(t,x),\xi\rangle\,r$ is $r_i\xi$, so \eqref{eq:planewave} gives $\mathcal B(\xi)\Theta=r\otimes\xi$; as $r\in\mathcal R_{\mathbb V}(\xi)$ is arbitrary, $\operatorname{Ker}\mathcal A(\xi)\subset\operatorname{Im}\mathcal B(\xi)$ by (b).

If $\mathbb V=\HH$, \eqref{eq:QH} gives
\[
\mathcal Q\big(\Theta\,\langle(t,x),\xi\rangle^2/2\big)=\langle(t,x),\xi\rangle\,\big(\Theta_1\xi_1,\ \Theta_1\xi_2,\ \Theta_2\xi_1+\Theta_3\xi_2\big).
\]
This equals $\langle(t,x),\xi\rangle\,r$ exactly when $(r_1,r_2)=\Theta_1\xi$ and $\Theta_2\xi_1+\Theta_3\xi_2=r_3$. By (b), $(r_1,r_2)=s\xi$ for a number $s$, and taking the inner product with $\xi$ gives $s=(r_1\xi_1+r_2\xi_2)/|\xi|^2$. So
\[
\Theta_1=s,\qquad\Theta_2=r_3\xi_1/|\xi|^2,\qquad\Theta_3=r_3\xi_2/|\xi|^2
\]
satisfy both conditions, as $\Theta_2\xi_1+\Theta_3\xi_2=r_3(\xi_1^2+\xi_2^2)/|\xi|^2=r_3$.

If $\mathbb V=V'$, then $n'=1$ and, by (b), $r=\Theta\,(2\xi_1^2,-2\xi_1\xi_2,\xi_2^2)$ for a number $\Theta\in\R$. As $\partial_i\partial_j\big(\langle(t,x),\xi\rangle^3/6\big)=\xi_i\xi_j\langle(t,x),\xi\rangle$ for $i,j=1,2$,
\[
\mathcal Q\big(\Theta\,\langle(t,x),\xi\rangle^3/6\big)=\Theta\,\langle(t,x),\xi\rangle\,(2\xi_1^2,-2\xi_1\xi_2,\xi_2^2)=\langle(t,x),\xi\rangle\,r .
\]
This proves \eqref{eq:planewave}, and so $\operatorname{Ker}\mathcal A(\xi)\subset\operatorname{Im}\mathcal B(\xi)$. Conversely, let $\Theta\in\R^{n'}$. Every derivative of order $k-1$ of $\langle(t,x),\xi\rangle^k/k!$ is $\langle(t,x),\xi\rangle$ times a monomial in $\xi$, so $\mathcal Q\big(\Theta\,\langle(t,x),\xi\rangle^k/k!\big)=\langle(t,x),\xi\rangle\,r'$ for some $r'\in\R^3$, and $\mathcal B(\xi)\Theta=r'\otimes\xi$. This matrix lies in $\mathbb V$ by (a), so $r'\in\mathcal R_{\mathbb V}(\xi)$, and $\mathcal B(\xi)\Theta\in\operatorname{Ker}\mathcal A(\xi)$ by (b).

(d) If $\mathbb V=\HH$: by (b), the matrices $r\otimes\xi$ with $r=(\xi_1,\xi_2,0)$ and $\xi=(1,0),(0,1),(1,1)$ lie in $\Lambda_{\mathcal A}$; they span the matrices in $\HH$ with third row $0$. The matrices $r\otimes\xi$ with $r=(0,0,1)$ and $\xi=(1,0),(0,1)$ lie in $\Lambda_{\mathcal A}$ and span the matrices in $\HH$ whose first two rows are $0$. If $\mathbb V=V'$: a matrix $M\in V'$ is determined by $(M_{11},M_{12},M_{31},M_{32})$, as $M_{21}=-M_{12}$ and $M_{22}=-2M_{31}$, and every $(M_{11},M_{12},M_{31},M_{32})\in\R^4$ occurs. For $\sigma\in\R$ and $\xi=(1,-\sigma)$, the vector $r=(1,\sigma,\frac12\sigma^2)$ is half of $(2\xi_1^2,-2\xi_1\xi_2,\xi_2^2)$, so $r\otimes\xi\in\Lambda_{\mathcal A}$ by (b), and $r\otimes\xi$ has $(M_{11},M_{12},M_{31},M_{32})=(1,\ -\sigma,\ \frac12\sigma^2,\ -\frac12\sigma^3)$. For four distinct values of $\sigma$ these four vectors are linearly independent: they are the rows $(1,\sigma,\sigma^2,\sigma^3)$ of a Vandermonde matrix, with the columns multiplied by $1,-1,\frac12,-\frac12$. So they span $\R^4$, and the corresponding rank-one matrices span $V'$. (In the notation of \S\ref{sec:gamma3}, these matrices are $2\lambda\,\mathfrak M(\mathsf m(\sigma))$, by \eqref{eq:momentrank}.)
\end{proof}

By Lemma~\ref{lem:STHyp}, \cite[Thm~4.14]{ST} applies to $\mathcal A$ and $\mathcal B$. With these hypotheses it reads as follows.

\begin{theorem}[{\cite[Thm~4.14]{ST}}, special case]\label{thm:ST}
Let $\mathbb V$, $\mathcal Q$, $k$ and $n'$ be as in \eqref{eq:QH} or \eqref{eq:QV}, let $\Omega\subset\R^2$ be bounded and open and $\K'\subset\mathbb V$ compact, and let $\mathcal U_1,\mathcal U_2,\dots\subset\mathbb V$ be open in $\mathbb V$ and uniformly
bounded, with $\mathcal U_j\subset\mathcal U_{j+1}^{\Lambda}$, and such that every sequence $X_j\in\mathcal U_j$ has its limit points in $\K'$. Here, for $\mathcal U\subset\mathbb V$, $\mathcal U^{\Lambda}$ is
the union, over compact $K\subset\mathcal U$, of the barycenters of \emph{$\mathbb V$-laminates} supported in $K$: probability measures on $K$ that satisfy
Jensen's inequality for every real-valued function on $\mathbb V$ that is convex along rank-one segments in $\mathbb V$~\cite[Defs~4.7--4.9]{ST}. Then for
every $\mathcal W\in C^k(\overline\Omega;\R^{n'})$ with $\mathcal B(\mathcal W)\in\mathcal U_1$ in $\Omega$ there is $\Sigma\in C^{k-1}(\overline\Omega;\R^{n'})$ with $\mathcal B(\Sigma)\in L^\infty(\Omega)$ (in the sense of distributions), $\Sigma=\mathcal W$
together with all derivatives of order less than $k$ on $\partial\Omega$, and $\mathcal B(\Sigma)\in\K'$ almost everywhere in $\Omega$.
\end{theorem}

(In the notation of~\cite{ST}: their dimensions $m$, $n$, $N$ are $2$, $\dim\mathbb V$, $3$, their $n'$ is our $n'$, the order of $\mathcal A$ is $1$, and their $k'$ is our $k$. The
convexity of $\Omega$ and the absence of $\Lambda_{\mathcal A}$-connections in $\K'$ appear in~\cite[(4.1)]{ST} as the setting of their application, not as hypotheses of~\cite[Thm~4.14]{ST}, whose
proof treats any bounded open set.)

\begin{lemma}[affine boundary data]\label{lem:affinebd}
\begin{enumerate}[label=(\alph*)]
\item Let $\Omega\subset\R^2$ be open (not necessarily connected), $\beta\ge0$, and let $f:\R^2\to\R^3$ be continuous, with $f=0$ on $\R^2\setminus\Omega$, locally Lipschitz in $\Omega$ and
$|Df|\le\beta$ almost everywhere in $\Omega$. Then $f$ is $\beta$-Lipschitz on $\R^2$, and $Df=0$ almost everywhere on $\R^2\setminus\Omega$.
\item Let $\Omega\subset\R^2$ be bounded and open, $X_0\in\R^{3\times2}$, $\beta_0\ge0$, and let $\psi:\overline\Omega\to\R^3$ be continuous, locally Lipschitz in $\Omega$ with $|D\psi|\le \beta_0$ almost everywhere
in $\Omega$, and $\psi=X_0(t,x)^{\mathsf T}$ on $\partial\Omega$. Then the map $f$ equal to $\psi-X_0(t,x)^{\mathsf T}$ on $\overline\Omega$ and to $0$ on $\R^2\setminus\Omega$ is $(\beta_0+|X_0|)$-Lipschitz on $\R^2$, $Df=0$ almost everywhere on $\R^2\setminus\Omega$, and $\int_\Omega D\psi=|\Omega|\,X_0$.
\item Let $\Omega$, $X_0$ and $\psi$ be as in (b), with $\Omega$ nonempty. If $D\psi=A$ almost everywhere in $\Omega$ for a constant matrix $A\in\R^{3\times2}$, then $A=X_0$.
\end{enumerate}
\end{lemma}

\begin{proof}
(a) Let $n\in\R^3$ be a unit vector, $g=\langle n,f\rangle$ and $\tau>0$, and let $g_\tau=\operatorname{sign}(g)\,(|g|-\tau)_+$. The function $g_\tau$ is locally Lipschitz in $\Omega$, and it is $0$ on the open set $\{|g|<\tau\}$, which contains $\R^2\setminus\Omega$. So it is locally Lipschitz on $\R^2$, with $|Dg_\tau|\le\beta$ almost everywhere, and hence $\beta$-Lipschitz on $\R^2$. As $|g_\tau-g|\le\tau$, letting $\tau\downarrow0$ shows that $g$ is $\beta$-Lipschitz. This holds for every $n$, so $f$ is $\beta$-Lipschitz. Almost every point of $\R^2\setminus\Omega$ is a point of density of this set, and $f$ is differentiable there. As $f=0$ on $\R^2\setminus\Omega$, $Df=0$ at such a point.

(b) The map $f$ is continuous on $\R^2$, because $\psi=X_0(t,x)^{\mathsf T}$ on $\partial\Omega$, and $|Df|\le \beta_0+|X_0|$ almost everywhere in $\Omega$. So (a) gives the first two claims. As $f$ is Lipschitz with compact support, $\int_{\R^2}Df=0$. So $\int_\Omega(D\psi-X_0)=0$.

(c) By (b), $|\Omega|A=\int_\Omega D\psi=|\Omega|X_0$; as $\Omega$ is nonempty and open, $|\Omega|>0$, so $A=X_0$.
\end{proof}

\begin{proposition}[existence relative to $\mathbb V$]\label{prop:existenceVV}
	Let $\mathbb V$, $\mathcal Q$, $k$ and $n'$ be as in \eqref{eq:QH} or \eqref{eq:QV}, let $\K'\subset\mathbb V$ be compact, and let
	$\mathcal U_1,\mathcal U_2,\dots$ be an in-approximation of $\K'$ relative to $\mathbb V$
	in the sense of Definition~\ref{def:laminates}. Then for every $X_0\in\mathcal U_1$ and every nonempty bounded open
	$\Omega\subset\R^2$ there is a Lipschitz $\psi:\overline\Omega\to\R^3$ with $D\psi\in\K'$ almost
	everywhere and $\psi=X_0(t,x)^{\mathsf T}$ on $\partial\Omega$. Moreover $\psi-X_0(t,x)^{\mathsf T}$, extended by $0$ off $\Omega$, is
	$\beta$-Lipschitz on $\R^2$ with $\beta=\max_{N\in\K'}|N|+|X_0|$. If $X_0\notin\K'$, then $\psi$ is not affine.
\end{proposition}

\begin{proof}
\emph{Step 1: the hypotheses of Theorem~\ref{thm:ST}.} The sets $\mathcal U_j$ are open in $\mathbb V$ and lie in a fixed ball. Let $X\in\mathcal U_j\subset\mathcal U_{j+1}^{lc}$. By
Definition~\ref{def:laminates}, $X\in L_{\ell}(\mathcal U_{j+1})$ for some $\ell$, {and by Lemma~\ref{lem:prelam} it is the barycenter of a prelaminate $\nu$ supported in a finite subset of}
$\mathcal U_{j+1}$, all of whose splittings are along rank-one segments with endpoints in {$L_{\ell}(\mathcal U_{j+1})\subset\mathbb V$}, hence along rank-one segments
in $\mathbb V$. Such a $\nu$ is a laminate of finite order in the sense of~\cite[Def.~4.5]{ST} with $U=\mathbb V$, so it satisfies Jensen's inequality for every function on
$\mathbb V$ convex along rank-one segments in $\mathbb V$~\cite[p.~21]{ST}; so $\nu$ is a $\mathbb V$-laminate supported in a finite
set, and $X\in\mathcal U_{j+1}^{\Lambda}$. If $X_j\in\mathcal U_j$ and $X_{j_i}\to Y$, then $\dist(Y,\K')\le|Y-X_{j_i}|+\sup_{\mathcal U_{j_i}}\dist(\cdot,\K')\to0$, so
$Y\in\K'$.

{\emph{Step 2: the solution.} Let $\mathcal W=\Sigma_{X_0}$ be as in Lemma~\ref{lem:twopot}; it is a polynomial, so $\mathcal W\in C^k(\overline\Omega;\R^{n'})$, and $\mathcal B(\mathcal W)=D(X_0(t,x)^{\mathsf T})=X_0\in\mathcal U_1$. Let
$\Sigma$ be given by Theorem~\ref{thm:ST} on $\Omega$. Put $\psi=\mathcal Q(\Sigma)$, a combination of derivatives of order $k-1$ of $\Sigma$. Then $\psi\in C(\overline\Omega)$,
$D\psi=\mathcal B(\Sigma)\in L^\infty(\Omega)$ in the sense of distributions, so $\psi$ is locally Lipschitz in $\Omega$ with $D\psi\in\K'$ almost everywhere, and
$\psi-X_0(t,x)^{\mathsf T}=\mathcal Q(\Sigma-\mathcal W)=0$ on $\partial\Omega$.

\emph{Step 3: the Lipschitz bound.} By Step~2, $\psi$ satisfies the hypotheses of Lemma~\ref{lem:affinebd}(b) with $\beta_0=\max_{N\in\K'}|N|$. So $f=\psi-X_0(t,x)^{\mathsf T}$, extended by $0$ off $\Omega$, is $\beta$-Lipschitz on $\R^2$, and
$\psi=X_0(t,x)^{\mathsf T}+f$ is Lipschitz on $\overline\Omega$.}

\emph{Step 4: not affine.} Suppose that $\psi$ is affine. Then $D\psi=A$ in $\Omega$ for a constant matrix $A\in\R^{3\times2}$, and Lemma~\ref{lem:affinebd}(c), whose hypotheses hold by Steps~2 and~3, gives $A=X_0$. Then $D\psi=X_0$ in $\Omega$, which contradicts
$D\psi\in\K'$ almost everywhere if $X_0\notin\K'$.
\end{proof}

\section{\texorpdfstring{Splitting a point near $\K_a$}{Splitting a point near K\_a}}\label{sec:family}

In this section we split a point near $\K_a$ into four points that are closer to $\K_a$ (Theorem~\ref{thm:onestep}). We use a three-dimensional \emph{reduced space}, the image of the map $\red$ of \eqref{eq:reddef}, which forgets $u_N$ and the offset. Its first two components are entries of $N$, and its third component is an entry plus half a $2\times2$ minor; a $2\times2$ minor is affine along a segment whose direction has rank one, so $\red$ maps rank-one segments onto straight segments. In the linear coordinates $y=(y_1,y_2,y_3)$ of $\R^3$, a rank-one splitting of $N$ is therefore a straight chord through $\red(N)$, and the image $\Upsilon=\red(\K_a)$ of $\K_a$ is a curve. In the coordinates $(\mathsf e,\mathsf f,v)$ of the reduced space (Lemma~\ref{lem:osc}(a)), $\Upsilon$ is the straight line $\{\mathsf e=\mathsf f=0\}$, and, for points of offset $0$, closeness to $\K_a$ can be read off. Lemma~\ref{lem:segment} writes the splittings that we need as explicit matrices; afterwards the condition of rank one is not used again. In \S\ref{ss:onestep} we choose the three numbers $r,s,m>0$ of Lemma~\ref{lem:segment} by Taylor's formula, and we find the $\mathsf f$-coordinates of the new points as heights above the osculating plane of the curve $\Upsilon$ (Remark~\ref{rem:osc}). Section~\ref{sec:inapprox} iterates this step.

\subsection{The reduced space and a splitting}\label{ss:segment}

For $N\in\HH$ we call the point
\begin{equation}\label{eq:reddef}
\red(N)=\Big(N_{11},\ v_N,\ \mathsf k(N)+\tfrac12N_{11}\,v_N\Big)\in\R^3\qquad\big(N\in\HH\big)
\end{equation}
the \emph{reduced point} of $N$, with the number $\mathsf k(N)=N_{32}-\frac12u_N^2$ of \eqref{eq:kdef}, and we write $y=(y_1,y_2,y_3)$ for the points of $\R^3$. As $N_{12}=N_{21}=u_N$, the third component of $\red(N)$ is $N_{32}+\frac12\big(N_{11}N_{22}-N_{12}N_{21}\big)$.

\emph{The function $\mathsf D$.} Let $N\in\HH$ with $v_N\in I$, and let $r,s>0$ and $m\in\R$. We define the quadratic polynomial $\mathsf Q$ and the function $\mathsf D$ by
\begin{equation}\label{eq:Qdef}
	\begin{split}
	\mathsf Q(v)&=\mathsf k(N)-m\,rs+N_{11}\,(v-v_N)+\tfrac12m\,(v-v_N)^2\quad(v\in\R),\\
	\mathsf D(v)&=\mathsf Q(v)-F(v)\quad(v\in I);
	\end{split}
\end{equation}
they depend on $N$, $r$, $s$ and $m$. As $F'=a\in C^3(I)$, $\mathsf D\in C^4(I)$. By \eqref{eq:Qdef},
\begin{equation}\label{eq:Qvalues}
\mathsf Q(v_N)=\mathsf k(N)-m\,rs,\qquad\mathsf Q'(v)=N_{11}+m\,(v-v_N),\qquad\mathsf Q''(v)=m\qquad(v\in\R);
\end{equation}
for $\mathsf Q(v_N)$, note that both terms with the factor $v-v_N$ vanish at $v=v_N$. As $\mathsf D=\mathsf Q-F$ on $I$, $F'=a$ and $F''=a'$, \eqref{eq:Qvalues} gives
\[
\mathsf D(v_N)=\mathsf k(N)-F(v_N)-m\,rs,\qquad\mathsf D'(v_N)=N_{11}-a(v_N),\qquad\mathsf D''(v)=m-a'(v)\qquad(v\in I).
\]
By \eqref{eq:efX}, $\mathsf k(N)-F(v_N)=\mathsf e(N)$; and the definition of $\mathsf f(N)$ in \eqref{eq:efX}, solved for $N_{11}-a(v_N)$, gives $N_{11}-a(v_N)=\mathsf w(v_N)\,\mathsf e(N)+\mathsf f(N)$. So
\begin{equation}\label{eq:Dprops}
\begin{gathered}\mathsf D(v_N)=\mathsf e(N)-m\,rs,\qquad\mathsf D'(v_N)=\mathsf w(v_N)\,\mathsf e(N)+\mathsf f(N),\\\mathsf D''(v)=m-a'(v)\qquad(v\in I).\end{gathered}
\end{equation}

The following lemma splits a point $N\in\HH$ into four points of offset $0$. Their $\mathsf e$- and $\mathsf f$-coordinates are given by the function $\mathsf D$. (A statement with $\pm$ or $\mp$ stands for two statements, one with all the upper signs and one with all the lower signs.)

\begin{lemma}[splitting a point of $\HH$]\label{lem:segment}
Let $N\in\HH$ with $v_N\in I$, and let $r,s,m>0$ with $v_N-r\in I$ and $v_N+s\in I$. Let $\mathsf Q$ and $\mathsf D$ be as in \eqref{eq:Qdef}. Let
\begin{equation}\label{eq:pupm}
p(\tau)=N_{11}+m\tau,\qquad u_\pm(\tau)=u_N\pm\sqrt m\,\tau\qquad\big(\tau\in[-r,s]\big),
\end{equation}
and let
\begin{equation}\label{eq:redAB}
Y_\pm(\tau)=\begin{pmatrix}p(\tau)&u_\pm(\tau)\\u_\pm(\tau)&v_N+\tau\\u_\pm(\tau)\,p(\tau)&\mathsf Q(v_N+\tau)+\frac12u_\pm(\tau)^2\end{pmatrix},
\end{equation}
and let $A_\pm=Y_\pm(-r)$ and $B_\pm=Y_\pm(s)$.
\begin{enumerate}[label=(\alph*)]
\item \emph{(The points.)} The point $N'=Y_\pm(\tau)$ lies in $\HH$ and has $\off(N')=0$, $v_{N'}=v_N+\tau$, $u_{N'}=u_\pm(\tau)$ (recall that $u_\pm(\tau)=u_N\pm\sqrt m\,\tau$ by \eqref{eq:pupm}), $N'_{11}=\mathsf Q'(v_{N'})$, $\mathsf k(N')=\mathsf Q(v_{N'})$ and
\begin{equation}\label{eq:efAB}
\mathsf e(N')=\mathsf D(v_{N'}),\qquad\mathsf f(N')=\mathsf D'(v_{N'})-\mathsf w(v_{N'})\,\mathsf D(v_{N'});
\end{equation}
these two numbers do not depend on the sign $\pm$.
\item \emph{(Two rank-one segments.)} $\rank(B_\pm-A_\pm)=1$, and
\begin{equation}\label{eq:Mpm}
\frac{s}{r+s}A_\pm+\frac{r}{r+s}B_\pm=M_\pm,\qquad\text{where}\quad M_\pm=N+\big(\pm m^{3/2}rs-\off(N)\big)E_{31}.
\end{equation}
\item \emph{(The splitting.)} Let $\mathcal S=\{A_+,B_+,A_-,B_-\}$. If $|\off(N)|\le m^{3/2}rs$, then $N$ lies in the set $L_2(\mathcal S)$ of Definition~\ref{def:laminates}.
\end{enumerate}
\end{lemma}

\begin{proof}
(a) Let $N'=Y_\pm(\tau)$. The $(1,2)$ and $(2,1)$ entries of $N'$ are both $u_\pm(\tau)$ (recall that $u_\pm(\tau)=u_N\pm\sqrt m\,\tau$ by \eqref{eq:pupm}), so $N'\in\HH$, $u_{N'}=u_\pm(\tau)$ and $v_{N'}=v_N+\tau$; and, by \eqref{eq:pupm} and \eqref{eq:Qdef},
\begin{equation}\label{eq:N11prime}
N'_{11}=p(\tau)=N_{11}+m\tau=\mathsf Q'(v_N+\tau).
\end{equation}
By \eqref{eq:offset}, $\off(N')=u_\pm(\tau)\,p(\tau)-u_\pm(\tau)\,p(\tau)=0$, and by \eqref{eq:kdef},
\begin{equation}\label{eq:kprime}
\mathsf k(N')=\mathsf Q(v_N+\tau).
\end{equation} 
As $I$ is an interval, $v_{N'}=v_N+\tau$ lies in $I$. By \eqref{eq:kprime} and \eqref{eq:N11prime}, $\mathsf k(N')=\mathsf Q(v_{N'})$ and $N'_{11}=\mathsf Q'(v_{N'})$; so
\[
\begin{aligned}
\mathsf e(N')&=\mathsf Q(v_{N'})-F(v_{N'})=\mathsf D(v_{N'}),\\
\mathsf f(N')&=\mathsf Q'(v_{N'})-a(v_{N'})-\mathsf w(v_{N'})\,\mathsf D(v_{N'})=\mathsf D'(v_{N'})-\mathsf w(v_{N'})\,\mathsf D(v_{N'}),
\end{aligned}
\]
the first equality in each line by \eqref{eq:efX}, the second by \eqref{eq:Qdef} and $F'=a$, which give $\mathsf D'(v_{N'})=\mathsf Q'(v_{N'})-a(v_{N'})$.

(b) Let $\varsigma\in\{1,-1\}$ be the sign, so that $u_\pm(\tau)=u_N+\varsigma\sqrt m\,\tau$ by \eqref{eq:pupm}. Each entry of $Y_\pm(\tau)$ is a polynomial $\omega(\tau)=\omega_0+\omega_1\tau+\omega_2\tau^2$ of degree at most $2$, by \eqref{eq:redAB} and \eqref{eq:Qdef}. For such a polynomial,
\begin{equation}\label{eq:weights}
\omega(s)-\omega(-r)=(r+s)\big(\omega_1+\omega_2\,(s-r)\big),\qquad\frac s{r+s}\,\omega(-r)+\frac r{r+s}\,\omega(s)=\omega_0+\omega_2\,rs ;
\end{equation}
the first because $s^2-r^2=(r+s)(s-r)$, the second because the weights have sum $1$, $\frac s{r+s}(-r)+\frac r{r+s}s=0$ and $\frac s{r+s}r^2+\frac r{r+s}s^2=rs$. The coefficients $(\omega_0,\omega_1,\omega_2)$ of the entries of $Y_\pm(\tau)$ are $(N_{11},m,0)$ for $(1,1)$, $(u_N,\varsigma\sqrt m,0)$ for $(1,2)$ and $(2,1)$, and $(v_N,1,0)$ for $(2,2)$; for $(3,1)$ they are $\big(u_NN_{11},\,m\,u_N+\varsigma\sqrt m\,N_{11},\,\varsigma m^{3/2}\big)$. For $(3,2)$, the entry of $Y_\pm(\tau)$ is $\mathsf Q(v_N+\tau)+\frac12u_\pm(\tau)^2$ by \eqref{eq:redAB}; by \eqref{eq:Qdef}, $\mathsf Q(v_N+\tau)=\mathsf k(N)-m\,rs+N_{11}\,\tau+\frac12m\,\tau^2$, and by \eqref{eq:pupm}, as $\varsigma^2=1$, $\frac12u_\pm(\tau)^2=\frac12u_N^2+\varsigma\sqrt m\,u_N\,\tau+\frac12m\,\tau^2$; so the $(3,2)$ entry is
\begin{equation}\label{eq:entry32}
\mathsf Q(v_N+\tau)+\tfrac12u_\pm(\tau)^2=\Big(\mathsf k(N)-m\,rs+\tfrac12u_N^2\Big)+\big(N_{11}+\varsigma\sqrt m\,u_N\big)\tau+m\,\tau^2,
\end{equation}
as $\frac12m+\frac12m=m$, and its coefficients are $\big(\mathsf k(N)-m\,rs+\frac12u_N^2,\,N_{11}+\varsigma\sqrt m\,u_N,\,m\big)$.

\emph{We claim that $\rank(B_\pm-A_\pm)=1$.} To see this, note that, by the first part of \eqref{eq:weights} and these coefficients, with $\mathsf h=N_{11}+\varsigma\sqrt m\,u_N+m\,(s-r)$,
\[
B_\pm-A_\pm=(r+s)\begin{pmatrix}m&\varsigma\sqrt m\\\varsigma\sqrt m&1\\\varsigma\sqrt m\,\mathsf h&\mathsf h\end{pmatrix}=(r+s)\begin{pmatrix}\varsigma\sqrt m\\1\\\mathsf h\end{pmatrix}\begin{pmatrix}\varsigma\sqrt m&1\end{pmatrix};
\]
for the $(3,1)$ entry we used $m\,u_N+\varsigma\sqrt m\,N_{11}+\varsigma m^{3/2}(s-r)=\varsigma\sqrt m\,\mathsf h$. Both factors are nonzero.

\emph{We claim that $M=\frac s{r+s}A_\pm+\frac r{r+s}B_\pm$ is the matrix $M_\pm$ of \eqref{eq:Mpm}.} By the second part of \eqref{eq:weights}, the entries of $M$ are $\omega_0+\omega_2\,rs$: so $M_{11}=N_{11}$, $M_{12}=M_{21}=u_N$, $M_{22}=v_N$, $M_{31}=u_NN_{11}+\varsigma m^{3/2}rs$ and $M_{32}=\mathsf k(N)+\frac12u_N^2=N_{32}$, by \eqref{eq:kdef}. As $N_{31}=\off(N)+u_NN_{11}$ by \eqref{eq:offset}, $M$ differs from $N$ only in the $(3,1)$ entry, by $\varsigma m^{3/2}rs-\off(N)$.

(c) By \eqref{eq:Mpm}, $M_+-M_-=2m^{3/2}rs\,E_{31}$, which has rank one, and
\[
N-M_-=\big(\off(N)+m^{3/2}rs\big)E_{31}=t\,(M_+-M_-),\qquad t=\frac{\off(N)+m^{3/2}rs}{2m^{3/2}rs}.
\]
If $|\off(N)|\le m^{3/2}rs$, then $t\in[0,1]$ and $N=(1-t)M_-+t M_+$. As $M_\pm$ lies on the rank-one segment from $A_\pm$ to $B_\pm$, $M_\pm\in L_1(\mathcal S)$; so $N\in L_2(\mathcal S)$.
\end{proof}

\emph{The osculating plane of $\Upsilon$.} For $v\in I$ we put
\begin{equation}\label{eq:Upsdef}
\Upsilon(v)=\Big(a(v),\ v,\ F(v)+\tfrac12v\,a(v)\Big),\qquad\mathbf g(v)=\Big(\mathsf w(v),\ 0,\ 1+\tfrac12v\,\mathsf w(v)\Big),\qquad\mathbf n(v)=\Big(1,\ 0,\ \tfrac12v\Big),
\end{equation}
with the function $\mathsf w(v)=a''(v)/(2a'(v))$ of \eqref{eq:efX}. So $\Upsilon(v)=\red\big(X(u,v)\big)$ for every $u\in\R$, and the curve $\Upsilon=\red(\K_a)$ of the beginning of this section is $\{\Upsilon(v):v\in I\}$. By (a) of the following lemma, $\red(N)$ is determined by $\mathsf e(N)$, $\mathsf f(N)$ and $v_N$; conversely, these three numbers are determined by $y=\red(N)$, by \eqref{eq:efX}, as $y_1=N_{11}$, $y_2=v_N$ and $\mathsf k(N)=y_3-\frac12y_1y_2$ by \eqref{eq:reddef}. So $(\mathsf e,\mathsf f,v)$ are coordinates on the part $\R\times I\times\R$ of the reduced space, and $\Upsilon$ is the line $\{\mathsf e=\mathsf f=0\}$ in these coordinates. As $a\in C^3(I)$ and $F'=a$, the map $v\mapsto\Upsilon(v)$ is of class $C^3$ on $I$, and $v\mapsto\mathbf g(v)$ is of class $C^1$ on $I$, as $\mathsf w$ is. 

By (a) of the following lemma, $\red(N)-\Upsilon(v_N)=\mathsf e(N)\,\mathbf g(v_N)+\mathsf f(N)\,\mathbf n(v_N)$. So, to read off the number $\mathsf f(N)$ from the point $\red(N)$, we use a linear form on $\R^3$ that vanishes at $\mathbf g(v_N)$ and takes the value $1$ at $\mathbf n(v_N)$. We take the one that also vanishes at the tangent vector $\Upsilon'(v_N)$ of the curve $\Upsilon$; it measures heights above the osculating plane of $\Upsilon$ at the point $\Upsilon(v_N)$ (Remark~\ref{rem:osc}). By \eqref{eq:Upsdef} and $F'=a$, the derivative of the map $v\mapsto\Upsilon(v)$ is
\begin{equation}\label{eq:Upsprime}
\Upsilon'(v)=\Big(a'(v),\ 1,\ \tfrac32a(v)+\tfrac12v\,a'(v)\Big)\qquad(v\in I).
\end{equation}
For $v_0\in I$ we define the linear form $\ell_{v_0}$ on $\R^3$ by
\begin{equation}\label{eq:elldef}
\ell_{v_0}(y)=\det\big(\Upsilon'(v_0),\,\mathbf g(v_0),\,y\big)\qquad(y\in\R^3),
\end{equation}
where the right side is the determinant of the $3\times3$ matrix with the columns $\Upsilon'(v_0)$, $\mathbf g(v_0)$ and $y$. We expand this determinant along its third column $y=(y_1,y_2,y_3)$ and insert the entries of $\Upsilon'(v_0)$ from \eqref{eq:Upsprime} and of $\mathbf g(v_0)=\big(\mathsf w(v_0),0,1+\frac12v_0\,\mathsf w(v_0)\big)$ from \eqref{eq:Upsdef}; as the second entries of $\Upsilon'(v_0)$ and $\mathbf g(v_0)$ are $1$ and $0$,
\begin{equation}\label{eq:ellcoef}
\ell_{v_0}(y)=\Big(1+\tfrac12v_0\,\mathsf w(v_0)\Big)y_1+\Big(\tfrac32\mathsf w(v_0)\,a(v_0)-a'(v_0)\Big)y_2-\mathsf w(v_0)\,y_3\qquad\big(y=(y_1,y_2,y_3)\in\R^3\big).
\end{equation}

\begin{lemma}[the osculating plane]\label{lem:osc}
\begin{enumerate}[label=(\alph*)]
\item Let $N\in\HH$ with $v_N\in I$. Then $\red(N)=\Upsilon(v_N)+\mathsf e(N)\,\mathbf g(v_N)+\mathsf f(N)\,\mathbf n(v_N)$.
\item Let $v_0\in I$, and let $\Upsilon'$, $\Upsilon''$, $\Upsilon'''$ denote the derivatives of the map $v\mapsto\Upsilon(v)$. Then
\begin{equation}\label{eq:ellvalues}
\begin{gathered}
\ell_{v_0}\big(\Upsilon'(v_0)\big)=\ell_{v_0}\big(\Upsilon''(v_0)\big)=\ell_{v_0}\big(\mathbf g(v_0)\big)=0,\qquad\ell_{v_0}\big(\Upsilon'''(v_0)\big)=-\frac{\Delta(v_0)}{4\,a'(v_0)},\\
\ell_{v_0}\big(\mathbf n(v)\big)=1-\tfrac12\mathsf w(v_0)\,(v-v_0)\qquad(v\in I),
\end{gathered}
\end{equation}
with the number $\Delta(v_0)=5a''(v_0)^2-4a'(v_0)\,a'''(v_0)$ of \eqref{eq:Delta}.
\end{enumerate}
\end{lemma}

\begin{proof}
(a) By \eqref{eq:efX}, $N_{11}=a(v_N)+\mathsf w(v_N)\,\mathsf e(N)+\mathsf f(N)$ and $\mathsf k(N)=F(v_N)+\mathsf e(N)$; so, by \eqref{eq:reddef},
\[
\red(N)=\Big(a(v_N)+\mathsf w(v_N)\,\mathsf e(N)+\mathsf f(N),\ \ v_N,\ \ F(v_N)+\mathsf e(N)+\tfrac12v_N\big(a(v_N)+\mathsf w(v_N)\,\mathsf e(N)+\mathsf f(N)\big)\Big).
\]
We subtract $\Upsilon(v_N)$ and obtain, by \eqref{eq:Upsdef},
\[
\begin{aligned}
\red(N)-\Upsilon(v_N)&=\Big(\mathsf w(v_N)\,\mathsf e(N)+\mathsf f(N),\ \ 0,\ \ \mathsf e(N)+\tfrac12v_N\big(\mathsf w(v_N)\,\mathsf e(N)+\mathsf f(N)\big)\Big)\\
&=\mathsf e(N)\,\mathbf g(v_N)+\mathsf f(N)\,\mathbf n(v_N).
\end{aligned}
\]

(b) We differentiate \eqref{eq:Upsprime}: for $v\in I$,
\[
\Upsilon''(v)=\Big(a''(v),\ 0,\ 2a'(v)+\tfrac12v\,a''(v)\Big)=2a'(v)\,\mathbf g(v),\qquad\Upsilon'''(v)=\Big(a'''(v),\ 0,\ \tfrac52a''(v)+\tfrac12v\,a'''(v)\Big);
\]
the second equality holds by \eqref{eq:Upsdef}, as $a''(v)=2a'(v)\,\mathsf w(v)$ by \eqref{eq:efX}. A determinant with two equal columns vanishes; so, by \eqref{eq:elldef}, $\ell_{v_0}\big(\Upsilon'(v_0)\big)=\det\big(\Upsilon'(v_0),\mathbf g(v_0),\Upsilon'(v_0)\big)=0$, $\ell_{v_0}\big(\mathbf g(v_0)\big)=0$ and $\ell_{v_0}\big(\Upsilon''(v_0)\big)=2a'(v_0)\,\ell_{v_0}\big(\mathbf g(v_0)\big)=0$. The other two values we compute with \eqref{eq:ellcoef}. For $\Upsilon'''(v_0)$ the terms with the factor $v_0$ cancel, and we use $\mathsf w(v_0)=a''(v_0)/(2a'(v_0))$:
\[
\begin{aligned}
\ell_{v_0}\big(\Upsilon'''(v_0)\big)&=\big(1+\tfrac12v_0\,\mathsf w(v_0)\big)a'''(v_0)-\mathsf w(v_0)\big(\tfrac52a''(v_0)+\tfrac12v_0\,a'''(v_0)\big)\\
&=a'''(v_0)-\frac{5a''(v_0)^2}{4a'(v_0)}=-\frac{5a''(v_0)^2-4a'(v_0)\,a'''(v_0)}{4a'(v_0)}.
\end{aligned}
\]
Finally, as $\mathbf n(v)=(1,0,\frac12v)$, $\ell_{v_0}\big(\mathbf n(v)\big)=1+\frac12v_0\,\mathsf w(v_0)-\frac12v\,\mathsf w(v_0)$ for $v\in I$.
\end{proof}

\begin{remark}[the osculating plane]\label{rem:osc}
The vectors $\Upsilon'(v_0)$ and $\Upsilon''(v_0)=2a'(v_0)\,\mathbf g(v_0)$ span the osculating plane of the curve $\Upsilon$ at the point $\Upsilon(v_0)$; by Lemma~\ref{lem:osc}(b), the affine function $y\mapsto\ell_{v_0}\big(y-\Upsilon(v_0)\big)$ vanishes on it. By Lemma~\ref{lem:osc}, $\ell_{v_N}\big(\red(N)-\Upsilon(v_N)\big)=\mathsf f(N)$: the number $\mathsf f(N)$ is the height of $\red(N)$ above the osculating plane of $\Upsilon$ at the point $\Upsilon(v_N)$. The curve itself leaves this plane at third order, $\ell_{v_0}\big(\Upsilon(v_0+\tau)-\Upsilon(v_0)\big)=-\frac{\Delta(v_0)}{24a'(v_0)}\tau^3+o(\tau^3)$, so $\Delta$ is, up to a factor, the torsion $\det(\Upsilon',\Upsilon'',\Upsilon''')=-\frac12\Delta$ of $\Upsilon$; for the laws with $\Delta\equiv0$ of \S\ref{sec:inapprox}, $\Upsilon$ lies in a plane. A splitting replaces $\red(N)$ by a weighted average of two points on a straight chord (see \eqref{eq:redbalance} below), and a linear function, such as the height, is conserved on average. This is how the proof of Theorem~\ref{thm:onestep} computes $\mathsf f$ at the new points.
\end{remark}

It remains to choose $r$, $s$ and $m$ such that $\mathsf e(N')$ and $\mathsf f(N')$ are small for the four points $N'$.

\subsection{One step}\label{ss:onestep}

Throughout the rest of this section we use the following standing assumptions. Let $I\subset\R$ be an open interval, let $a\in C^3(I)$ with $a'(v)>0$ for $v\in I$, let $F$ be a primitive of $a$, and let $v_*\in I$. We assume that $\Delta(v_*)\ne0$ (see \eqref{eq:Delta}).
Fix $\delta\in(0,1]$ such that the intervals
\begin{equation}\label{eq:intervals}
J=[v_*-2\delta,v_*+2\delta],\qquad J'=[v_*-\delta,v_*+\delta]
\end{equation}
satisfy $J\subset I$ and $\Delta(v)\ne0$ for $v\in J$. In particular, $J$ contains every number whose distance from $J'$ is at most $\delta$.
As $a\in C^3(I)$ and $a'(v)>0$ for $v\in I$, the function $v\mapsto\mathsf w(v)=a''(v)/(2a'(v))$ of \eqref{eq:efX} is of class $C^1$ on $I$, and the function
\begin{equation}\label{eq:kappadef}
\kappa(v)=\frac{\Delta(v)}{24\,a'(v)}\qquad(v\in I),
\end{equation}
with the number $\Delta(v)=5a''(v)^2-4a'(v)\,a'''(v)$ of \eqref{eq:Delta}, is continuous on $I$; and $\kappa(v)\ne0$ for $v\in J$, as $\Delta(v)\ne0$ for $v\in J$ by the choice of $\delta$ in \eqref{eq:intervals}. We use the positive constants
\begin{equation}\label{eq:maxmin}
c_1=\min_{v\in J}a'(v),\qquad C_1=\max_{v\in J}a'(v),\qquad c_2=\min_{v\in J}|\kappa(v)| .
\end{equation}

\begin{theorem}[one step]\label{thm:onestep}
There are $\alpha,e_0\in(0,1]$ and $C_{\mathrm T}\ge1$, depending only on $a$ and $J$, with the following property. Let $N\in\HH$ satisfy, with the interval $J'$ of \eqref{eq:intervals}, the numbers $\mathsf e(N)$, $\mathsf f(N)$ of \eqref{eq:efX} and the offset $\off(N)$ of \eqref{eq:offset},
\begin{equation}\label{eq:onestephyp}
v_N\in J',\qquad0<\mathsf e(N)\le e_0,\qquad|\mathsf f(N)|\le\alpha\,\mathsf e(N)^{3/2},\qquad|\off(N)|\le\alpha\,\mathsf e(N).
\end{equation}
Then there are points $N_1,N_2,N_3,N_4\in\HH$ such that $N$ lies in $L_2(\{N_1,N_2,N_3,N_4\})$ (Definition~\ref{def:laminates}), and every $N'\in\{N_1,N_2,N_3,N_4\}$ has $v_{N'}\in J$ and
\begin{equation}\label{eq:onestepbounds}
\begin{gathered}
0<\mathsf e(N')\le\tfrac14\mathsf e(N),\qquad|\mathsf f(N')|<\alpha\,\mathsf e(N')^{3/2},\qquad\off(N')=0,\\
|u_{N'}-u_N|\le C_{\mathrm T}\sqrt{\mathsf e(N)},\qquad|v_{N'}-v_N|\le C_{\mathrm T}\sqrt{\mathsf e(N)} .
\end{gathered}
\end{equation}
\end{theorem}

{So the energy excess of each of the four points is at most a quarter of that of $N$, and each of them satisfies the hypothesis \eqref{eq:onestephyp} again if its $(2,2)$ entry lies in $J'$.}

\begin{figure}[ht]
\centering
\includegraphics[width=0.8\textwidth]{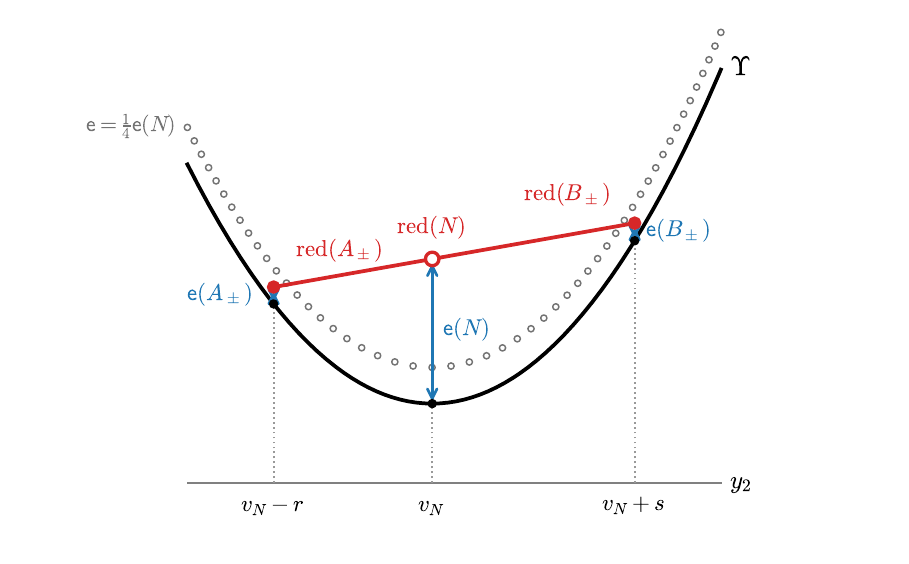}
\caption{The splitting of Theorem~\ref{thm:onestep} in the reduced space $\R^3$, projected to the plane of the coordinates $(y_2,y_3)$, with the unit $b=\sqrt{\mathsf e(N)}$ on the $y_2$-axis and the unit $b^2$ on the $y_3$-axis. Drawn for $a(v)=v+v^3$ and $F(v)=\frac12v^2+\frac14v^4$, so that $\Delta(0)=-24$, and for the point $N$ with $v_N=0$, $u_N=0$, $\off(N)=0$, $\mathsf e(N)=b^2$ and $\mathsf f(N)=\frac15b^3$, where $b=\frac1{10}$; the numbers $r$, $s$ and $m$ are those of \eqref{eq:rs} and \eqref{eq:mchoice}. The map $\red$ of \eqref{eq:reddef} forgets $u_N$ and the offset, so $\red(A_+)=\red(A_-)$ and $\red(B_+)=\red(B_-)$. So, in the reduced space, the splitting of Lemma~\ref{lem:segment} is the straight chord (red) from $\red(A_\pm)$ to $\red(B_\pm)$, and $\red(N)$ is its point with the weights $\frac s{r+s}$ and $\frac r{r+s}$, by \eqref{eq:redbalance}. The black curve is $\Upsilon$. Over each of the numbers $v=v_N-r$, $v_N$, $v_N+s$, a blue segment joins $\Upsilon(v)$ to the reduced point $\red(N')$ of the point $N'\in\{A_\pm,N,B_\pm\}$ with $v_{N'}=v$. By Lemma~\ref{lem:osc}(a), this segment is the projection of $\mathsf e(N')\,\mathbf g(v)+\mathsf f(N')\,\mathbf n(v)$; its length differs from $\mathsf e(N')$ by less than $2$ per cent here, and it is $\mathsf e(N)$ at $v=v_N=0$. The ends of the chord have $\mathsf e(A_\pm)\approx0.1\,b^2$ and $\mathsf e(B_\pm)\approx0.1\,b^2$. They lie below the curve of small circles, which marks the bound $\mathsf e(N')\le\frac14\mathsf e(N)$ of Theorem~\ref{thm:onestep}: it consists of the points $\Upsilon(v)+\frac14\mathsf e(N)\,\mathbf g(v)$, for which $\mathsf e=\frac14\mathsf e(N)$ and $\mathsf f=0$.}
\label{fig:onestepexcess}
\end{figure}

\begin{figure}[ht]
\centering
\includegraphics[width=0.8\textwidth]{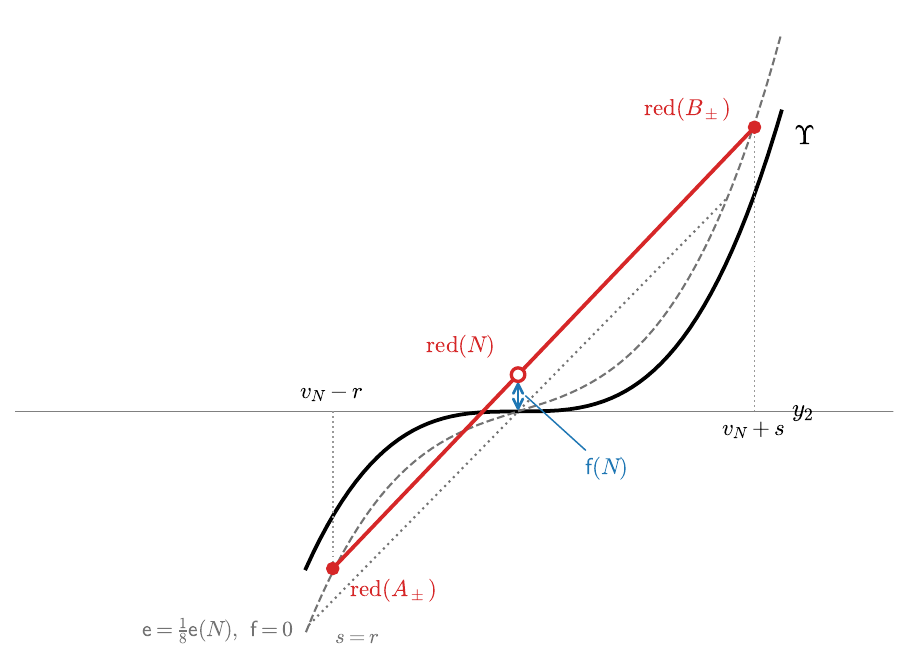}
\caption{The splitting of Figure~\ref{fig:onestepexcess} (the same $a$, $N$, $r$, $s$ and $m$), seen along the osculating plane of $\Upsilon$ at the point $\Upsilon(v_N)$. The horizontal coordinate is $y_2$, with the unit $b$; the vertical coordinate is the height $\ell_{v_N}\big(y-\Upsilon(v_N)\big)$ above this plane, with the linear form $\ell_{v_N}$ of \eqref{eq:elldef} and the unit $b^3$. For this $a$ and $v_N=0$, $\Upsilon(v_N)=0$ and, by \eqref{eq:ellcoef}, the height is $y_1-y_2$. As the height is a linear function of $y$, the chord (red) stays straight, and $\red(N)$ is at the height $\mathsf f(N)$ (blue), by \eqref{eq:ellredN}. The curve $\Upsilon$ (black) has the height $\chi_1(\tau)=\tau^3$ over $y_2=v_N+\tau$, with $\chi_1$ of \eqref{eq:chidef}: it leaves the osculating plane at third order, with the coefficient $-\kappa(v_N)=1$ of \eqref{eq:kappadef}. The dashed curve consists of the points $\Upsilon(v)+\frac18\mathsf e(N)\,\mathbf g(v)$, where $\mathsf e=\frac18\mathsf e(N)$ and $\mathsf f=0$; the ends of the chord lie close to it, because $\mathsf e(A_\pm)$ and $\mathsf e(B_\pm)$ are close to $\frac18b^2$ and $\mathsf f_*\approx-0.004\,b^3$ (Steps~3 and~5 of the proof). The dotted chord with $s=r=\sqrt{rs}$ and ends on the dashed curve passes through the point of height $0$ over $v_N$. The choice of $s-r$ in \eqref{eq:rs} tilts the chord so that it passes through $\red(N)$; this is possible because $\kappa(v_N)\ne0$.}
\label{fig:onestepheight}
\end{figure}

{\emph{The strategy.} Put $b=\sqrt{\mathsf e(N)}$. Lemma~\ref{lem:segment} splits $N$ into four points $A_\pm$ and $B_\pm$ of offset $0$, whose $(2,2)$ entries are the \emph{nodes} $v_N-r$ and $v_N+s$; by Lemma~\ref{lem:segment}(a), their numbers $\mathsf e$ and $\mathsf f$ are $\mathsf D(v)$ and $\mathsf D'(v)-\mathsf w(v)\,\mathsf D(v)$ at the nodes $v$, with the explicit function $\mathsf D=\mathsf Q-F$ of \eqref{eq:Qdef}. We take $r$ and $s$ of order $b$ and $m$ close to $a'(v_N)$. By Taylor's formula, $\mathsf D(v)=b^2-a'(v_N)\,rs+O(b^3)$ at the nodes, so the choice $rs=\frac{7b^2}{8a'(v_N)}$ makes $\mathsf e(N')=\frac18b^2+O(b^3)$ at the four points $N'$ (Figure~\ref{fig:onestepexcess}). The numbers $\mathsf f$ at the two nodes are affine functions of $m$, and we take $m$ such that they are equal, with the common value $\mathsf f_*$. To find $\mathsf f_*$, we apply the linear form $\ell_{v_N}$ of \eqref{eq:elldef}, which measures heights above the osculating plane of $\Upsilon$ (Remark~\ref{rem:osc}), to the identity $\red(N)=\frac s{r+s}\red(A_+)+\frac r{r+s}\red(B_+)$. By Lemma~\ref{lem:osc}, this gives $\mathsf f(N)=\mathsf f_*-\kappa(v_N)\,rs\,(s-r)+o(b^3)$. As $\kappa(v_N)\ne0$, the choice $s-r=-\mathsf f(N)/(\kappa(v_N)\,rs)$ makes $\mathsf f_*=o(b^3)$ (Figure~\ref{fig:onestepheight}), which is less than $\alpha\,\mathsf e(N')^{3/2}$, about $\alpha\,8^{-3/2}b^3$, if $b$ is small; and the split exists, because $|\off(N)|\le\alpha\,b^2\le m^{3/2}rs$ by the choice of $\alpha$.}

\begin{proof}[Proof of Theorem~\ref{thm:onestep}]
\begingroup
With the constants of \eqref{eq:maxmin}, let
\begin{equation}\label{eq:alphachoice}
\alpha=\min\Big\{1,\ \frac{c_1^{3/2}}{4\,C_1}\Big\}.
\end{equation}
Let $N$ satisfy \eqref{eq:onestephyp}, with a number $e_0\in(0,1]$ that we choose at the end. Put
\begin{equation}\label{eq:bdef}
b=\sqrt{\mathsf e(N)}\in(0,\sqrt{e_0}\,],\qquad\text{so that}\qquad\mathsf e(N)=b^2 .
\end{equation}
By \eqref{eq:bdef}, \eqref{eq:onestephyp} gives $|\mathsf f(N)|\le\alpha\,b^3$ and $|\off(N)|\le\alpha\,b^2$.
Below, $O(b^k)$ denotes a number of absolute value at most a constant times $b^k$, and $o(b^k)$ a number of absolute value at most $\varpi(b)\,b^k$ with $\varpi(b)\to0$ as $b\to0$. The constants and the functions $\varpi$ depend only on $a$ and $J$. The statements with these symbols hold for all $b$ that are smaller than a positive number that depends only on $a$ and $J$. The functions $a$, $a'$, $a''$, $a'''$, $\mathsf w$ and $\mathsf w'$ are continuous on $I$, hence bounded on the compact interval $J$; so the coefficients of the linear form $\ell_{v_N}$ in \eqref{eq:ellcoef} are bounded for $v_N\in J$.

\emph{The choice of $r$ and $s$.} Let $r,s>0$ be numbers with
\begin{equation}\label{eq:rs}
rs=\frac{7\,b^2}{8\,a'(v_N)},\qquad
s-r=-\frac{\mathsf f(N)}{\kappa(v_N)\,rs} .
\end{equation}
Such numbers exist: with the values of $rs$ and $s-r$ prescribed by \eqref{eq:rs}, the two numbers
\[
\tfrac12\Big(\sqrt{(s-r)^2+4rs}\mp(s-r)\Big)
\]
are positive, as the square root is larger than $|s-r|$, and they have the product $rs$ and the difference $s-r$. We show that $r$ and $s$ are of order $b$. As $v_N\in J'\subset J$, \eqref{eq:maxmin} gives $c_1\le a'(v_N)\le C_1$ and $|\kappa(v_N)|\ge c_2$. So, by the first equation of \eqref{eq:rs}, $\frac7{8C_1}b^2\le rs\le\frac7{8c_1}b^2$. As $|\mathsf f(N)|\le\alpha\,b^3\le b^3$, the second equation of \eqref{eq:rs} gives $|s-r|\le\frac{8\,C_1}{7\,c_2}\,b$. {So $(r+s)^2=(s-r)^2+4rs\le\big(\frac{64\,C_1^2}{49\,c_2^2}+\frac7{2c_1}\big)b^2$, that is, with
\begin{equation}\label{eq:C0}
C_0=\Big(\frac{64\,C_1^2}{49\,c_2^2}+\frac7{2c_1}\Big)^{1/2},
\end{equation}
which depends only on $a$ and $J$, and as $0<r,s<r+s$,
\begin{equation}\label{eq:rsorder}
0<r,s<r+s\le C_0b,\qquad |s-r|\le C_0b,\qquad rs\le C_0^2b^2;
\end{equation}
in particular $r$, $s$, $s-r$ are $O(b)$ and $rs=O(b^2)$.}

From now on we assume $C_0b\le\delta$; the choice of $e_0$ in the conclusion ensures this. As $v_N\in J'$, every number $v$ with $|v-v_N|\le C_0b$ lies in $J\subset I$, because, by \eqref{eq:intervals}, $J$ contains all numbers whose distance from $J'$ is at most $\delta$. In particular, by \eqref{eq:rsorder}, every number between $v_N-r$ and $v_N+s$ lies in $J$.

\emph{Step 1: the function $\mathsf D_0$.} For every $m\in\R$, let $\mathsf Q$ and $\mathsf D$ be as in \eqref{eq:Qdef}, with $r$ and $s$ of \eqref{eq:rs}, and let $\mathsf D_0$ denote the function $\mathsf D$ for $m=a'(v_N)$. By \eqref{eq:Qdef}, $\mathsf Q(v)$ depends on $m$ only through the term $m\big(\frac12(v-v_N)^2-rs\big)$; so
\begin{equation}\label{eq:DD0}
\mathsf D(v)=\mathsf D_0(v)+\big(m-a'(v_N)\big)\big(\tfrac12(v-v_N)^2-rs\big)\qquad(v\in I).
\end{equation}
\emph{We show that, for every number $\tau$ with $|\tau|\le C_0b$,}
\begin{equation}\label{eq:D0sizes}
\mathsf D_0(v_N+\tau)=\tfrac18b^2+O(b^3),\qquad\mathsf D_0'(v_N+\tau)=O(b^2),\qquad\mathsf D_0''(v_N+\tau)=O(b).
\end{equation}
By \eqref{eq:Dprops} with $\mathsf e(N)=b^2$ (see \eqref{eq:bdef}) and $m=a'(v_N)$, and as $a'(v_N)\,rs=\frac78b^2$ by the first equation of \eqref{eq:rs},
\[
\begin{gathered}\mathsf D_0(v_N)=b^2-a'(v_N)\,rs=b^2-\tfrac78b^2=\tfrac18b^2,\qquad\mathsf D_0'(v_N)=\mathsf w(v_N)\,b^2+\mathsf f(N),\\\mathsf D_0''(v)=a'(v_N)-a'(v)\qquad(v\in I).\end{gathered}
\]
As $|\mathsf f(N)|\le\alpha\,b^3\le b^3$ and $\mathsf w(v)$ is bounded for $v\in J$, $\mathsf D_0'(v_N)=O(b^2)$. As $a''(v)$ is bounded for $v\in J$, the mean value theorem gives $\mathsf D_0''(\bar v)=O(b)$ for every $\bar v$ between $v_N$ and $v_N+\tau$, which lies in $J$. So Taylor's formula, with numbers $\bar v$ and $\bar v'$ between $v_N$ and $v_N+\tau$, gives
\[
\begin{aligned}\mathsf D_0(v_N+\tau)&=\mathsf D_0(v_N)+\mathsf D_0'(v_N)\,\tau+\tfrac12\mathsf D_0''(\bar v)\,\tau^2=\tfrac18b^2+O(b^3),\\\mathsf D_0'(v_N+\tau)&=\mathsf D_0'(v_N)+\mathsf D_0''(\bar v')\,\tau=O(b^2).\end{aligned}
\]

\emph{Step 2: the choice of $m$.} For $m\in\R$ and $\tau\in[-r,s]$ let
\begin{equation}\label{eq:Gdef}
\mathsf G_m(\tau)=\mathsf D'(v_N+\tau)-\mathsf w(v_N+\tau)\,\mathsf D(v_N+\tau),
\end{equation}
with the function $\mathsf D$ for this $m$. \emph{We show: if $b$ is small, there is exactly one $m\in\R$ with}
\begin{equation}\label{eq:mchoice}
\mathsf G_m(-r)=\mathsf G_m(s),
\end{equation}
\emph{and this number satisfies}
\begin{equation}\label{eq:mapprox}
m-a'(v_N)=O(b),\qquad\tfrac12c_1\le m\le2C_1 .
\end{equation}
We differentiate \eqref{eq:DD0}: $\mathsf D'(v)=\mathsf D_0'(v)+\big(m-a'(v_N)\big)(v-v_N)$ for $v\in I$. At $v=v_N+\tau$, where $v-v_N=\tau$, \eqref{eq:DD0} and this formula give
\[
\mathsf D(v_N+\tau)=\mathsf D_0(v_N+\tau)+\big(m-a'(v_N)\big)\big(\tfrac12\tau^2-rs\big),\qquad\mathsf D'(v_N+\tau)=\mathsf D_0'(v_N+\tau)+\big(m-a'(v_N)\big)\,\tau .
\]
We insert these two formulas in \eqref{eq:Gdef} and collect the terms with the factor $m-a'(v_N)$:
\[
\mathsf G_m(\tau)=\Big(\mathsf D_0'(v_N+\tau)-\mathsf w(v_N+\tau)\,\mathsf D_0(v_N+\tau)\Big)+\big(m-a'(v_N)\big)\Big(\tau-\mathsf w(v_N+\tau)\big(\tfrac12\tau^2-rs\big)\Big).
\]
For $m=a'(v_N)$ the function $\mathsf D$ is $\mathsf D_0$; so, by \eqref{eq:Gdef}, the first bracket is $\mathsf G_{a'(v_N)}(\tau)$, and
\begin{equation}\label{eq:Gaffine}
\mathsf G_m(\tau)=\mathsf G_{a'(v_N)}(\tau)+\big(m-a'(v_N)\big)\Big(\tau-\mathsf w(v_N+\tau)\big(\tfrac12\tau^2-rs\big)\Big) .
\end{equation}
At $\tau=s$ and at $\tau=-r$, \eqref{eq:Gaffine} reads
\[
\begin{aligned}
\mathsf G_m(s)&=\mathsf G_{a'(v_N)}(s)+\big(m-a'(v_N)\big)\Big(s-\mathsf w(v_N+s)\big(\tfrac12s^2-rs\big)\Big),\\
\mathsf G_m(-r)&=\mathsf G_{a'(v_N)}(-r)+\big(m-a'(v_N)\big)\Big(-r-\mathsf w(v_N-r)\big(\tfrac12r^2-rs\big)\Big).
\end{aligned}
\]
We subtract the second line from the first:
\[
\begin{aligned}
\mathsf G_m(s)-\mathsf G_m(-r)&=\mathsf G_{a'(v_N)}(s)-\mathsf G_{a'(v_N)}(-r)\\
&\qquad+\big(m-a'(v_N)\big)\Big(r+s-\mathsf w(v_N+s)\big(\tfrac12s^2-rs\big)+\mathsf w(v_N-r)\big(\tfrac12r^2-rs\big)\Big).
\end{aligned}
\]
So \eqref{eq:mchoice} is the linear equation
\begin{equation}\label{eq:mlinear}
\begin{gathered}\big(m-a'(v_N)\big)\,\mathsf P=\mathsf G_{a'(v_N)}(-r)-\mathsf G_{a'(v_N)}(s),\qquad\text{where}\\\mathsf P=r+s-\mathsf w(v_N+s)\big(\tfrac12s^2-rs\big)+\mathsf w(v_N-r)\big(\tfrac12r^2-rs\big).\end{gathered}
\end{equation}
\emph{We claim that, if $b$ is small, $\mathsf P\ge\frac12(r+s)$ and $\big|\mathsf G_{a'(v_N)}(s)-\mathsf G_{a'(v_N)}(-r)\big|\le O(b)\,(r+s)$.} To see this, note first that $|\frac12s^2-rs|\le(r+s)^2$ and likewise $|\frac12r^2-rs|\le(r+s)^2$; as $\mathsf w(v)$ is bounded for $v\in J$ and $r+s\le C_0b$ by \eqref{eq:rsorder}, $\mathsf P=(r+s)\big(1+O(b)\big)\ge\frac12(r+s)$. Next, $\tau\mapsto\mathsf G_{a'(v_N)}(\tau)=\mathsf D_0'(v_N+\tau)-\mathsf w(v_N+\tau)\,\mathsf D_0(v_N+\tau)$ is of class $C^1$ on $[-r,s]$, as $\mathsf D_0\in C^4(I)$ and $\mathsf w\in C^1(I)$, with the derivative $\mathsf D_0''-\mathsf w'\,\mathsf D_0-\mathsf w\,\mathsf D_0'$ at $v_N+\tau$. This derivative is $O(b)$, by \eqref{eq:D0sizes} and as $\mathsf w(v)$ and $\mathsf w'(v)$ are bounded for $v\in J$. The mean value theorem gives the second part of the claim.

By the claim, \eqref{eq:mlinear} has exactly one solution $m$, and $|m-a'(v_N)|\le O(b)\,(r+s)/\big(\frac12(r+s)\big)=O(b)$. This is the first part of \eqref{eq:mapprox}. As $c_1\le a'(v_N)\le C_1$ by \eqref{eq:maxmin}, it gives $\frac12c_1\le m\le2C_1$ if $b$ is small. So $m>0$.

\emph{Step 3: the four points and their energy excesses.} Here $r,s>0$ by \eqref{eq:rs}, $m>0$ by \eqref{eq:mapprox}, and $v_N-r$ and $v_N+s$ lie in $J\subset I$. So Lemma~\ref{lem:segment} applies to $N$, $r$, $s$ and $m$, with the function $\mathsf D$ for the $m$ of Step~2. Let $A_\pm=Y_\pm(-r)$ and $B_\pm=Y_\pm(s)$ be its four points, let $N'$ be one of them, and let $\tau=-r$ if $N'=A_\pm$ and $\tau=s$ if $N'=B_\pm$. Then $v_{N'}=v_N+\tau\in J$, and, by \eqref{eq:efAB} and \eqref{eq:Gdef}, $\mathsf e(N')=\mathsf D(v_N+\tau)$ and $\mathsf f(N')=\mathsf G_m(\tau)$. So, by Lemma~\ref{lem:segment}(a), the numbers $\mathsf e(N')$ and $\mathsf f(N')$ depend only on $\tau$: they are the same for $A_+$ and $A_-$ (both have $\tau=-r$), and for $B_+$ and $B_-$ (both have $\tau=s$). By \eqref{eq:mchoice}, the four points have the same number $\mathsf f$, which we denote by $\mathsf f_*$:
\begin{equation}\label{eq:fstar}
\mathsf f(A_+)=\mathsf f(A_-)=\mathsf f(B_+)=\mathsf f(B_-)=\mathsf f_* .
\end{equation}
\emph{We show that, for all four points $N'$,}
\begin{equation}\label{eq:eABsize}
\mathsf e(N')=\tfrac18b^2+O(b^3).
\end{equation}
As $\mathsf e(N')=\mathsf D(v_N+\tau)$, \eqref{eq:DD0} gives $\mathsf e(N')=\mathsf D_0(v_N+\tau)+\big(m-a'(v_N)\big)\big(\frac12\tau^2-rs\big)$. The first term is $\frac18b^2+O(b^3)$ by \eqref{eq:D0sizes}, and the second is $O(b)\,O(b^2)=O(b^3)$ by \eqref{eq:mapprox} and \eqref{eq:rsorder}.

\emph{Step 4: the height above the osculating plane.} For numbers $\tau$ with $v_N+\tau\in I$ we put, with the linear form $\ell_{v_N}$ of \eqref{eq:elldef} and the map $\Upsilon$ and the vectors $\mathbf g(v)$ of \eqref{eq:Upsdef},
\begin{equation}\label{eq:chidef}
\chi_1(\tau)=\ell_{v_N}\big(\Upsilon(v_N+\tau)-\Upsilon(v_N)\big),\qquad\chi_2(\tau)=\ell_{v_N}\big(\mathbf g(v_N+\tau)\big).
\end{equation}
\emph{We show that}
\begin{equation}\label{eq:heightid}
\mathsf f_*=\mathsf f(N)-\frac{s\,\chi_1(-r)+r\,\chi_1(s)}{r+s}-\frac{s\,\mathsf e(A_+)\,\chi_2(-r)+r\,\mathsf e(B_+)\,\chi_2(s)}{r+s} .
\end{equation}
\emph{First, we claim that}
\begin{equation}\label{eq:redbalance}
\red(N)=\frac s{r+s}\,\red(A_+)+\frac r{r+s}\,\red(B_+).
\end{equation}
To see this, note that, by \eqref{eq:reddef} and Lemma~\ref{lem:segment}(a), the components of $\red\big(Y_+(\tau)\big)$ are $N_{11}+m\tau$, $v_N+\tau$ and $\mathsf Q(v_N+\tau)+\frac12(N_{11}+m\tau)(v_N+\tau)$. The first two are linear in $\tau$. The last one is quadratic in $\tau$: by \eqref{eq:Qdef}, $\mathsf Q(v_N+\tau)=\mathsf k(N)-m\,rs+N_{11}\,\tau+\frac12m\,\tau^2$, so its constant term is $\omega_0=\mathsf k(N)-m\,rs+\frac12N_{11}v_N$ and its $\tau^2$ term is $\omega_2\,\tau^2$ with $\omega_2=\frac12m+\frac12m=m$. Here, as in \eqref{eq:weights}, $\omega_0$ and $\omega_2$ denote the coefficients of $1$ and $\tau^2$ of a polynomial $\omega(\tau)=\omega_0+\omega_1\tau+\omega_2\tau^2$. By the second part of \eqref{eq:weights}, the weighted average $\frac s{r+s}\,\omega(-r)+\frac r{r+s}\,\omega(s)$ of such a polynomial is $\omega_0+\omega_2\,rs$. For the two linear components ($\omega_2=0$) this is $N_{11}$, respectively $v_N$; for the quadratic one it is $\mathsf k(N)-m\,rs+\frac12N_{11}v_N+m\,rs=\mathsf k(N)+\frac12N_{11}v_N$. So the right side of \eqref{eq:redbalance} is $\big(N_{11},\,v_N,\,\mathsf k(N)+\frac12N_{11}v_N\big)=\red(N)$.

As the two weights in \eqref{eq:redbalance} have the sum $1$, we may subtract $\Upsilon(v_N)$ from both sides; then we apply the linear form $\ell_{v_N}$. By Lemma~\ref{lem:osc}(a) and by \eqref{eq:ellvalues} with $v_0=v_N$, the left side gives
\begin{equation}\label{eq:ellredN}
\ell_{v_N}\big(\red(N)-\Upsilon(v_N)\big)=\mathsf e(N)\,\ell_{v_N}\big(\mathbf g(v_N)\big)+\mathsf f(N)\,\ell_{v_N}\big(\mathbf n(v_N)\big)=\mathsf f(N).
\end{equation}
Let $N'\in\{A_+,B_+\}$, with $v_{N'}=v_N+\tau$. By Lemma~\ref{lem:osc}(a), applied to $N'$, and as $\mathsf f(N')=\mathsf f_*$ by \eqref{eq:fstar}, we have $\red(N')=\Upsilon(v_N+\tau)+\mathsf e(N')\,\mathbf g(v_N+\tau)+\mathsf f_*\,\mathbf n(v_N+\tau)$. We subtract $\Upsilon(v_N)$:
\[
\red(N')-\Upsilon(v_N)=\big(\Upsilon(v_N+\tau)-\Upsilon(v_N)\big)+\mathsf e(N')\,\mathbf g(v_N+\tau)+\mathsf f_*\,\mathbf n(v_N+\tau).
\]
We apply the linear form $\ell_{v_N}$. By \eqref{eq:chidef}, the first term gives $\chi_1(\tau)$ and the second gives $\mathsf e(N')\,\chi_2(\tau)$; by the last part of \eqref{eq:ellvalues}, with $v_0=v_N$ and $v=v_N+\tau$, $\ell_{v_N}\big(\mathbf n(v_N+\tau)\big)=1-\frac12\mathsf w(v_N)\,\tau$. So
\begin{equation}\label{eq:ellredNprime}
\ell_{v_N}\big(\red(N')-\Upsilon(v_N)\big)=\chi_1(\tau)+\mathsf e(N')\,\chi_2(\tau)+\mathsf f_*\Big(1-\tfrac12\mathsf w(v_N)\,\tau\Big).
\end{equation}
We use \eqref{eq:ellredNprime} for $N'=A_+$, where $\tau=-r$, and for $N'=B_+$, where $\tau=s$, and we take the sum of these two identities with the weights $\frac s{r+s}$ and $\frac r{r+s}$ of \eqref{eq:redbalance}. On the left side of \eqref{eq:ellredNprime}, as $\ell_{v_N}$ is linear and the weights have the sum $1$, \eqref{eq:redbalance} gives
\[
\tfrac s{r+s}\,\ell_{v_N}\big(\red(A_+)-\Upsilon(v_N)\big)+\tfrac r{r+s}\,\ell_{v_N}\big(\red(B_+)-\Upsilon(v_N)\big)=\ell_{v_N}\big(\red(N)-\Upsilon(v_N)\big)=\mathsf f(N),
\]
where the last equality is \eqref{eq:ellredN}. On the right side of \eqref{eq:ellredNprime}, the terms with the factor $\mathsf f_*$ add up to $\mathsf f_*$, because
\[
\tfrac s{r+s}\Big(1+\tfrac12\mathsf w(v_N)\,r\Big)+\tfrac r{r+s}\Big(1-\tfrac12\mathsf w(v_N)\,s\Big)=1+\tfrac12\mathsf w(v_N)\,\frac{sr-rs}{r+s}=1 .
\]
So
\[
\mathsf f(N)=\mathsf f_*+\frac{s\,\chi_1(-r)+r\,\chi_1(s)}{r+s}+\frac{s\,\mathsf e(A_+)\,\chi_2(-r)+r\,\mathsf e(B_+)\,\chi_2(s)}{r+s},
\]
and solving for $\mathsf f_*$ gives \eqref{eq:heightid}.

\emph{Step 5: the number $\mathsf f_*$.} \emph{We show that}
\begin{equation}\label{eq:fB}
\mathsf f(A_\pm)=\mathsf f(B_\pm)=\mathsf f_*=o(b^3).
\end{equation}
\emph{The terms with $\chi_1$.} \emph{We claim that}
\begin{equation}\label{eq:chi1}
\frac{s\,\chi_1(-r)+r\,\chi_1(s)}{r+s}=-\kappa(v_N)\,rs\,(s-r)+o(b^3).
\end{equation}
To see this, note that $\chi_1$ is of class $C^3$, as $\Upsilon$ is, with $\chi_1(0)=0$, $\chi_1'(0)=\ell_{v_N}\big(\Upsilon'(v_N)\big)=0$, $\chi_1''(0)=\ell_{v_N}\big(\Upsilon''(v_N)\big)=0$ and $\chi_1'''(t)=\ell_{v_N}\big(\Upsilon'''(v_N+t)\big)$, by \eqref{eq:ellvalues}. By Taylor's formula with the Lagrange remainder, for $\tau\in\{-r,s\}$ there is a number $\bar\tau$ between $0$ and $\tau$ with
\[
\chi_1(\tau)=\tfrac16\,\ell_{v_N}\big(\Upsilon'''(v_N+\bar\tau)\big)\,\tau^3=-\kappa(v_N)\,\tau^3+\tfrac16\,\ell_{v_N}\big(\Upsilon'''(v_N+\bar\tau)-\Upsilon'''(v_N)\big)\,\tau^3 ;
\]
here $\frac16\ell_{v_N}\big(\Upsilon'''(v_N)\big)=-\frac{\Delta(v_N)}{24\,a'(v_N)}=-\kappa(v_N)$, by \eqref{eq:ellvalues} and \eqref{eq:kappadef}. The components $a'''(v)$, $0$ and $\frac52a''(v)+\frac12v\,a'''(v)$ of $\Upsilon'''(v)$ (see the proof of Lemma~\ref{lem:osc}) are uniformly continuous on $J$, and the coefficients of $\ell_{v_N}$ are bounded; as $\tau=O(b)$, the last term is $o(b^3)$. Finally, $\frac s{r+s}(-r)^3+\frac r{r+s}s^3=\frac{rs\,(s^2-r^2)}{r+s}=rs\,(s-r)$. This proves \eqref{eq:chi1}.

\emph{The terms with $\chi_2$.} \emph{We claim that}
\begin{equation}\label{eq:chi2}
\frac{s\,\mathsf e(A_+)\,\chi_2(-r)+r\,\mathsf e(B_+)\,\chi_2(s)}{r+s}=o(b^3).
\end{equation}
To see this, note that $\chi_2$ is of class $C^1$, as $\mathbf g$ is, with $\chi_2(0)=\ell_{v_N}\big(\mathbf g(v_N)\big)=0$ by \eqref{eq:ellvalues} and $\chi_2'(t)=\ell_{v_N}\big(\mathbf g'(v_N+t)\big)$, where $\mathbf g'(v)=\big(\mathsf w'(v),\,0,\,\frac12\mathsf w(v)+\frac12v\,\mathsf w'(v)\big)$. The components of $\mathbf g'(v)$ are uniformly continuous on $J$ and the coefficients of $\ell_{v_N}$ are bounded; so, by the mean value theorem, $\chi_2(\tau)=\chi_2'(0)\,\tau+o(b)$ for $\tau\in\{-r,s\}$, with $\chi_2'(0)$ bounded. With $\mathsf e(A_+),\mathsf e(B_+)=\frac18b^2+O(b^3)$ (see \eqref{eq:eABsize}), the left side of \eqref{eq:chi2} is therefore $\frac18b^2\,\chi_2'(0)\,\frac{s\,(-r)+r\,s}{r+s}+o(b^3)=o(b^3)$.

We insert \eqref{eq:chi1} and \eqref{eq:chi2} in \eqref{eq:heightid}:
\[
\mathsf f_*=\mathsf f(N)+\kappa(v_N)\,rs\,(s-r)+o(b^3).
\]
The choice of $s-r$ in \eqref{eq:rs} says that $\kappa(v_N)\,rs\,(s-r)=-\mathsf f(N)$. So $\mathsf f_*=o(b^3)$, and, with \eqref{eq:fstar}, this is \eqref{eq:fB}.

\emph{Conclusion.} By \eqref{eq:rsorder}, \eqref{eq:mapprox}, \eqref{eq:eABsize} and \eqref{eq:fB}, we can choose $e_0\in(0,1]$, depending only on $a$ and $J$, such that, for $b\le\sqrt{e_0}$, all statements of Steps~2--5 that were made for small $b$ hold (in particular $\mathsf P\ge\frac12(r+s)$ in Step~2, so the number $m$ of Step~2 exists), $C_0b\le\delta$, $\frac12c_1\le m\le2C_1$, and
\[
\tfrac1{16}b^2\le\mathsf e(A_\pm),\,\mathsf e(B_\pm)\le\tfrac14b^2,\qquad|\mathsf f(A_\pm)|,\,|\mathsf f(B_\pm)|<\tfrac1{64}\alpha\,b^3 .
\]
Let $N_1=A_+$, $N_2=B_+$, $N_3=A_-$ and $N_4=B_-$, and let $N'$ be one of these points. Then $\off(N')=0$ by Lemma~\ref{lem:segment}(a), and $0<\mathsf e(N')\le\frac14\mathsf e(N)$, as $b^2=\mathsf e(N)$ by \eqref{eq:bdef}, and $|\mathsf f(N')|<\frac1{64}\alpha\,b^3$. As $\frac1{64}b^3=\big(\frac1{16}b^2\big)^{3/2}\le\mathsf e(N')^{3/2}$, also $|\mathsf f(N')|<\alpha\,\mathsf e(N')^{3/2}$. By \eqref{eq:redAB}, with $\tau=-r$ or $\tau=s$, $v_{N'}-v_N=\tau$ and $u_{N'}-u_N=\pm\sqrt m\,\tau$. So $|v_{N'}-v_N|\le r+s$, as $r,s>0$, and $|u_{N'}-u_N|\le\sqrt m\,(r+s)\le\sqrt{2C_1}\,(r+s)$, as $m\le2C_1$ by \eqref{eq:mapprox}. {As $r+s\le C_0b$ by \eqref{eq:rsorder} and $b=\sqrt{\mathsf e(N)}$ by \eqref{eq:bdef}, the last two estimates in \eqref{eq:onestepbounds} hold with $C_{\mathrm T}=\max\big\{1,\ (1+\sqrt{2C_1})\,C_0\big\}\ge1$, which depends only on $a$ and $J$.} Finally, we check the hypothesis of Lemma~\ref{lem:segment}(c). We have $m\ge\frac12c_1$, and, by \eqref{eq:rs}, $rs\ge\frac7{8C_1}b^2$. Moreover $\big(\frac12\big)^{3/2}\frac78>\frac14$, $\alpha\le c_1^{3/2}/(4\,C_1)$ by \eqref{eq:alphachoice}, $b^2=\mathsf e(N)$ by \eqref{eq:bdef}, and $|\off(N)|\le\alpha\,\mathsf e(N)$ by \eqref{eq:onestephyp}. So
\[
m^{3/2}rs\ge\Big(\frac{c_1}2\Big)^{3/2}\frac{7\,b^2}{8\,C_1}\ge\frac{c_1^{3/2}}{4\,C_1}\,b^2\ge\alpha\,\mathsf e(N)\ge|\off(N)| .
\]
So $N\in L_2(\{N_1,N_2,N_3,N_4\})$ by Lemma~\ref{lem:segment}(c).
\endgroup
\end{proof}

\section{Iterating the splitting}\label{sec:inapprox}

In this section we iterate Theorem~\ref{thm:onestep}. The sets of the in-approximation are given by inequalities for the coordinates $\mathsf e(N)$, $\mathsf f(N)$, $\off(N)$, $u_N$, $v_N$ of Lemma~\ref{lem:excess}.

\subsection{The in-approximation}

\begin{proposition}[in-approximation]\label{prop:inapprox}
Let $I\subset\R$ be an open interval and $a\in C^3(I)$ with $a'(v)>0$ for $v\in I$. Let $u_*\in\R$, $v_*\in I$, $X_*=X(u_*,v_*)$ (see \eqref{eq:intro-Ka}) and $\varepsilon>0$.
\begin{enumerate}[label=(\alph*)]
\item If every neighborhood of $v_*$ contains some $v$ with $\Delta(v)\ne0$, there are a compact set $\K'\subset\K_a\cap B_\varepsilon(X_*)$ and an in-approximation $\mathcal U_1,\mathcal U_2,\dots$ of $\K'$ relative to $\HH$ (Definition~\ref{def:laminates}) with $\mathcal U_1$ nonempty, relatively open in $\HH$, contained in $B_\varepsilon(X_*)$ and disjoint from $\K_a$.
\item If $\Delta(v_*)\ne0$, the in-approximation in (a) can be chosen so that, for some $e_1>0$, $\mathcal U_1$ contains, for all $e\in(0,e_1)$, the point
\begin{equation}\label{eq:inapproxpoint}
(e,\ 0,\ 0,\ u_*,\ v_*)_a
\end{equation}%
of Lemma~\ref{lem:excess}, that is, the point $N$ with $\mathsf e(N)=e$, $\mathsf f(N)=\off(N)=0$, $u_N=u_*$ and $v_N=v_*$.
\end{enumerate}
\end{proposition}

\begin{proof}
We first prove (b). The standing assumptions of \S\ref{ss:onestep} hold for some $\delta\in(0,1]$, because $v\mapsto\Delta(v)$ is continuous and $\Delta(v_*)\ne0$. Let $\alpha$, $e_0$ and $C_{\mathrm T}$ be the constants of Theorem~\ref{thm:onestep}.

\emph{The strategy.} Theorem~\ref{thm:onestep} splits a point $N$ into four points $N'$ of the same kind with $\mathsf e(N')\le\frac14\mathsf e(N)$, and it changes $u_N$ and $v_N$ by at most $C_{\mathrm T}\sqrt{\mathsf e(N)}$. So the split can be repeated. As $\sqrt{\mathsf e(N')}\le\frac12\sqrt{\mathsf e(N)}$, the bound for the change is halved in every step, and in all further steps together these two numbers change by at most $\big(1+\frac12+\frac14+\dots\big)C_{\mathrm T}\sqrt{\mathsf e(N)}=2C_{\mathrm T}\sqrt{\mathsf e(N)}$. This is why this number appears in the definition \eqref{eq:iterrec} of the sets.

\emph{The sets.} By Lemma~\ref{lem:excess}, the point $(e,f,\theta,u,v)_a$ depends continuously on $(e,f,\theta,u,v)$, and $(0,0,0,u_*,v_*)_a=X_*$. So there are $\mathsf R\in(0,\delta)$ and $e_1\in(0,e_0]$ such that
\begin{equation}\label{eq:smallbox}
\begin{gathered}
\big|(e,f,\theta,u,v)_a-X_*\big|<\varepsilon\\
\text{if }\ |e|,|f|,|\theta|\le e_1,\quad|u-u_*|\le\mathsf R,\quad|v-v_*|\le\mathsf R .
\end{gathered}
\end{equation}
This remains true if we make $e_1$ smaller, so we can also assume that
\begin{equation}\label{eq:e1choice}
2\,C_{\mathrm T}\sqrt{e_1}\le\mathsf R .
\end{equation}
Let
\begin{equation*}
\K'=\{X(u,v):\ |u-u_*|\le\mathsf R,\ |v-v_*|\le\mathsf R\},
\end{equation*}
and for $j\ge1$ let $\mathcal U_j$ be the set of all $N\in\HH$ with $v_N\in J$ and
\begin{equation}\label{eq:iterrec}
\begin{gathered}
0<\mathsf e(N)<4^{1-j}e_1,\qquad|\mathsf f(N)|<\alpha\,\mathsf e(N)^{3/2},\qquad|\off(N)|<\alpha\,\mathsf e(N),\\
|u_N-u_*|+2\,C_{\mathrm T}\sqrt{\mathsf e(N)}<\mathsf R,\qquad|v_N-v_*|+2\,C_{\mathrm T}\sqrt{\mathsf e(N)}<\mathsf R .
\end{gathered}
\end{equation}

\emph{First properties.} The set $\K'$ is compact, as $X$ is continuous. Let $N\in\mathcal U_j$. Then $|v_N-v_*|<\mathsf R<\delta$ by \eqref{eq:iterrec}, {so $v_N$ lies in the interior of $J'\subset J$ (see \eqref{eq:intervals}).} As $\mathsf e$, $\mathsf f$ and $\off$ are continuous and the inequalities in \eqref{eq:iterrec} are strict, $\mathcal U_j$ is relatively open in $\HH$. As $\alpha\le1$ and $\mathsf e(N)<e_1\le1$, the numbers $|\mathsf f(N)|$ and $|\off(N)|$ are at most $\mathsf e(N)<e_1$: by \eqref{eq:iterrec}, $|\mathsf f(N)|<\alpha\,\mathsf e(N)^{3/2}\le\mathsf e(N)$ and $|\off(N)|<\alpha\,\mathsf e(N)\le\mathsf e(N)$. Also $|u_N-u_*|<\mathsf R$ and $|v_N-v_*|<\mathsf R$. So $\mathcal U_j\subset B_\varepsilon(X_*)$ by \eqref{eq:smallbox}. In the same way $\K'\subset\K_a\cap B_\varepsilon(X_*)$, because $X(u,v)=(0,0,0,u,v)_a$. Finally, $\mathcal U_j$ is disjoint from $\K_a$, because $\mathsf e(N)>0$ for $N\in\mathcal U_j$ and $\mathsf e(N)=0$ for $N\in\K_a$ with $v_N\in J$ (Lemma~\ref{lem:excess}).

\emph{Splitting.} We show that $\mathcal U_j\subset L_2(\mathcal U_{j+1})$. Let $N\in\mathcal U_j$. {As shown under ``First properties'', $v_N\in J'$; by \eqref{eq:iterrec}, $0<\mathsf e(N)<e_1\le e_0$;} and $|\mathsf f(N)|$ and $|\off(N)|$ satisfy the bounds of \eqref{eq:onestephyp}. So $N$ satisfies the hypothesis \eqref{eq:onestephyp} of Theorem~\ref{thm:onestep}. Let $N_1,N_2,N_3,N_4$ be the points that the theorem gives, so that $N\in L_2(\{N_1,N_2,N_3,N_4\})$, and let $N'$ be one of them. We check the conditions \eqref{eq:iterrec} for $N'$ and $j+1$. By \eqref{eq:onestepbounds}, $v_{N'}\in J$, $\off(N')=0$, $|\mathsf f(N')|<\alpha\,\mathsf e(N')^{3/2}$ and
\[
0<\mathsf e(N')\le\tfrac14\mathsf e(N)<4^{-j}e_1 .
\]
In particular $\sqrt{\mathsf e(N')}\le\frac12\sqrt{\mathsf e(N)}$. As $|u_{N'}-u_N|\le C_{\mathrm T}\sqrt{\mathsf e(N)}$ by \eqref{eq:onestepbounds}, and by the condition \eqref{eq:iterrec} for $N$, which gives the last inequality,
\[
|u_{N'}-u_*|+2\,C_{\mathrm T}\sqrt{\mathsf e(N')}\le|u_N-u_*|+C_{\mathrm T}\sqrt{\mathsf e(N)}+C_{\mathrm T}\sqrt{\mathsf e(N)}<\mathsf R ,
\]
and the same estimate holds with $v$ in place of $u$. So $N'\in\mathcal U_{j+1}$, and $N\in L_2(\mathcal U_{j+1})$.

\emph{Distance to $\K'$.} Let $N\in\mathcal U_j$. The points $N$ and $X(u_N,v_N)=(0,0,0,u_N,v_N)_a$ have the same $(1,2)$ and $(2,2)$ entries, and $X(u_N,v_N)\in\K'$ (as $|u_N-u_*|<\mathsf R$ and $|v_N-v_*|<\mathsf R$ by \eqref{eq:iterrec}). As shown under ``First properties'', $|\mathsf f(N)|$ and $|\off(N)|$ are at most $\mathsf e(N)$, and $0<\mathsf e(N)<4^{1-j}e_1$ by \eqref{eq:iterrec}; so the three numbers $|\mathsf e(N)|$, $|\mathsf f(N)|$ and $|\off(N)|$ are less than $4^{1-j}e_1$. {By \eqref{eq:exrest} for $N$ and for $X(u_N,v_N)$, the $(1,1)$ entries differ by $\mathsf w(v_N)\,\mathsf e(N)+\mathsf f(N)$, the $(3,1)$ entries by $\off(N)+u_N\big(\mathsf w(v_N)\,\mathsf e(N)+\mathsf f(N)\big)$, the $(3,2)$ entries by $\mathsf e(N)$, and the other entries agree:
\[
N-X(u_N,v_N)=\big(\mathsf w(v_N)\,\mathsf e(N)+\mathsf f(N)\big)\big(E_{11}+u_N\,E_{31}\big)+\off(N)\,E_{31}+\mathsf e(N)\,E_{32} .
\]
Let $W=\max_{v\in J}|\mathsf w(v)|$. As $v_N\in J$, $|u_N|<|u_*|+\mathsf R$ and $|E_{11}+u_N\,E_{31}|\le1+|u_N|$, and by these bounds on $|\mathsf e(N)|$, $|\mathsf f(N)|$ and $|\off(N)|$, this gives
\[
|N-X(u_N,v_N)|\le\Big((W+1)\big(1+|u_*|+\mathsf R\big)+2\Big)\,4^{1-j}e_1 .
\]} So $\sup_{N\in\mathcal U_j}|N-X(u_N,v_N)|\to0$ as $j\to\infty$, and $\mathcal U_1,\mathcal U_2,\dots$ is an in-approximation of $\K'$ relative to $\HH$ (Definition~\ref{def:laminates}).

\emph{The points \eqref{eq:inapproxpoint}.} Let $0<e<e_1$. The point \eqref{eq:inapproxpoint} satisfies \eqref{eq:iterrec} for $j=1$, because its energy excess is $e\in(0,e_1)$, its numbers $\mathsf f$ and $\off$ are $0$, its $(1,2)$ and $(2,2)$ entries are $u_*$ and $v_*$, and $2\,C_{\mathrm T}\sqrt e<2\,C_{\mathrm T}\sqrt{e_1}\le\mathsf R$ by \eqref{eq:e1choice}. So it lies in $\mathcal U_1$, and $\mathcal U_1\ne\emptyset$. This proves (b), and (a) at points $v_*$ with $\Delta(v_*)\ne0$.

(a) As $X$ is continuous, the hypothesis gives $v_0\in I$ with $\Delta(v_0)\ne0$ and $|X(u_*,v_0)-X_*|<\varepsilon/2$. The in-approximation just constructed, with $v_0$ in place of $v_*$ and $\varepsilon/2$ in place of $\varepsilon$, has the required properties, because $B_{\varepsilon/2}(X(u_*,v_0))\subset B_\varepsilon(X_*)$.
\end{proof}

\subsection{\texorpdfstring{Laws with $\Delta\equiv0$}{Laws with Delta = 0}}

\begin{lemma}[laws with $\Delta\equiv0$]\label{lem:degenerate}

Let $a\in C^3(I)$ with $a'(v)>0$ for $v\in I$, and let $I_0\subset I$ be an open interval on which {$\Delta(v)=0$ for all $v\in I_0$ (briefly, $\Delta\equiv0$ on $I_0$)} and $a$ is not affine. Then $a(v)=C(v-c)^{-3}+d$ for $v\in I_0$ with constants
$C<0$, $c\notin I_0$ and $d$.
\end{lemma}

\begin{proof}
{Let $h(v)=a'(v)^{-1/4}$ for $v\in I$. Differentiating twice gives $h''(v)=\frac5{16}a'(v)^{-9/4}a''(v)^2-\frac14a'(v)^{-5/4}a'''(v)$, so, by \eqref{eq:Delta},
\begin{equation}\label{eq:Deltaid}
\Delta(v)=5a''(v)^2-4a'(v)\,a'''(v)=16\,a'(v)^{9/4}\,h''(v)\qquad(v\in I).
\end{equation}
So, as $\Delta(v)=0$ and $a'(v)>0$ for $v\in I_0$, $h''(v)=0$ for $v\in I_0$, and $h(v)=a'(v)^{-1/4}=k_1v+k_0>0$} for $v\in I_0$ with constants $k_1,k_0$. Here $k_1\ne0$, because $a$ is not affine on $I_0$. So
$a'(v)=(k_1v+k_0)^{-4}=k_1^{-4}(v-c)^{-4}$ for $v\in I_0$ with $c=-k_0/k_1$, and $c\notin I_0$ because $k_1v+k_0\ne0$ on $I_0$. Integrating, $a(v)=C(v-c)^{-3}+d$ for $v\in I_0$, with $C=-1/(3k_1^4)<0$ and a constant $d$.
\end{proof}

\begin{remark}[two cases without interior]\label{rem:nointerior}
	The hypothesis of Proposition~\ref{prop:inapprox}(a) fails exactly when $\Delta\equiv0$ near $v_*$, that is (by Lemma~\ref{lem:degenerate}, and conversely by \eqref{eq:Deltaid}, {because $h(v)=a'(v)^{-1/4}$ is constant if $a$ is affine and equals $(-3C)^{-1/4}|v-c|$ if $a(v)=C(v-c)^{-3}+d$, so $h$ is affine in both cases)}, when $a$ is affine or of $\gamma=3$ type \eqref{eq:gamma3} near $v_*$. For these two types, the set $\LL(\mathcal N)$ consisting of barycenters of laminates supported in compact subsets of $\K_a\cap\mathcal N$ has empty interior in $\HH$ for small neighborhoods $\mathcal N$. Every laminate $\nu$ (Definition~\ref{def:laminates}) satisfies $\int f\dd\nu=f(\bar\nu)$ for every affine $f$, {and also for every $2\times2$ minor $f$: if $\rank(B-A)\le1$, then $t\mapsto f(A+t(B-A))$ is a polynomial of degree at most two whose coefficient of $t^2$ is $f(B-A)=0$, so $\pm f$ are affine on rank-one lines, hence rank-one convex; hence for every polyaffine $f$ (polyaffine functions are defined in \S\ref{sec:intro} after \eqref{eq:gamma3}).} {If $a$ is affine near $v_*$, then $a(v)=a(v_*)+a'(v_*)(v-v_*)$ for $v$ near $v_*$, so the affine function $N_{11}-a'(v_*)N_{22}$ equals $a(v_*)-a'(v_*)\,v_*$ on $\K_a$ near $X_*$ (that is, $\K_a\cap\mathcal N$ lies in an affine hyperplane of $\HH$), hence also at every barycenter of a laminate carried there; so $\LL(\mathcal N)$ lies in the hyperplane $\{N_{11}-a'(v_*)N_{22}=a(v_*)-a'(v_*)\,v_*\}$.} If $a(v)=C(v-c)^{-3}+d$ for $v$ near $v_*$, with the constants $C<0$, $c$ and $d$ of \eqref{eq:gamma3} and $F(v)=-\tfrac12C(v-c)^{-2}+dv+F_0$ for a constant $F_0$, the
	polyaffine function
	\begin{equation*}
	q(N)=N_{11}N_{22}-N_{12}N_{21}+2N_{32}-cN_{11}-3dN_{22}
	\end{equation*}
	{is constant on $\K_a$ near $X_*$. Indeed, for $v$ near $v_*$ we have $a(v)(v-c)=C(v-c)^{-2}+d(v-c)$ and $2F(v)=-C(v-c)^{-2}+2dv+2F_0$; in the sum the terms $\pm C(v-c)^{-2}$ cancel, so, by \eqref{eq:intro-Ka},
	\begin{equation*}
	\begin{aligned}
	q(X(u,v))&=a(v)\,v-u^2+2F(v)+u^2-c\,a(v)-3dv=a(v)(v-c)+2F(v)-3dv\\
	&=d(v-c)+2dv+2F_0-3dv=2F_0-cd .
	\end{aligned}
	\end{equation*}}
	So $\LL(\mathcal N)$ lies
	in the quadric $\{q=2F_0-cd\}$, which has empty interior in $\HH$, as $q$ is a nonconstant polynomial. {No}
	in-approximation relative to $\HH$ of a compact subset of $\K_a\cap\mathcal N$ with nonempty first set exists, since by
	Lemma~\ref{lem:inapproxhull} its first set would lie in $\LL(\mathcal N)$. {Likewise the rank-one convex hull of every compact $K\subset\K_a\cap\mathcal N$ lies in the same hyperplane or quadric: the functions $\pm\big(N_{11}-a'(v_*)N_{22}\big)$ and $\pm q(N)$ are rank-one convex, as shown above, and they are constant on $K$.}
	The $\gamma=3$ case parallels the two-well problem for the set $SO(2)A\cup SO(2)B\subset\R^{2\times2}$ with $\det A=\det B$, whose rank-one convex hull lies in $\{\det=\det A\}$ \cite{Sv,MS99}, with $q$ in the role of $\det$; \S\ref{sec:gamma3} treats it in Eulerian variables, where the constraint $q=2F_0-cd$ becomes linear.
\end{remark}

\section{\texorpdfstring{An in-approximation for the $\gamma=3$ type}{An in-approximation for the gamma=3 type}}\label{sec:gamma3}

For $a$ of $\gamma=3$ type, $a(v)=C(v-c)^{-3}+d$, no in-approximation relative to $\HH$, with nonempty first set, of a compact subset of $\K_a$ near a point of $\K_a$ exists (Remark~\ref{rem:nointerior}). In this section we pass to Eulerian variables. There $\K_a$ becomes a part of a subset $\K_E$ of a linear space $V'$ of dimension four, and we construct an in-approximation relative to $V'$ (Proposition~\ref{prop:inapproxV}). The construction is simpler than that of \S\ref{sec:family}, because the points of $\K_E$ and certain matrices of rank one in $V'$ have a common description: both are given by the moments of order $0,1,2,3$ of measures on $\R$, namely of the Lebesgue measure on an interval and of a Dirac mass. The first description is the kinetic formulation of the isentropic gas for $\gamma=3$ \cite{LPT}. For this case Golding \cite{Go} proved regularity and trace results for entropy solutions, which may be an obstruction to constructing entropy solutions by convex integration; the solutions constructed here satisfy the energy equality, and those with $D\psi$ in a sufficiently small ball violate the entropy equality of DiPerna's dual pair (Corollary~\ref{cor:muL}, as $a''(v)\ne0$). Proposition~\ref{thm:g3} solves the differential inclusion in Eulerian variables and returns to $\K_a$ by Lemma~\ref{lem:euler}(c). Throughout this section, we use the normalization
\begin{equation}\label{eq:normal3}
	I\subset(0,\infty),\qquad a(v)=Cv^{-3},\qquad F(v)=-\tfrac12Cv^{-2}\qquad(v\in I)
\end{equation}
with a constant $C<0$
(it is reached from $a(v)=C(v-c)^{-3}+d$, $C<0$, $c\notin I$, by the maps of Lemma~\ref{lem:sym}, as in the proof of Proposition~\ref{thm:g3}).

\subsection{Eulerian variables}\label{ss:Eulerian}

Let $V'$ be the four-dimensional linear space \eqref{eq:MV'}. For $u\in\R$ and $\rho>0$ let
\begin{equation}\label{eq:Mstate}
X_E(u,\rho)=
\begin{pmatrix}
	\rho & -\rho u\\[2mm]
	\rho u & -\rho u^2+C\rho^3\\[2mm]
	\frac12\rho u^2-\frac12C\rho^3
	&
	-\frac12\rho u^3+\frac32C\rho^3u
\end{pmatrix}\in V',\qquad\K_E=\{X_E(u,\rho):\ u\in\R,\ \rho>0\}.
\end{equation}
For $M=
\begin{pmatrix}
	z_0 & w_0\\
	z_1 & w_1\\
	z_2 & w_2
\end{pmatrix}$ with $z_0\ne0$ put
\begin{equation}\label{eq:Pmap}
\mathcal P(M)=\begin{pmatrix}w_1-z_1w_0/z_0&z_1/z_0\\-w_0/z_0&1/z_0\\
w_2-z_2w_0/z_0&z_2/z_0\end{pmatrix}.
\end{equation}

In the Lagrangian variables $(t,x)$ of $D\psi\in\K_a$, $x$ labels the particles by mass; in the Eulerian variables $(\xi,t)$, $\xi$ is the position, and the balance laws of mass, momentum and energy read $D\psi^E\in\K_E$ for a Lipschitz map $\psi^E:\R^2\to\R^3$, $(\xi,t)\mapsto\psi^E(\xi,t)$, the rows of \eqref{eq:Mstate} being, up to sign, (density, mass flux), (momentum, momentum flux) and (energy, energy flux). On gradients, the change of variables is the map $\mathcal P$ of \eqref{eq:Pmap}.

\begin{lemma}[Eulerian variables]\label{lem:euler}
\begin{enumerate}[label=(\alph*)]
\item The map $\mathcal P$ is continuous and injective on $\{M\in\R^{3\times2}:M_{11}>0\}$, and it maps $V'\cap\{M_{11}>0\}$ into $\HH$.
\item If $u\in\R$, $\rho>0$ and $1/\rho\in I$, then $\mathcal P(X_E(u,\rho))=X(u,1/\rho)$. If $M\in\R^{3\times2}$, $M_{11}>0$ and $\mathcal P(M)\in\K_a$, then $M\in\K_E$.
\item Let $\psi^E:\R^2\to\R^3$, $(\xi,t)\mapsto\psi^E(\xi,t)$, be Lipschitz with
$\partial_\xi\psi^E_1\ge m_*>0$ a.e. Then $T(\xi,t)=(t,\psi^E_1(\xi,t))$ is a bi-Lipschitz
bijection of $\R^2$. Write $T^{-1}(t,x)=(\xi(t,x),t)$, and define $\psi:\R^2\to\R^3$ by
\begin{equation}\label{eq:psidef}
\psi(t,x)=\big(\psi^E_2(T^{-1}(t,x)),\ \xi(t,x),\ \psi^E_3(T^{-1}(t,x))\big).
\end{equation}
Then $\psi$ is Lipschitz, and
$D\psi=\mathcal P(D\psi^E\circ T^{-1})$ a.e. Here the columns of $D\psi$ are the
derivatives in $(t,x)$ and those of $D\psi^E$ the derivatives in $(\xi,t)$.
\end{enumerate}
\end{lemma}

\begin{proof}
(a) The entries of $\mathcal P(M)$ are rational functions with denominator $z_0$, so $\mathcal P$ is continuous. The second column of $\mathcal P(M)$, which is $(z_1/z_0,1/z_0,z_2/z_0)$ by \eqref{eq:Pmap}, determines $z_0$, $z_1$ and $z_2$, then the $(2,1)$ entry $-w_0/z_0$ determines $w_0$, and the other two entries determine $w_1$ and $w_2$. So $\mathcal P$ is injective. If $M\in V'$, then $z_1=-w_0$ by \eqref{eq:MV'}, so the $(1,2)$ entry $z_1/z_0$ and the $(2,1)$ entry $-w_0/z_0$ of $\mathcal P(M)$ are equal, and $\mathcal P(M)\in\HH$ by \eqref{eq:H}.

(b) By \eqref{eq:Mstate}, the matrix $X_E(u,\rho)$ has $z_0=\rho$, $z_1=\rho u$ and $w_0=-\rho u$, so $-w_0/z_0=z_1/z_0=u$. Inserting \eqref{eq:Mstate} into \eqref{eq:Pmap} gives
\[
\mathcal P(X_E(u,\rho))=\begin{pmatrix}C\rho^3&u\\ u&1/\rho\\ C\rho^3u&\frac12u^2-\frac12C\rho^2\end{pmatrix},
\]
which is $X(u,1/\rho)$ by \eqref{eq:intro-Ka}, since $a(1/\rho)=C\rho^3$ and $F(1/\rho)=-\frac12C\rho^2$ by \eqref{eq:normal3}. If $M_{11}>0$ and $\mathcal P(M)=X(u,v)$ with $u\in\R$ and $v\in I$, then, by the first claim with $\rho=1/v$, $\mathcal P(M)=\mathcal P(X_E(u,\rho))$, and $M=X_E(u,\rho)\in\K_E$ by (a), because $\mathcal P$ is injective on $\{M_{11}>0\}$ and the $(1,1)$ entry of $X_E(u,\rho)$ is $\rho>0$.

(c) Let $\beta_{\psi^E}$ be a Lipschitz constant of $\psi^E$. By Fubini's theorem, for almost every $t$
the function $\psi^E_1(\cdot,t)$ is Lipschitz with derivative bounded below by $m_*$ a.e. Integrating this derivative from $\xi$ to $\xi'$ gives, for almost every $t$,
\begin{equation}\label{eq:psiElower}
\psi^E_1(\xi',t)-\psi^E_1(\xi,t)\ge m_*(\xi'-\xi)\qquad\text{for all }\xi,\xi'\in\R\text{ with }\xi<\xi',
\end{equation}
and by continuity of $\psi^E_1$ this holds for every $t\in\R$. By \eqref{eq:psiElower}, for each $t\in\R$ the continuous function $\psi^E_1(\cdot,t)$ is strictly increasing and tends to $\pm\infty$ as $\xi\to\pm\infty$, so it is an increasing bijection of $\R$, and
$T$ is a bijection. Let $(t,x)=T(\xi,t)$ and $(t',x')=T(\xi',t')$, so that $x=\psi^E_1(\xi,t)$ and $x'=\psi^E_1(\xi',t')$. Adding and subtracting $x=\psi^E_1(\xi,t)$, we get $\psi^E_1(\xi,t')-\psi^E_1(\xi',t')=\big(\psi^E_1(\xi,t')-\psi^E_1(\xi,t)\big)+(x-x')$. Hence, by the lower bound \eqref{eq:psiElower} for $\psi^E_1$ at the time $t'$ and the triangle inequality,
\[
m_*|\xi-\xi'|\le|\psi^E_1(\xi,t')-\psi^E_1(\xi',t')|\le|\psi^E_1(\xi,t')-\psi^E_1(\xi,t)|+|x-x'|\le \beta_{\psi^E}|t-t'|+|x-x'|,
\]
so $|T^{-1}(t,x)-T^{-1}(t',x')|\le|\xi-\xi'|+|t-t'|\le\big(1+(1+\beta_{\psi^E})/m_*\big)\,|(t,x)-(t',x')|$.
So $T^{-1}$ and $\psi$ are Lipschitz. Let $\mathcal Z\subset\R^2$ be the null set of points $(\xi,t)$ at which $\psi^E$ is not differentiable or $\partial_\xi\psi^E_1<m_*$. The map $T$ is Lipschitz (as $\psi^E$ is), so $T(\mathcal Z)$ is a null set; and $T^{-1}$ is differentiable almost everywhere by Rademacher's theorem. Hence for almost every $(t,x)$, $T^{-1}$ is differentiable at $(t,x)$, and $\psi^E$ is
differentiable at $(\xi,t)=T^{-1}(t,x)$ with $\partial_\xi\psi^E_1\ge m_*$, because $T^{-1}(t,x)\in\mathcal Z$ only for $(t,x)\in T(\mathcal Z)$. At such a point
let $(z_0,w_0)$ be the first row of $D\psi^E$. Then
\begin{equation*}
DT=\begin{pmatrix}0&1\\z_0&w_0\end{pmatrix},\qquad
DT^{-1}=\begin{pmatrix}-w_0/z_0&1/z_0\\1&0\end{pmatrix}.
\end{equation*}
Indeed, differentiating $\psi^E_1(\xi(t,x),t)=x$ in $x$ and in $t$ gives $z_0\,\partial_x\xi(t,x)=1$ and $z_0\,\partial_t\xi(t,x)+w_0=0$, which is the first row of $DT^{-1}$.
Thus the second row of $D\psi$ is the first row of $DT^{-1}$, because the second component of $\psi(t,x)$ is $\xi(t,x)$ by \eqref{eq:psidef}. Let $(z_1,w_1)$ and $(z_2,w_2)$ be the second and third rows of $D\psi^E$, that is, $(z_{i-1},w_{i-1})=(\partial_\xi\psi^E_i,\partial_t\psi^E_i)$ for $i=2,3$. For $i=2,3$, the chain rule gives
\begin{equation*}
D(\psi^E_i\circ T^{-1})=(z_{i-1},w_{i-1})\,DT^{-1}=(w_{i-1}-z_{i-1}w_0/z_0,\ z_{i-1}/z_0).
\end{equation*}
With $i=2$ and $i=3$ this gives the first and third rows of $D\psi$, by the definition \eqref{eq:psidef} of $\psi$. So the three rows of $D\psi$ are those of $\mathcal P(D\psi^E)$ in \eqref{eq:Pmap}, with $D\psi^E$ evaluated at $T^{-1}(t,x)$.
\end{proof}

\subsection{Moments}
{Let $\lambda=\sqrt{-3C}>0$.} For $\sigma\in\R$ let $\mathsf m(\sigma)=(1,\sigma,\sigma^2,\sigma^3)\in\R^4$, and for $\zeta=(\zeta_0,\zeta_1,\zeta_2,\zeta_3)\in\R^4$ let
\begin{equation*}
\mathfrak M(\zeta)={\frac1{2\lambda}}\begin{pmatrix}\zeta_0&-\zeta_1\\ \zeta_1&-\zeta_2\\ \frac12\zeta_2&-\frac12\zeta_3\end{pmatrix}.
\end{equation*}
By \eqref{eq:MV'}, $\mathfrak M$ maps $\R^4$ into $V'$. It is linear and injective, and $V'$ has dimension four, so $\mathfrak M$ is a linear isomorphism of $\R^4$ onto $V'$. For every $\sigma\in\R$ the matrix
\begin{equation}\label{eq:momentrank}
\mathfrak M(\mathsf m(\sigma))={\frac1{2\lambda}}\begin{pmatrix}1\\ \sigma\\ \frac12\sigma^2\end{pmatrix}\begin{pmatrix}1&-\sigma\end{pmatrix}
\end{equation}
has rank one. For $e_-,e_+,y_-,y_+\in\R$ put
\begin{equation}\label{eq:Gmap}
G(e_-,e_+,y_-,y_+)=\mathfrak M\Big(\int_{y_-}^{y_+}\mathsf m(\sigma)\dd\sigma-e_-\,\mathsf m'(y_-)+e_+\,\mathsf m'(y_+)\Big).
\end{equation}
Then, for $u\in\R$ and $\rho>0$,
\begin{equation}\label{eq:XEmoments}
X_E(u,\rho)=G\big(0,\ 0,\ u-\lambda\rho,\ u+\lambda\rho\big).
\end{equation}
Indeed, the integrals of $1,\sigma,\sigma^2,\sigma^3$ over $[u-\lambda\rho,u+\lambda\rho]$ are $2\lambda$ times $\rho$, $\rho u$, $\rho u^2+\frac13\lambda^2\rho^3$ and $\rho u^3+\lambda^2\rho^3u$, and $\lambda^2=-3C$, so the last two are $\rho u^2-C\rho^3$ and $\rho u^3-3C\rho^3u$. {As $\mathfrak M$ contains the factor $\frac1{2\lambda}$, it maps the vector of these four integrals to the matrix \eqref{eq:Mstate}.} The terms with $e_-$ and $e_+$ in \eqref{eq:Gmap} are $0$ here. The numbers $u\pm\lambda\rho$ are the Riemann invariants.

We use $e_-,e_+,y_-,y_+$ as coordinates on $V'$ near a point of $\K_E$.

\begin{lemma}[the coordinates $e_-$, $e_+$, $y_-$, $y_+$]\label{lem:Gcoords}
Let $y_-^*<y_+^*$. For $R>0$ let $Q_R$ be the set of all $(e_-,e_+,y_-,y_+)\in\R^4$ with $|e_\pm|\le R$ and $|y_\pm-y_\pm^*|\le R$. There are $R\in(0,1]$, $r_0>0$ and $C_2\ge1$ such that $G$ is a homeomorphism of an open set that contains $Q_{2R}$ onto an open subset of $V'$, and such that the following holds: if $q\in Q_{3R/2}$ and $M\in V'$ with $|M-G(q)|\le r_0$, then $M=G(q')$ for some $q'\in Q_{2R}$ with $|q'-q|\le C_2\,|M-G(q)|$.
\end{lemma}

\begin{proof}
The map $G$ is smooth. At $q^*=(0,0,y_-^*,y_+^*)$ its partial derivatives are, by \eqref{eq:Gmap}, the images under $\mathfrak M$ of $-\mathsf m'(y_-^*)$, $\mathsf m'(y_+^*)$, $-\mathsf m(y_-^*)$ and $\mathsf m(y_+^*)$. These four vectors are linearly independent. Indeed, let $\mathsf c\in\R^4$ be orthogonal to all of them. Then the polynomial $f(\sigma)=\langle\mathsf c,\mathsf m(\sigma)\rangle$ of degree at most three satisfies $f(y_\pm^*)=f'(y_\pm^*)=0$. So it has two double zeros, $y_-^*$ and $y_+^*$. A polynomial of degree at most three with this property is $0$, so $f=0$ and $\mathsf c=0$. As $V'$ has dimension four, the derivative of $G$ at $q^*$ is an isomorphism of $\R^4$ onto $V'$. By the inverse function theorem, $G$ is a diffeomorphism of an open neighborhood of $q^*$ onto an open subset of $V'$. We choose $R$ such that this neighborhood contains $Q_{2R}$. The set $G(Q_{3R/2})$ is compact, and it lies in the image under $G$ of the interior of $Q_{2R}$, which is open in $V'$. So there is $r_0>0$ such that this image contains all $M\in V'$ whose distance from $G(Q_{3R/2})$ is at most $r_0$. These $M$ form a compact set, on which the derivative of the inverse map is bounded by a number $C_2\ge1$. If $q\in Q_{3R/2}$ and $|M-G(q)|\le r_0$, then the segment between $G(q)$ and $M$ lies in this set. So $M=G(q')$ with $q'\in Q_{2R}$ and $|q'-q|\le C_2\,|M-G(q)|$.
\end{proof}

\begin{lemma}[one step for the $\gamma=3$ type]\label{lem:g3step}
Let $y_-^*<y_+^*$, and let $R$ be as in Lemma~\ref{lem:Gcoords}. There is $\eta_0\in(0,1]$ with the following property. Let $0<\eta\le\eta_0$ and
\[
\tfrac12\eta<e_\pm<2\eta,\qquad|y_\pm-y_\pm^*|\le R .
\]
Put $M=G(e_-,e_+,y_-,y_+)$. Then $M$ lies in $L_2(\{N_1,N_2,N_3,N_4\})$ (Definition~\ref{def:laminates}) for four points, each of which is $G(e_-',e_+',y_-',y_+')$ for some $e_\pm',y_\pm'\in\R$ with
\[
\tfrac18\eta<e_\pm'<\tfrac12\eta,\qquad|y_\pm'-y_\pm|\le 6\sqrt\eta .
\]
\end{lemma}

\begin{proof}
\emph{The strategy.} We add and subtract a small multiple of the matrix $\mathfrak M(\mathsf m(y_+))$ of rank one. This moves $y_+$ and makes $e_+$ smaller. Then we do the same with $y_-$ and $e_-$.

Below, $O(\eta^{3/2})$ denotes a number or a matrix of norm at most a constant times $\eta^{3/2}$, where the constant depends only on $C$, $y_-^*$, $y_+^*$ and the numbers $R$, $r_0$, $C_2$ of Lemma~\ref{lem:Gcoords}. The statements hold if $\eta$ is small.

\emph{Two formulas.} Let $(e_-,e_+,y_-,y_+)\in\R^4$ with $|e_\pm|\le3\eta$ and $|y_\pm-y_\pm^*|\le\frac54R$, and let $\tau\in\R$ with $|\tau|\le3\sqrt\eta$. By Taylor's formula,
\begin{align*}
\int_{y_+}^{y_++\tau}\mathsf m(\sigma)\dd\sigma&=\tau\,\mathsf m(y_+)+\tfrac12\tau^2\,\mathsf m'(y_+)+O(\eta^{3/2}),\\
\big(e_+-\tfrac12\tau^2\big)\,\mathsf m'(y_++\tau)&=\big(e_+-\tfrac12\tau^2\big)\,\mathsf m'(y_+)+O(\eta^{3/2}).
\end{align*}
We add these two equations; the terms $\frac12\tau^2\,\mathsf m'(y_+)$ on the right sides cancel. Then we add $\int_{y_-}^{y_+}\mathsf m(\sigma)\dd\sigma-e_-\,\mathsf m'(y_-)$ to both sides and apply $\mathfrak M$. By \eqref{eq:Gmap}, the result is the first of the following two formulas. The proof of the second one is given after them:
\begin{equation}\label{eq:Gmove}
\begin{aligned}
G(e_-,e_+,y_-,y_+)+\tau\,\mathfrak M(\mathsf m(y_+))&=G\big(e_-,\ e_+-\tfrac12\tau^2,\ y_-,\ y_++\tau\big)+O(\eta^{3/2}),\\
G(e_-,e_+,y_-,y_+)-\tau\,\mathfrak M(\mathsf m(y_-))&=G\big(e_--\tfrac12\tau^2,\ e_+,\ y_-+\tau,\ y_+\big)+O(\eta^{3/2}).
\end{aligned}
\end{equation}
For the second formula we use the same two Taylor expansions at $y_-$, with $e_-$ in place of $e_+$:
\begin{align*}
\int_{y_-}^{y_-+\tau}\mathsf m(\sigma)\dd\sigma&=\tau\,\mathsf m(y_-)+\tfrac12\tau^2\,\mathsf m'(y_-)+O(\eta^{3/2}),\\
\big(e_--\tfrac12\tau^2\big)\,\mathsf m'(y_-+\tau)&=\big(e_--\tfrac12\tau^2\big)\,\mathsf m'(y_-)+O(\eta^{3/2}).
\end{align*}
We add these two equations; the terms $\frac12\tau^2\,\mathsf m'(y_-)$ on the right sides cancel. We multiply the result by $-1$, add $\int_{y_-}^{y_+}\mathsf m(\sigma)\dd\sigma+e_+\,\mathsf m'(y_+)$ to both sides, and use $\int_{y_-}^{y_+}\mathsf m(\sigma)\dd\sigma-\int_{y_-}^{y_-+\tau}\mathsf m(\sigma)\dd\sigma=\int_{y_-+\tau}^{y_+}\mathsf m(\sigma)\dd\sigma$. Then we apply $\mathfrak M$. By \eqref{eq:Gmap}, this gives
\begin{equation*}
G\big(e_--\tfrac12\tau^2,\ e_+,\ y_-+\tau,\ y_+\big)=G(e_-,e_+,y_-,y_+)-\tau\,\mathfrak M(\mathsf m(y_-))+O(\eta^{3/2}),
\end{equation*}
which gives the second formula of \eqref{eq:Gmove}.
In words: adding $-\tau\,\mathfrak M(\mathsf m(y_-))$ moves the $y_-$-coordinate by $\tau$, lowers the $e_-$-coordinate by $\frac12\tau^2$ and leaves the other two coordinates unchanged, each up to $O(\eta^{3/2})$. The sign is minus because $y_-$ is the lower end of the integral in \eqref{eq:Gmap} and $e_-$ enters \eqref{eq:Gmap} with a minus sign. As $\tau^2$ does not depend on the sign of $\tau$, the $e_-$-coordinate drops for $\tau$ and for $-\tau$.

If $\eta$ is small, the arguments of $G$ on the right sides lie in $Q_{3R/2}$, because $|e_\pm-\frac12\tau^2|\le8\eta$ and $|y_\pm+\tau-y_\pm^*|\le\frac54R+3\sqrt\eta$, and the errors are at most $r_0$. So, by Lemma~\ref{lem:Gcoords}, there are $q',q''\in Q_{2R}$ such that
\begin{equation}\label{eq:Gmovecoord}
\begin{aligned}
G(e_-,e_+,y_-,y_+)+\tau\,\mathfrak M(\mathsf m(y_+))&=G(q'),&\big|q'-\big(e_-,\ e_+-\tfrac12\tau^2,\ y_-,\ y_++\tau\big)\big|&=O(\eta^{3/2}),\\
G(e_-,e_+,y_-,y_+)-\tau\,\mathfrak M(\mathsf m(y_-))&=G(q''),&\big|q''-\big(e_--\tfrac12\tau^2,\ e_+,\ y_-+\tau,\ y_+\big)\big|&=O(\eta^{3/2}).
\end{aligned}
\end{equation}
Indeed, by Lemma~\ref{lem:Gcoords} these distances are at most $C_2$ times the errors in \eqref{eq:Gmove}.

\emph{The first splitting.} Let $e_\pm$, $y_\pm$ and $M$ be as in the lemma. Let $\tau=\sqrt{2(e_+-\frac14\eta)}$. As $\frac14\eta<e_+-\frac14\eta<2\eta$, $0<\tau\le2\sqrt\eta$. We choose this $\tau$ because then $e_+-\frac12\tau^2=\frac14\eta$. The point $M$ is the midpoint of $M+\tau\,\mathfrak M(\mathsf m(y_+))$ and $M-\tau\,\mathfrak M(\mathsf m(y_+))$, whose difference has rank one by \eqref{eq:momentrank}. By the first formula of \eqref{eq:Gmovecoord}, with $\tau$ and with $-\tau$, each of these two points is $G(\bar e_-,\bar e_+,\bar y_-,\bar y_+)$ with
\[
\bar e_-=e_-+O(\eta^{3/2}),\qquad\bar e_+=\tfrac14\eta+O(\eta^{3/2}),\qquad|\bar y_\pm-y_\pm|\le3\sqrt\eta .
\]

\emph{The second splitting.} Let $\bar M=G(\bar e_-,\bar e_+,\bar y_-,\bar y_+)$ be one of these two points. {It satisfies the hypotheses of \eqref{eq:Gmove}: $|\bar e_\pm|\le2\eta+O(\eta^{3/2})\le3\eta$ and $|\bar y_\pm-y_\pm^*|\le R+3\sqrt\eta\le\frac54R$ if $\eta$ is small.} As $\bar e_-=e_-+O(\eta^{3/2})$ and $\frac12\eta<e_-<2\eta$, the number $\bar\tau=\sqrt{2(\bar e_--\frac14\eta)}$ is defined and $0<\bar\tau\le2\sqrt\eta$, and $\bar e_--\frac12\bar\tau^2=\frac14\eta$. The point $\bar M$ is the midpoint of $\bar M+\bar\tau\,\mathfrak M(\mathsf m(\bar y_-))$ and $\bar M-\bar\tau\,\mathfrak M(\mathsf m(\bar y_-))$, whose difference has rank one by \eqref{eq:momentrank}. By the second formula of \eqref{eq:Gmovecoord}, with $-\bar\tau$ and with $\bar\tau$ in place of $\tau$, each of these two points is $G(e_-',e_+',y_-',y_+')$ with
\[
e_-'=\tfrac14\eta+O(\eta^{3/2}),\qquad e_+'=\bar e_++O(\eta^{3/2})=\tfrac14\eta+O(\eta^{3/2}),\qquad|y_\pm'-\bar y_\pm|\le3\sqrt\eta .
\]
So $M\in L_2(\{N_1,N_2,N_3,N_4\})$ for the four points $N_i$ obtained in this way. If $\eta$ is small, $\frac18\eta<e_\pm'<\frac12\eta$, and $|y_\pm'-y_\pm|\le|y_\pm'-\bar y_\pm|+|\bar y_\pm-y_\pm|\le6\sqrt\eta$.
\end{proof}

\subsection{The in-approximation}

\begin{proposition}[in-approximation in $V'$]\label{prop:inapproxV}
Let $u_*\in\R$, $\rho_*>0$ and $\varepsilon>0$, and put $M_*=X_E(u_*,\rho_*)$. There exist a compact
set $\K''\subset\K_E\cap B_\varepsilon(M_*)$ and an in-approximation $\mathcal U_1,\mathcal U_2,\dots$ of $\K''$ relative to $V'$ (Definition~\ref{def:laminates}) whose sets are contained in $B_\varepsilon(M_*)$ and disjoint from $\K_E$, with $\mathcal U_1\ne\emptyset$.
\end{proposition}

\begin{proof}
Let $y_\pm^*=u_*\pm\lambda\rho_*$, so that $M_*=G(0,0,y_-^*,y_+^*)$ by \eqref{eq:XEmoments}. Let $R$ and $\eta_0$ be as in Lemmas~\ref{lem:Gcoords} and~\ref{lem:g3step}. If $|X_E(u,\rho)-M_*|$ is small, then $u$ and $\rho$ are close to $u_*$ and $\rho_*$, because $\rho$ and $\rho u$ are entries of $X_E(u,\rho)$. So we may assume that $\varepsilon$ is so small that
\begin{equation}\label{eq:KEclose}
|u-\lambda\rho-y_-^*|\le R\ \text{ and }\ |u+\lambda\rho-y_+^*|\le R\qquad\text{if}\quad|X_E(u,\rho)-M_*|<\varepsilon .
\end{equation}
As $G$ is continuous, there are $R_1\in(0,R]$ with $R_1<\lambda\rho_*$ and $\eta_1\in(0,\eta_0]$ with
\begin{equation}\label{eq:g3box}
\Big|G(e_-,e_+,y_-,y_+)-M_*\Big|<\varepsilon\quad\text{if}\quad|e_\pm|\le2\eta_1\ \text{ and }\ |y_\pm-y_\pm^*|\le R_1 .
\end{equation}
We make $\eta_1$ smaller, if necessary, such that $2\eta_1\le R$ and $12\sqrt{\eta_1}<R_1$. Let
\[
\K''=\Big\{G(0,0,y_-,y_+):\ |y_\pm-y_\pm^*|\le R_1\Big\},\qquad\eta_j=4^{1-j}\eta_1\quad(j\ge1),
\]
and let $\mathcal U_j$ be the set of all matrices $G(e_-,e_+,y_-,y_+)$ with
\begin{equation}\label{eq:g3sets}
\tfrac12\eta_j<e_\pm<2\eta_j,\qquad|y_\pm-y_\pm^*|+12\sqrt{\eta_j}<R_1 .
\end{equation}

The set $\K''$ is compact. As $R_1<\lambda\rho_*$ and $y_\pm^*=u_*\pm\lambda\rho_*$, $y_-\le y_-^*+R_1<u_*<y_+^*-R_1\le y_+$ in its definition. So, by \eqref{eq:XEmoments}, $G(0,0,y_-,y_+)=X_E(u,\rho)$ with $u=\frac12(y_-+y_+)$ and $\rho=\frac1{2\lambda}(y_+-y_-)>0$, and $\K''\subset\K_E$. By \eqref{eq:g3box}, $\K''$ and the sets $\mathcal U_j$ are contained in $B_\varepsilon(M_*)$. By Lemma~\ref{lem:Gcoords}, $\mathcal U_j$ is relatively open in $V'$. The set $\mathcal U_1$ contains $G(\eta_1,\eta_1,y_-^*,y_+^*)$, so it is not empty: these numbers satisfy \eqref{eq:g3sets} for $j=1$, as $12\sqrt{\eta_1}<R_1$. If $G(e_-,e_+,y_-,y_+)\in\mathcal U_j$, then $G(0,0,y_-,y_+)\in\K''$ and $|e_\pm|<2\eta_j$ by \eqref{eq:g3sets}. As $G$ is uniformly continuous on $Q_{2R}$ and $\eta_j\to0$, $\sup_{M\in\mathcal U_j}\dist(M,\K'')\to0$.

\emph{Splitting.} Let $M=G(e_-,e_+,y_-,y_+)\in\mathcal U_j$. By \eqref{eq:g3sets}, $\frac12\eta_j<e_\pm<2\eta_j$ and $|y_\pm-y_\pm^*|<R_1\le R$, so the hypotheses of Lemma~\ref{lem:g3step} hold with $\eta=\eta_j$. As $\eta_{j+1}=\frac14\eta_j$, the bounds $\frac18\eta_j<e_\pm'<\frac12\eta_j$ of this lemma say that $\frac12\eta_{j+1}<e_\pm'<2\eta_{j+1}$, and $12\sqrt{\eta_{j+1}}=6\sqrt{\eta_j}$. By Lemma~\ref{lem:g3step} with $\eta=\eta_j$, $M\in L_2(\{N_1',N_2',N_3',N_4'\})$ for four points $N_i'=G(e_-',e_+',y_-',y_+')$ with $\frac12\eta_{j+1}<e_\pm'<2\eta_{j+1}$ and
\[
|y_\pm'-y_\pm^*|+12\sqrt{\eta_{j+1}}\le|y_\pm-y_\pm^*|+6\sqrt{\eta_j}+6\sqrt{\eta_j}<R_1 .
\]
So $N_i'\in\mathcal U_{j+1}$, and $\mathcal U_j\subset L_2(\mathcal U_{j+1})$.

\emph{The sets $\mathcal U_j$ are disjoint from $\K_E$.} Suppose that $X_E(u,\rho)=G(e_-,e_+,y_-,y_+)\in\mathcal U_j$. By \eqref{eq:XEmoments}, $G(0,0,u-\lambda\rho,u+\lambda\rho)=G(e_-,e_+,y_-,y_+)$, and both arguments lie in $Q_{2R}$, by \eqref{eq:KEclose} and \eqref{eq:g3sets}. As $G$ is injective on $Q_{2R}$ (Lemma~\ref{lem:Gcoords}), $e_\pm=0$, which contradicts \eqref{eq:g3sets}.
\end{proof}

\section{Proof of Theorems~\ref{thm:main} and \ref{thm:hulls}}\label{sec:affine}

\subsection{Exact solutions for the $\gamma=3$ type}

\begin{proposition}[exact solutions at $\gamma=3$]\label{thm:g3}
	Let {$a(v)=C(v-c)^{-3}+d$ for $v\in I$}, with $c\notin I$ and $C<0$, so that $a'(v)>0$ for $v\in I$. For every $u_*\in\R$, $v_*\in I$
	and $\varepsilon>0$ there exists $X_0\in\HH\setminus\K_a$ with $|X_0-X(u_*,v_*)|<\varepsilon$
	such that the following holds. For every nonempty bounded open $\Omega\subset\R^2$ there is a
	Lipschitz map $\psi:\overline\Omega\to\R^3$, not affine, with
	$D\psi\in\K_a\cap B_\varepsilon(X(u_*,v_*))$ a.e.\ and $\psi=X_0(t,x)^{\mathsf T}$ on $\partial\Omega$.
\end{proposition}

\begin{proof}
	We choose the boundary datum $X_0$ as the image under $\mathcal P$ of a point of the first set of the in-approximation of Proposition~\ref{prop:inapproxV}, solve the differential inclusion in Eulerian variables by Proposition~\ref{prop:existenceVV} with $\mathbb V=V'$, and return to Lagrangian variables once, at the end.

	{\emph{Step 0: normalization.} As $F'(v)=a(v)=C(v-c)^{-3}+d$ for $v\in I$, there is a constant $F_0$ with $F(v)=-\frac12C(v-c)^{-2}+dv+F_0$ for $v\in I$. Let $g=\big(-d,\,-c,\,-F_0-\frac12cd\big)$. By Lemma~\ref{lem:sym}(a) with this $g$, the map $\mathcal T_g$ maps $\K_a$ onto $\K_{\tilde a}$, where, by \eqref{eq:atilde} with $g_1=-d$, $g_2=-c$ and $g_3-\frac12g_1g_2=-F_0-\frac12cd-\frac12cd=-F_0-cd$,
\[
\tilde a(y)=a(y+c)-d=Cy^{-3},\qquad\tilde F(y)=F(y+c)-dy-F_0-cd=-\tfrac12Cy^{-2}\qquad(y\in I-c);
\]
in $\tilde F(y)$ the terms $d(y+c)-dy-cd$ and $F_0-F_0$ cancel. The interval $I-c$ does not contain $0$, as $c\notin I$. If $I-c\subset(0,\infty)$, let $\bar I=I-c$, $\bar a=\tilde a$, $\bar F=\tilde F$ and $\mathcal J=\mathcal T_g$. If $I-c\subset(-\infty,0)$, we apply in addition the map $N\mapsto\Phi N$ of Lemma~\ref{lem:sym}(b), with $\tilde a$ and $\tilde F$ in place of $a$ and $F$: let $\bar I=c-I\subset(0,\infty)$, let $\bar a(y)=-\tilde a(-y)$ and $\bar F(y)=\tilde F(-y)$ for $y\in\bar I$ (the functions $\hat a$ and $\hat F$ of Lemma~\ref{lem:sym}(b) built from $\tilde a$ and $\tilde F$), and let $\mathcal J(N)=\Phi\,\mathcal T_g(N)$. In both cases
\[
\bar a(y)=Cy^{-3},\qquad\bar F(y)=-\tfrac12Cy^{-2}\qquad(y\in\bar I),
\]
in the second case because $-C(-y)^{-3}=Cy^{-3}$ and $-\frac12C(-y)^{-2}=-\frac12Cy^{-2}$. By \eqref{eq:Tdef} and Lemma~\ref{lem:sym}, $\mathcal J$ has the form $\mathcal J(N)=A_1N+A_0$ with an invertible $A_1\in\R^{3\times3}$ and with $A_0\in\R^{3\times2}$, and maps $\HH$ onto $\HH$; and $\mathcal J$ maps $\K_a$ onto $\K_{\bar a}$.} So $\mathcal J^{-1}(N)=A_1^{-1}(N-A_0)$, and $|\mathcal J^{-1}(Y)-\mathcal J^{-1}(Y')|\le\lambda_{\mathcal J}|Y-Y'|$ for $Y,Y'\in\R^{3\times2}$, where $\lambda_{\mathcal J}$ is the operator norm of $A_1^{-1}$.

	As $\mathcal J(\K_a)=\K_{\bar a}$, $\mathcal J(X(u_*,v_*))=X_{\bar a}(\tilde u_*,\tilde v_*)$ for some $\tilde u_*\in\R$ and some $\tilde v_*\in\bar I$. The statement for $\bar a$ at $(\tilde u_*,\tilde v_*)$, with $\varepsilon/\lambda_{\mathcal J}$ in place of $\varepsilon$, gives a point $\tilde X_0\in\HH\setminus\K_{\bar a}$ and, for every $\Omega$, a map $\tilde\psi$. Put
\[
X_0=\mathcal J^{-1}(\tilde X_0),\qquad\psi(t,x)=A_1^{-1}\big(\tilde\psi(t,x)-A_0(t,x)^{\mathsf T}\big)\quad\big((t,x)\in\overline\Omega\big).
\]
Then $X_0\in\HH\setminus\K_a$, $\psi$ is Lipschitz and not affine, $D\psi=\mathcal J^{-1}(D\tilde\psi)\in\K_a$ a.e.\ in $\Omega$, and $\psi=X_0(t,x)^{\mathsf T}$ on $\partial\Omega$. By the Lipschitz bound for $\mathcal J^{-1}$, the distances of $X_0$ and, for a.e.\ point of $\Omega$, of $D\psi$ from $X(u_*,v_*)$ are less than $\varepsilon$.
So $X_0$ and $\psi$ satisfy the statement for $a$. So we may assume \eqref{eq:normal3}.
	
	\emph{Step 1: the target.} Recall the Eulerian variables and related notation introduced in \S\ref{ss:Eulerian}. Put $\rho_*=1/v_*$ and
	$M_*=X_E(u_*,\rho_*)$, so that $\mathcal P(M_*)=X_*=X(u_*,v_*)$ by Lemma~\ref{lem:euler}(b). By
	Lemma~\ref{lem:euler}(a) there exists $\varepsilon'\in(0,\frac12\rho_*]$ such that every $M$ with
	$|M-M_*|<\varepsilon'$ has $|\mathcal P(M)-X_*|<\varepsilon$ and $1/M_{11}\in I$ (note that $(M_*)_{11}=\rho_*=1/v_*$). These $M$ have $M_{11}>\frac12\rho_*$. Proposition~\ref{prop:inapproxV} with
	$\varepsilon'$ in place of $\varepsilon$ gives $\{\mathcal U_j\}$ and $\K''$, and $\mathcal P(\K'')\subset\K_a\cap B_\varepsilon(X_*)$ by
	Lemma~\ref{lem:euler}(b). Fix $X_0^E\in \mathcal U_1$ and put $X_0=\mathcal P(X_0^E)$. Then $X_0\in\HH$ (Lemma~\ref{lem:euler}(a))
	and $|X_0-X_*|<\varepsilon$. Also $X_0\notin\K_a$: otherwise $X_0^E\in\K_E$ by Lemma~\ref{lem:euler}(b), contradicting $\mathcal U_1\cap\K_E=\emptyset$ (Proposition~\ref{prop:inapproxV}).

	\emph{Step 2: the solution in Eulerian variables.} Let $\Omega\subset\R^2$ be nonempty, bounded and open. Let $(\mathfrak a_0,\mathfrak b_0)$ be the first row of $X_0^E$ and
	$T_0(\xi,t)=(t,\mathfrak a_0\xi+\mathfrak b_0t)$, an invertible linear map since
	$\mathfrak a_0\ge\frac12\rho_*$, as $X_0^E\in\mathcal U_1\subset B_{\varepsilon'}(M_*)$. Proposition~\ref{prop:existenceVV} with $\mathbb V=V'$ (applied in the variables $(\xi,t)$ in place of $(t,x)$), with $\Omega^E=T_0^{-1}(\Omega)$, gives a Lipschitz $\psi^E$ on
	$\overline\Omega^E$ with $D\psi^E\in\K''$ a.e.\ and $\psi^E=X_0^E(\xi,t)^{\mathsf T}$ on
	$\partial\Omega^E$. Extended by $X_0^E(\xi,t)^{\mathsf T}$, it is Lipschitz on $\R^2$, by Lemma~\ref{lem:affinebd}(b), which also gives $D\psi^E=X_0^E$ a.e.\ on $\R^2\setminus\Omega^E$.

	\emph{Step 3: back to Lagrangian variables.} We first check that $\partial_\xi\psi^E_1\ge\frac12\rho_*$ a.e.\ on $\R^2$. In $\Omega^E$ this holds
	because $D\psi^E\in\K''\subset B_{\varepsilon'}(M_*)$ a.e. Off $\Omega^E$, $D\psi^E=X_0^E$ a.e.\ by Step~2, and there $\partial_\xi\psi^E_1=\mathfrak a_0\ge\frac12\rho_*$. Let $T$ and $\psi$ be as in
	Lemma~\ref{lem:euler}(c), which applies with the lower bound $\frac12\rho_*$. Off $\Omega^E$, $T=T_0$; as both are bijections,
	$T(\Omega^E)=T_0(\Omega^E)=\Omega$. {Write $(z_1,w_1)$ and $(z_2,w_2)$ for the second and third rows of $X_0^E$, so that $X_0^E$ is the matrix $M$ of \eqref{eq:Pmap} with $z_0=\mathfrak a_0$ and $w_0=\mathfrak b_0$. Let $(t,x)\in\R^2\setminus\Omega$. Then $T^{-1}(t,x)=T_0^{-1}(t,x)=(\xi,t)$ with $\xi=(x-\mathfrak b_0t)/\mathfrak a_0$ and $(\xi,t)\in\R^2\setminus\Omega^E$, where $\psi^E(\xi,t)=X_0^E(\xi,t)^{\mathsf T}=(\mathfrak a_0\xi+\mathfrak b_0t,\ z_1\xi+w_1t,\ z_2\xi+w_2t)$. So the definition of $\psi$ in Lemma~\ref{lem:euler}(c) and \eqref{eq:Pmap} give
	\[
	\begin{aligned}
	\psi(t,x)&=\big(z_1\xi+w_1t,\ \xi,\ z_2\xi+w_2t\big)\\
	&=\Big(\big(w_1-\tfrac{z_1\mathfrak b_0}{\mathfrak a_0}\big)t+\tfrac{z_1}{\mathfrak a_0}x,\ -\tfrac{\mathfrak b_0}{\mathfrak a_0}t+\tfrac1{\mathfrak a_0}x,\ \big(w_2-\tfrac{z_2\mathfrak b_0}{\mathfrak a_0}\big)t+\tfrac{z_2}{\mathfrak a_0}x\Big)\\
	&=\mathcal P(X_0^E)(t,x)^{\mathsf T}=X_0(t,x)^{\mathsf T},
	\end{aligned}
	\]
	where the last equality holds as $X_0=\mathcal P(X_0^E)$ by Step~1.}
	In
	$\Omega$, 
	\begin{equation*}
	D\psi=\mathcal P(D\psi^E\circ T^{-1})\in\mathcal P(\K'')\subset\K_a\cap
	B_\varepsilon(X_*)\qquad \text{a.e.}, 
	\end{equation*}
	because
	$T$ maps the null set $\{D\psi^E\notin\K''\}\cap\Omega^E$ to a null set.
	Restrict $\psi$ to $\overline\Omega$. It is not affine. Indeed, if $D\psi$ were a.e.\ in $\Omega$ equal to a constant matrix $A$, then, as $\psi$ is Lipschitz on $\overline\Omega$ and equals $X_0(t,x)^{\mathsf T}$ on $\partial\Omega$, Lemma~\ref{lem:affinebd}(c) would give $A=X_0$; since $X_0\notin\K_a$, this would contradict
	$D\psi\in\K_a$ a.e.\ in the nonempty open set $\Omega$.
\end{proof}

\subsection{Proof of Theorem~\ref{thm:main} completed}

\begin{proof}[Proof of Theorem~\ref{thm:main}]
(a) Suppose first that every neighborhood of $v_*$ contains some $v$ with $\Delta(v)\ne0$. Proposition~\ref{prop:inapprox}(a) gives a compact $\K'\subset\K_a\cap B_\varepsilon(X_*)$ and an in-approximation $\mathcal U_1,\mathcal U_2,\dots$ of $\K'$ relative to $\HH$ with $\mathcal U_1$ nonempty, contained in $B_\varepsilon(X_*)$ and disjoint from $\K_a$. Fix $X_0\in\mathcal U_1$; then $X_0\in\HH\setminus\K_a$ and $|X_0-X_*|<\varepsilon$. For every nonempty bounded open $\Omega\subset\R^2$, Proposition~\ref{prop:existenceVV} with $\mathbb V=\HH$ gives a Lipschitz $\psi:\overline\Omega\to\R^3$ with $D\psi\in\K'\subset\K_a\cap B_\varepsilon(X_*)$ a.e.\ and $\psi=X_0(t,x)^{\mathsf T}$ on $\partial\Omega$. The map $\psi$ is not affine by Proposition~\ref{prop:existenceVV}, since $X_0\notin\K_a\supset\K'$.
Otherwise {$\Delta(v)=0$ for all $v$ in an open interval $I_0\subset I$} with $v_*\in I_0$, and $a$ is not affine on $I_0$ by the hypothesis of (a). By Lemma~\ref{lem:degenerate}, {$a(v)=C(v-c)^{-3}+d$ for $v\in I_0$} with constants $C<0$, $c\notin I_0$ and $d$. So
Proposition~\ref{thm:g3} applies on $I_0$ (in place of $I$), with $\varepsilon''=\min\{\varepsilon,\dist(v_*,\R\setminus I_0)\}$ in place of $\varepsilon$. It gives $X_0$ with $|X_0-X_*|<\varepsilon''$ and solutions with $D\psi\in\K_a\cap B_{\varepsilon''}(X_*)$, and $X_0$ is not of the form $X(u,v)$ with $v\in I_0$. Nor with $v\in I\setminus I_0$: the $(2,2)$ entries of $X(u,v)$ and $X_*$ differ by $v-v_*$, so $|X(u,v)-X_*|<\varepsilon''$ forces $|v-v_*|<\varepsilon''$, hence $v\in I_0$. So $X_0\notin\K_a$. 

(b) Let $a(v)={p_1v+p_0}$ on an open interval $I_1\subset I$ with $v_*\in I_1$, where {$p_1>0$}. Choose $\varepsilon_0>0$ with $[v_*-\varepsilon_0,v_*+\varepsilon_0]\subset I_1$. Since the $(2,2)$ entry of $X(u',v')-X_*$ is $v'-v_*$, we have $|v'-v_*|\le|X(u',v')-X_*|$, so every point of $\K_a\cap B_{\varepsilon_0}(X_*)$ is $X(u',v')$ with $a(v')=p_1v'+p_0$. Put $\tilde\psi=\psi-X_0(t,x)^{\mathsf T}$ on $\overline\Omega$ and $\tilde\psi=0$ on $\R^2\setminus\Omega$. By Lemma~\ref{lem:affinebd}(b), $\tilde\psi$ is Lipschitz on $\R^2$, $D\tilde\psi=0$ a.e.\ on $\R^2\setminus\Omega$, and $\int_\Omega D\psi=|\Omega|X_0$.

\emph{Step 1: the first two rows.} On $\K_a{}\cap B_{\varepsilon_0}(X_*)$, $N_{11}=p_1N_{22}+p_0$ and $N_{12}=N_{21}$. Integrating
these affine relations over $\Omega$ and using $\int_\Omega D\psi=|\Omega|X_0$ (Lemma~\ref{lem:affinebd}(b)) shows that $X_0$ satisfies them too. So
\begin{equation*}
	\partial_1\tilde\psi_1=p_1\,\partial_2\tilde\psi_2,\qquad \partial_2\tilde\psi_1=\partial_1\tilde\psi_2
\end{equation*}
a.e.\ in $\Omega$, and they hold trivially a.e.\ outside $\Omega$, where $D\tilde\psi=0$.

\emph{Step 2: transport.} For $R_\pm=\tilde\psi_1\pm\sqrt{p_1}\,\tilde\psi_2$, Step~1 gives
$\partial_1R_\pm=p_1\,\partial_2\tilde\psi_2\pm\sqrt{p_1}\,\partial_2\tilde\psi_1=
\pm\sqrt{p_1}\,\partial_2R_\pm$ a.e.\ in $\R^2$. So the derivative of $R_\pm$ in the direction
$(1,\mp\sqrt{p_1})$ vanishes a.e. By Fubini's theorem, on almost every line in this direction
$R_\pm$ is Lipschitz with derivative $0$ a.e., hence constant. By continuity this holds on
every such line. Every line leaves the bounded set $\Omega$, and $R_\pm=0$ outside $\Omega$. So $R_\pm\equiv0$,
and $\tilde\psi_1=\tilde\psi_2\equiv0$.

\emph{Step 3: the third row.} By Step~2, a.e.\ in $\Omega$ the first two rows of $D\psi$ are those of $X_0$. As $D\psi\in\K_a$ a.e.\ and $X(u',v')$ has $(1,2)$ entry $u'$ and $(2,2)$ entry $v'$, $D\psi=X(u,v)$ a.e.\ in $\Omega$, with $u=(X_0)_{12}$ and $v=(X_0)_{22}$, and $v\in I$ since $\Omega$ has positive measure. So $D\psi$ is constant a.e.\ in $\Omega$, and Lemma~\ref{lem:affinebd}(c) gives $X_0=X(u,v)\in\K_a$. Then $D\tilde\psi=0$ a.e.\ on $\R^2$, so the Lipschitz map $\tilde\psi$, which vanishes off $\Omega$, is $0$: $\psi=X_0(t,x)^{\mathsf T}$ is affine.
\end{proof}

\subsection{Proof of Theorem~\ref{thm:hulls}}

\begin{lemma}[in-approximations give laminates]\label{lem:inapproxhull}
{	Let $\K'\subset\R^{3\times2}$ be compact, and let $\mathcal U_1,\mathcal U_2,\dots$ be subsets of a fixed ball with $\mathcal U_j\subset\mathcal U_{j+1}^{lc}$ for every $j$ and $\sup_{\mathcal U_j}\dist(\cdot,\K')\to0$; for instance, an in-approximation of $\K'$ relative to a linear subspace (Definition~\ref{def:laminates}). Then every $X\in\mathcal U_1$ is the barycenter of a laminate supported in $\K'$.}
\end{lemma}

\begin{proof}
Let $X\in\mathcal U_1$. As $\mathcal U_j\subset\mathcal U_{j+1}^{lc}$, every point of $\mathcal U_j$ is the barycenter of a prelaminate supported in a finite subset of $\mathcal U_{j+1}$ {(Lemma~\ref{lem:prelam})}. Starting with $\nu_1=\delta_X$, we get $\nu_{j+1}$ from $\nu_j$ by splitting every Dirac mass of $\nu_j$ in this way. So, for every $j\ge1$, $\nu_j$ is a prelaminate with barycenter $X$ that is supported in a finite subset of $\mathcal U_j$. A splitting does not decrease the integral of a rank-one convex function $f$, because $f(\lambda A+(1-\lambda)B)\le\lambda f(A)+(1-\lambda)f(B)$ for $\lambda\in[0,1]$ if $A-B$ has rank one, so $\int f\dd\nu_j\ge f(X)$.

The sets $\mathcal U_j$ lie in a fixed ball. So {(by the Banach--Alaoglu theorem, as the probability measures on a closed ball form a weakly* compact set)} a subsequence of $\nu_j$ converges weakly* to a probability measure $\nu$ with barycenter $X$ and with $\int f\dd\nu\ge f(X)$ for every rank-one convex $f$, because such $f$ are continuous. As $\sup_{\mathcal U_j}\dist(\cdot,\K')\to0$, $\nu$ is supported in $\K'$. So $\nu$ is a laminate with the required properties.
\end{proof}

\begin{proof}[Proof of Theorem~\ref{thm:hulls}]
	Let $\mathcal N$ be a neighborhood of $X_*$ in $\HH$, and choose $r>0$ with $\HH\cap B_r(X_*)\subset\mathcal N$. Proposition~\ref{prop:inapprox}(a), with $r$ in place of $\varepsilon$, gives an in-approximation
	$\{\mathcal U_j\}$ of a compact $\K'\subset\K_a\cap B_r(X_*)\subset\K_a\cap\mathcal N$ (as $\K_a\subset\HH$) relative to
	$\HH$, with $\mathcal U_1$ nonempty, relatively open in $\HH$ and disjoint from $\K_a$. By
	Lemma~\ref{lem:inapproxhull}, every point of $\mathcal U_1$ is the barycenter of a laminate supported in the compact set $\K'\subset\K_a\cap\mathcal N$; so $\mathcal U_1\subset\LL(\mathcal N)$, and $\LL(\mathcal N)$ contains the nonempty relatively open subset $\mathcal U_1$ of $\HH$, whose points are not in $\K_a$.

	So, for every neighborhood $\mathcal N$ of $X_*$ in $\HH$, there is $Y\in\LL(\mathcal N)\setminus\K_a$: $Y$ is the barycenter of a laminate $\nu$ supported in a compact set $K\subset\K_a\cap\mathcal N$. Since $Y\notin\K_a$, $\nu$ is not a Dirac mass; and $Y$ lies in the rank-one convex hull of $K$, since $f(Y)\le\int f\dd\nu\le\max_{K}f$ for every rank-one convex $f$, but not in $K$. The properties (P1) and (P2) of~\cite[\S7]{KMS}, as stated in \S\ref{sec:intro}, refer to neighborhoods of $X_*$ in $\R^{3\times2}$. If $\mathcal N'$ is a neighborhood of $X_*$ in $\R^{3\times2}$, then $\mathcal N=\mathcal N'\cap\HH$ is a neighborhood of $X_*$ in $\HH$, and $\K_a\cap\mathcal N'=\K_a\cap\mathcal N$ since $\K_a\subset\HH$. Applied to this $\mathcal N$, the above gives a compact set $K\subset\K_a\cap\mathcal N'$ that differs from its rank-one convex hull, and a laminate $\nu$ supported in $K$ that is not a Dirac mass. So (P1) and (P2) fail at $X_*$. So does the original form of (P1) in~\cite[\S7]{KMS}, with $\K_a\cap\overline{\mathcal N'}$ in place of $K$ (for a set that is not compact, \cite[\S2]{KMS} defines the rank-one convex hull as the union of those of its compact subsets): its rank-one convex hull contains that of $K\subset\K_a\cap\overline{\mathcal N'}$, hence contains $Y$, which is not in $\K_a\cap\overline{\mathcal N'}$ (as $Y\notin\K_a$); so $\K_a\cap\overline{\mathcal N'}$ differs from its rank-one convex hull.
\end{proof}

\begin{remark}\label{rmk:K_E}
	Let $a$ be as in \eqref{eq:normal3} and let $M_*\in\K_E$. By Proposition~\ref{prop:inapproxV} and Lemma~\ref{lem:inapproxhull}, for every neighborhood $\mathcal N$ of $M_*$ in $V'$, the set $\mathcal U_1$ in Proposition~\ref{prop:inapproxV} with $\varepsilon>0$ sufficiently small consists of barycenters of laminates supported in the compact set $\K''\subset\K_E\cap\mathcal N$. Since $\mathcal U_1$ is nonempty and relatively open in $V'$, the set of barycenters of laminates supported in compact subsets of $\K_E\cap\mathcal N$ has nonempty interior relative to $V'$.
\end{remark}

\begin{remark}[(P1) and (P2) for $\Delta\equiv0$]\label{rmk:P12}
The properties (P1) and (P2) also fail at $X_*=X(u_*,v_*)$ if $\Delta\equiv0$ near $v_*$. By Lemma~\ref{lem:degenerate}, $a$ is affine or of $\gamma=3$ type near $v_*$.

\emph{The affine case.} Let $a(v)={p_1v+p_0}$ near $v_*$, {with $p_1>0$}. For $\tau\ne0$ close to $0$ let $A_\tau=X(u_*+\sqrt{p_1}\,\tau,\,v_*+\tau)$. By \eqref{eq:intro-Ka}, and as $a(v_*+\tau)=a(v_*)+p_1\tau$ and $F(v_*+\tau)=F(v_*)+a(v_*)\,\tau+\frac12p_1\tau^2$,
\[
A_\tau-X_*=\tau\begin{pmatrix}\sqrt{p_1}\\1\\\sqrt{p_1}\,u_*+a(v_*)+p_1\tau\end{pmatrix}\begin{pmatrix}\sqrt{p_1}&1\end{pmatrix}.
\]
So $A_\tau$ and $X_*$ are rank-one connected. The midpoint of $A_\tau$ and $X_*$ lies in the rank-one convex hull of $\{A_\tau,X_*\}$, and $\frac12\delta_{A_\tau}+\frac12\delta_{X_*}$ is a laminate. As $\tau$ can be arbitrarily small, (P1) and (P2) fail. The midpoint is not in $\K_a$, because its $(3,2)$ entry is larger by $\frac14p_1\tau^2$ than that of the point $X(u,v)$ with the same $(1,2)$ and $(2,2)$ entries; so the original form of (P1) in~\cite[\S7]{KMS} fails too, as at the end of the proof of Theorem~\ref{thm:hulls}.

\emph{The $\gamma=3$ case.} {By Remark~\ref{rem:transfer}, (P1) and (P2) are invariant under the maps of Lemma~\ref{lem:sym}, so we may assume \eqref{eq:normal3}.} First, the map $\mathcal P$ of \eqref{eq:Pmap} maps rank-one segments in $\{M_{11}>0\}$ onto rank-one segments. Indeed, let $r=(r_0,r_1,r_2)\in\R^3$ and $n=(n_1,n_2)\in\R^2$. Let $M$ be the matrix in \eqref{eq:Pmap}, with $z_0>0$ and $z_0+r_0n_1>0$. Inserting $M+\tau\,r\otimes n$ in \eqref{eq:Pmap} gives, for $\tau\in[0,1]$,
\[
\mathcal P(M+\tau\,r\otimes n)-\mathcal P(M)=\frac{\tau}{z_0+\tau r_0n_1}\,\hat r\otimes\hat n,\qquad
\hat r=\frac1{z_0}\begin{pmatrix}z_0r_1-z_1r_0\\-r_0\\z_0r_2-z_2r_0\end{pmatrix},\quad\hat n=(z_0n_2-w_0n_1,\ n_1).
\]
The vectors $\hat r$ and $\hat n$ do not depend on $\tau$, and $\tau/(z_0+\tau r_0n_1)$ is continuous and increasing in $\tau$.

Now let $M_*=X_E(u_*,1/v_*)$, so that $\mathcal P(M_*)=X_*$ by Lemma~\ref{lem:euler}(b), and let $\K''$ and $\mathcal U_1,\mathcal U_2,\dots$ be as in Proposition~\ref{prop:inapproxV} with a small $\varepsilon$. {Let $\varepsilon\le\frac12(M_*)_{11}=\frac1{2v_*}$. Every point of $L_{\ell}(\mathcal U_{j+1})$ lies in the convex hull of $\mathcal U_{j+1}$, hence in the ball $B_\varepsilon(M_*)$, where $M_{11}>0$. So, by the segment property just shown and by induction on $\ell$, $\mathcal P(L_{\ell}(\mathcal U_{j+1}))\subset L_{\ell}(\mathcal P(\mathcal U_{j+1}))$ for every $\ell\ge0$, and $\mathcal P(\mathcal U_j)\subset\mathcal P(\mathcal U_{j+1})^{lc}$. The sets $\mathcal P(\mathcal U_j)$ lie in a fixed ball, as $\mathcal P$ is continuous on the closure of $B_\varepsilon(M_*)$, and $\sup_{M\in\mathcal U_j}\dist(\mathcal P(M),\mathcal P(\K''))\to0$, as $\mathcal P$ is uniformly continuous there. So, by Lemma~\ref{lem:inapproxhull}, for $M\in\mathcal U_1$,} the point $\mathcal P(M)$ is the barycenter of a laminate supported in the compact set $\mathcal P(\K'')$. This set lies in $\K_a$, by Lemma~\ref{lem:euler}(b), and in a small neighborhood of $X_*$. But $\mathcal P(M)\notin\K_a$, by Lemma~\ref{lem:euler}(b), because $M\notin\K_E$. As in the proof of Theorem~\ref{thm:hulls}, (P1) and (P2) fail.
\end{remark}

\section{Consequences}\label{sec:consequences}

\begin{corollary}[Riemann data]\label{cor:riemann}
Let $a\in C^3(I)$ with $a'(v)>0$ for $v\in I$, let $v_*\in I$ be such that every neighborhood of $v_*$ contains some $v$ with $\Delta(v)\ne 0$, and
let $u_*\in\R$ and $\varepsilon>0$. There exist $\bar v\in I$, $U\in\R\setminus\{0\}$ and $\varsigma,\varsigma_0,{\iota}_0>0$ with
$\varsigma_0<\varsigma$ and $|\bar v-v_*|+|U|<\varepsilon$ such that the following holds for the Riemann data
$\U_0=(\bar v,u_*\mp U)$ for $\pm x<0$; the sign of $U$ is that of $a''(\bar v)$. For every $c\in(\varsigma-\varsigma_0,\varsigma+\varsigma_0)$ and every
${\iota}\in[0,{\iota}_0)$ there is a bounded weak solution $\U^{c,{\iota}}=(v,u)$ of the
$p$-system \eqref{eq:intro-system} on $(0,\infty)\times\R$ with
initial data $\U_0$, with values within $\varepsilon$ of $(v_*,u_*)$, equal to $\U_0$ off
${\mathcal S}_c=\{|x|<ct\}$, and with
$(\frac12u^2+F(v))_t-(u\,a(v))_x=-c{\iota}\,(\pi^c_-+\pi^c_+)$, initial term included,
where $\pi^c_\pm$ is the image of $\dd t$ under $t\mapsto(t,\pm ct)$. So all
$\U^{c,{\iota}}$ satisfy the energy inequality, the $\U^{c,0}$ conserve energy, and the
$\U^{c,{\iota}}$ are pairwise distinct. In particular the Riemann problem with data $\U_0$ has
infinitely many solutions that conserve energy.
\end{corollary}

The corollary does not contradict the known uniqueness of rarefaction waves: if $a''$ has one sign on $I$, then a solution of a Riemann problem that consists only of constant states and rarefaction waves is the only bounded weak solution with its data that satisfies the energy inequality. This follows from the relative entropy method with the entropy $\frac12u^2+F(v)$ (see \cite{CF} for the $3\times3$ system of compressible Euler equations; see also \cite{CFL}). The data $\U_0$ have no such solution. To see this, note that in a rarefaction wave $v$ and $u$ are functions of $\xi=x/t$ with $v'\ne0$, $-\xi v'=u'$ and $-\xi u'=a'(v)v'$, so $\xi^2=a'(v)$, hence $2\xi=a''(v)v'$ and $u'=-\xi v'=-2a'(v)/a''(v)$. So, from left to right, $u$ decreases if $a''>0$ and increases if $a''<0$. But $U$ has the sign of $a''$, so the data $\U_0$ do the opposite.

\begin{proof}
\emph{The choice of $v_0$.} We choose $v_0\in I$ with $a''(v_0)\Delta(v_0)\ne0$ and $|v_0-v_*|<\varepsilon/2$. Such a $v_0$ exists: by hypothesis there is $v_1\in I$ with $\Delta(v_1)\ne0$ and $|v_1-v_*|<\varepsilon/2$. If $a''(v_1)=0$, then $a'''(v_1)\ne0$ by \eqref{eq:Delta}, {so $a''(v)\ne0$ and $\Delta(v)\ne0$ for all $v\ne v_1$ close to $v_1$.}
Proposition~\ref{prop:inapprox}(b), with $v_0$ in place of $v_*$ and $\varepsilon/2$ in place of $\varepsilon$, gives $e_1>0$, a compact $\K'\subset\K_a\cap B_{\varepsilon/2}(X(u_*,v_0))$ and an in-approximation $\mathcal U_1,\mathcal U_2,\dots$ of $\K'$ relative to $\HH$ (so $\mathcal U_1$ is relatively open in $\HH$) such that $\mathcal U_1$ contains the point $(e,0,0,u_*,v_0)_a$ of Lemma~\ref{lem:excess} for all $e\in(0,e_1)$.

\emph{The rank-one connections.} For $\bar v\in I$, $U\in\R\setminus\{0\}$ and $c>0$ let $X_\pm=X(u_*\pm U,\bar v)$ and
\begin{equation}\label{eq:Zc}
Z(c)=\begin{pmatrix}a(\bar v)+Uc&u_*\\[1mm]u_*&\bar v+U/c\\[1mm]u_*\big(a(\bar v)+Uc\big)&F(\bar v)+\frac12u_*^2+\frac12U^2+Ua(\bar v)/c\end{pmatrix}.
\end{equation}
By \eqref{eq:intro-Ka},
\begin{equation}\label{eq:ZcXpm}
Z(c)-X_\pm=\begin{pmatrix}Uc&\mp U\\\mp U&U/c\\u_*Uc\mp Ua(\bar v)&\frac{Ua(\bar v)}c\mp u_*U\end{pmatrix}=r_\pm\otimes(\mp c,1),\qquad r_\pm=\frac Uc\begin{pmatrix}\mp c\\1\\a(\bar v)\mp u_*c\end{pmatrix}.
\end{equation}
As $t$ is the first coordinate, $(\mp c,1)$ is normal to the line $x=\pm ct$: $Z(c)$ is rank-one connected to $X_\pm$ across $x=\pm ct$.

\emph{The choice of $\bar v$, $U$ and $\varsigma$.} We will choose these numbers such that $Z(\varsigma)=(e,0,0,u_*,v_0)_a$ with a small $e>0$. Let $b\ne0$ be a real number with the sign of $a''(v_0)$ and with $|b|$ so small that $[v_0-|b|,v_0+|b|]\subset I$, {$a''(v)\ne0$ for $v$ in this interval} and $|b\,\mathsf w(v_0)|\le1$, with $\mathsf w$ as in \eqref{eq:efX}. Put $\bar v=v_0-b$ and
\begin{equation}\label{eq:eU}
e=\frac{\frac12\big(a(v_0)+a(\bar v)\big)b-F(v_0)+F(\bar v)}{1-\frac12b\,\mathsf w(v_0)},\qquad
U^2=b\,\big(a(v_0)-a(\bar v)+\mathsf w(v_0)\,e\big),
\end{equation}
where $U$ has the sign of $b$. We check that $e>0$ and that the second equation has a solution $U\ne0$. {By the error formula of the trapezoid rule, $\frac12\big(a(\bar v)+a(v_0)\big)(v_0-\bar v)-\int_{\bar v}^{v_0}a(v)\dd v=\frac12\int_{\bar v}^{v_0}(v-\bar v)(v_0-v)\,a''(v)\dd v$ (integrate by parts twice), by $F(v_0)-F(\bar v)=\int_{\bar v}^{v_0}a(v)\dd v$ and $v_0-\bar v=b$, and with the substitution $v=\bar v+\vartheta b$, $\vartheta\in[0,1]$ (so $v-\bar v=\vartheta b$, $v_0-v=(1-\vartheta)b$ and $\dd v=b\dd\vartheta$), the numerator of $e$ is
\[\tfrac12\int_{\bar v}^{v_0}(v-\bar v)(v_0-v)\,a''(v)\dd v=\tfrac12\,b^3\int_0^1\vartheta(1-\vartheta)\,a''(\bar v+\vartheta b)\dd\vartheta .\]
As $a''(\bar v+\vartheta b)$ has the sign of $b$ for $\vartheta\in[0,1]$, so has the integral, and the numerator is positive, since $b^3$ has the sign of $b$;} the denominator is at least $\frac12$, as $|b\,\mathsf w(v_0)|\le1$. So $e>0$. As $a'>0$ and $v_0-\bar v=b$, $a(v_0)-a(\bar v)$ has the sign of $b$, and so has $\mathsf w(v_0)=a''(v_0)/(2a'(v_0))$. So the right side of the second equation is positive. Put $\varsigma=U/b>0$.

By \eqref{eq:Zc} with $U/\varsigma=b$ and $U\varsigma=U^2/b$, and by \eqref{eq:eU}, $Z(\varsigma)$ has the $(1,1)$ entry $a(\bar v)+U^2/b=a(v_0)+\mathsf w(v_0)\,e$, the $(1,2)$ entry $u_*$ and the $(2,2)$ entry $\bar v+b=v_0$. By \eqref{eq:Zc}, its $(3,1)$ entry is $u_*$ times its $(1,1)$ entry, so, by \eqref{eq:offset}, its offset is $0$. By the second equation of \eqref{eq:eU}, $\frac12U^2=\frac12b\big(a(v_0)-a(\bar v)\big)+\frac12b\,\mathsf w(v_0)\,e$, and by the first one, $\frac12\big(a(v_0)+a(\bar v)\big)b=F(v_0)-F(\bar v)+e-\frac12b\,\mathsf w(v_0)\,e$. So the $(3,2)$ entry of $Z(\varsigma)$ minus $\frac12u_*^2$ is
\[
F(\bar v)+\tfrac12U^2+b\,a(\bar v)=F(\bar v)+\tfrac12\big(a(v_0)+a(\bar v)\big)b+\tfrac12b\,\mathsf w(v_0)\,e=F(v_0)+e .
\]
So $Z(\varsigma)=(e,0,0,u_*,v_0)_a$, by \eqref{eq:exrest}. As $e\to0$ and $U\to0$ for $b\to0$, we can fix $b$ such that $e<e_1$ and $|b|+|U|<\varepsilon/2-|v_0-v_*|$. Then $Z(\varsigma)\in\mathcal U_1$ and $|\bar v-v_*|+|U|<\varepsilon$, and $U$ has the sign of $a''(\bar v)$. The solutions are built in the wedges ${\mathcal S}_c$ of the statement with $c$ close to $\varsigma$.
As $c\mapsto Z(c)$ is continuous and
$\mathcal U_1$ is relatively open in $\HH$, there are $\varsigma_0\in(0,\varsigma)$ and ${\iota}_0>0$
with
\begin{equation*}
Z_{c,{\iota}}=Z(c)-{\iota} E_{32}\in\mathcal U_1\qquad \text{for }|c-\varsigma|<\varsigma_0,\,0\le{\iota}<{\iota}_0.
\end{equation*}
Fix such $c$ and ${\iota}$, and
write ${\mathcal S}={\mathcal S}_c$ (the wedge) and $Z_{\iota}=Z_{c,{\iota}}$.

For $t>0$ let
\begin{equation*}
	\Gamma_{\iota}(t,x) =
	\begin{cases}
		X_-, & x < -ct, \\
		Z_{\iota}, & (t,x) \in {\mathcal S}, \\
		X_+, & x > ct.
	\end{cases}
\end{equation*}
The trapezoids $\Omega_k={\mathcal S}\cap\{2^k<t<2^{k+1}\}$,
$k\in\mathbb Z$, cover ${\mathcal S}$ up to a null set; on each, Proposition~\ref{prop:existenceVV} with $\mathbb V=\HH$
gives a Lipschitz $\psi^{(k)}$ with $D\psi^{(k)}\in\K'$ a.e.\ and
$\psi^{(k)}(t,x)=Z_{\iota}(t,x)^{\mathsf T}$ on $\partial\Omega_k$. Put
\begin{equation*}
	\phi(t,x) =
	\begin{cases}
		\psi^{(k)}(t,x)-Z_{\iota}(t,x)^{\mathsf T}, & (t,x)\in\overline\Omega_k, \\
		0, & (t,x)\notin {\mathcal S}.
	\end{cases}
\end{equation*}
By Proposition~\ref{prop:existenceVV}, each $\psi^{(k)}-Z_{\iota}(t,x)^{\mathsf T}$, extended by $0$, is
$\beta_\phi$-Lipschitz on $\R^2$ with constant $\beta_\phi=\max_{N\in\K'}|N|+|Z_{\iota}|$. Since it vanishes at $(t,ct)\in\partial\Omega_k$, this gives $|\phi(t,x)|\le \beta_\phi(ct-x)\le2\beta_\phi ct$ on $\overline\Omega_k$, and so $|\phi(t,x)|\le2\beta_\phi c|t|$ on $\R^2$. Hence $\phi$ is continuous on $\R^2$: it is continuous on each of the closed sets $\overline\Omega_k$ and $\R^2\setminus{\mathcal S}$, which are locally finite away from the origin, and the bound gives continuity at the origin. Moreover $\phi=0$ on $\R^2\setminus\bigcup_k\Omega_k$, and $|D\phi|\le \beta_\phi$ a.e.\ in the open set $\bigcup_k\Omega_k$. By Lemma~\ref{lem:affinebd}(a), with $\bigcup_k\Omega_k$ in place of $\Omega$ and $f=\phi$, $\phi$ is $\beta_\phi$-Lipschitz on $\R^2$ and $D\phi=0$ a.e.\ on $\R^2\setminus\bigcup_k\Omega_k$. So $\Gamma=\Gamma_{\iota}+D\phi\in\K_a$ a.e. Let
$\U^{c,{\iota}}=(\Gamma_{22},\Gamma_{12})$. Let $\Gamma_0$ be $\Gamma_{\iota}$ for ${\iota}=0$, so that $\Gamma_0=Z(c)$ in ${\mathcal S}$ and $\Gamma_0=X_\pm$ for $\pm x>ct$. By \eqref{eq:ZcXpm}, $(Z(c)-X_\pm)(t,x)^{\mathsf T}=(x\mp ct)\,r_\pm$, with $r_\pm$ as in \eqref{eq:ZcXpm}; this vanishes on the line $x=\pm ct$. So the piecewise linear map $\Gamma_0(t,x)(t,x)^{\mathsf T}$ is continuous, hence Lipschitz, and $\Gamma_0$ is its gradient a.e.; and $\Gamma_{\iota}=\Gamma_0-{\iota}\mathbf 1_{{\mathcal S}}E_{32}$. As
$E_{32}$ has zero first and second rows, rows~1 and~2 of $\Gamma$ are those of
$D\big(\Gamma_0(t,x)(t,x)^{\mathsf T}+\phi\big)$, so they are gradients of Lipschitz maps with values $x\,(u_*\mp U)$ and
$x\,\bar v$ at $t=0$ for $\pm x<0$; testing with test functions in $C^\infty_c([0,\infty)\times\R)$
gives the $p$-system with data $\U_0$. Row~3 of $\Gamma$ is the gradient of a Lipschitz map
with value $x\,(\frac12(u_*\mp U)^2+F(\bar v))$ at $t=0$ for
$\pm x<0$, minus ${\iota}\mathbf 1_{{\mathcal S}}$ in its second entry. So the energy production
(initial term included) is $-{\iota}\,\partial_t\mathbf 1_{{\mathcal S}}=-c{\iota}(\pi^c_-+\pi^c_+)$.
Row~1 of $\Gamma$ is $(a(v),u)$. On the trapezoid $\Omega_0={\mathcal S}\cap\{1<t<2\}$ (the case $k=0$),
$\Gamma=Z_{\iota}+D\phi=D\psi^{(0)}$ a.e., so $a(v)$ is the $(1,1)$ entry of $D\psi^{(0)}$. Lemma~\ref{lem:affinebd}(b), applied on $\Omega_0$ to $\psi^{(0)}$, which is Lipschitz on $\overline\Omega_0$ and equals $Z_{\iota}(t,x)^{\mathsf T}$ on $\partial\Omega_0$, with $Z_{\iota}$ in place of $X_0$, gives $\int_{\Omega_0}D\psi^{(0)}=|\Omega_0|\,Z_{\iota}$; its $(1,1)$ entry gives
$\int_{\Omega_0}a(v)\dd x\dd t=|\Omega_0|\,(a(\bar v)+Uc)$ (the $(1,1)$ entry of $Z_{\iota}$ is that of $Z(c)$) with $|\Omega_0|=3c$, and as $a(v)=a(\bar v)$ off
${\mathcal S}$,
\begin{equation*}
\int_1^2\!\!\int_\R\big(a(v)-a(\bar v)\big)\dd x\dd t=3Uc^2 .
\end{equation*}
The left side depends only on $v$, and $c\mapsto3Uc^2$ is injective on $(0,\infty)$, so
solutions with different $c$ differ. Solutions with the same $c$ and different ${\iota}$ have
different energy productions $-c{\iota}(\pi^c_-+\pi^c_+)$, so they differ too. Hence the
$\U^{c,{\iota}}$ are pairwise distinct; in particular the $\U^{c,0}$, $c\in(\varsigma-\varsigma_0,\varsigma+\varsigma_0)$,
are infinitely many distinct solutions that conserve energy. The values of $\U^{c,{\iota}}$ are entries of points
of $\K'\subset B_{\varepsilon/2}(X(u_*,v_0))$ in ${\mathcal S}$ and $(\bar v,u_*\mp U)$ off
${\mathcal S}$, so within $\varepsilon$ of $(v_*,u_*)$.
\end{proof}

Krupa~\cite[Thm~1.3]{Kr} resolved his Strong Trace Conjecture~\cite[Conj.~1]{Kr} for one
computer-found law with $p''$ changing sign: some Riemann data have infinitely many
energy-admissible solutions, the self-similar one being unique among solutions with strong
traces. Corollary~\ref{cor:riemann} gives this non-uniqueness whenever every neighborhood of $v_*$ contains some $v$ with $\Delta(v)\ne0$, even among
solutions that conserve energy. Chen, Vasseur and Yu~\cite[\S1.1]{CVY} ask whether a convex entropy restores uniqueness for the
continuous solutions of the systems that they treat, which do not include the $p$-system; that question remains open. Corollary~\ref{cor:riemann} shows that, for bounded solutions of the $p$-system, the mechanical energy does
not, even if it is conserved.

Let $(\eta_L,q_L)=(uv,\frac12u^2+va(v)-F(v))$ be the dual entropy and entropy flux pair of DiPerna \cite{DiP85}, and let $\mu_L=(uv)_t-\big(\frac12u^2+va(v)-F(v)\big)_x$ be its entropy production. Smooth solutions of the $p$-system \eqref{eq:intro-system} satisfy the additional entropy equality $\mu_L=0$. Corollary~\ref{cor:muL} below shows that the convex integration solutions of Theorem~\ref{thm:main}(a) do not satisfy this equality when $a''(v_*)\ne0$ and $\varepsilon\le\varepsilon_1$, with $\varepsilon_1$ given by Corollary~\ref{cor:muL}.

The proof uses a theorem of DiPerna \cite[Thm~9.1]{DiP85}. For $(u,v)\in\R\times I$ let
\begin{equation}\label{eq:fourpairs}
\begin{gathered}
(\eta_1,q_1)=(u,a(v)),\qquad (\eta_2,q_2)=(v,u),\\
(\eta_3,q_3)=\Big(\frac12u^2+F(v),ua(v)\Big),\qquad (\eta_4,q_4)=(\eta_L,q_L),
\end{gathered}
\end{equation}
so that the rows of $X(u,v)$ are $(q_i,\eta_i)$, $i=1,2,3$ (see \eqref{eq:intro-Ka}). For a probability measure $\nu$ on $\R\times I$ with compact support and a continuous function $g(u,v)$ write $\langle g\rangle_\nu=\int g\dd\nu$. Tartar's commutation relations {\cite{Ta79}} for the pairs \eqref{eq:fourpairs} are
\begin{equation}\label{eq:tartarcomm}
\langle\eta_iq_k-\eta_kq_i\rangle_\nu=\langle\eta_i\rangle_\nu\langle q_k\rangle_\nu-\langle\eta_k\rangle_\nu\langle q_i\rangle_\nu,\qquad 1\le i<k\le4.
\end{equation}

These are the relations (9.6) of \cite[Thm~9.1]{DiP85}: the pairs \eqref{eq:fourpairs} are the mass, momentum, mechanical energy and dual pairs of DiPerna's augmented system of Lagrangian elasticity. By \cite[Thm~9.1]{DiP85}, if $a'>0$ and $a''\ne0$, then every probability measure that satisfies \eqref{eq:tartarcomm} and whose support has sufficiently small diameter is a Dirac mass. We use it in the following form.

\begin{lemma}[DiPerna]\label{lem:dirac}
Let $a\in C^3(I)$ with $a'(v)>0$ for $v\in I$, and let $J_2\subset I$ be a compact interval with $a''(v)\ne0$ for $v\in J_2$. There is $d_0>0$ such that every probability measure $\nu$ on $\R\times J_2$ whose support has diameter less than $d_0$ and that satisfies \eqref{eq:tartarcomm} is a Dirac mass.
\end{lemma}

\begin{proof}
This is \cite[Thm~9.1]{DiP85}, with a threshold $d_0$ that does not depend on the centre of mass of $\nu$. To see this, we give the argument of \cite[\S9]{DiP85} in a condensed form. Let $\nu$ be a probability measure on $\R\times J_2$ that satisfies \eqref{eq:tartarcomm} and whose support has diameter $d\le1$, let $(\bar u,\bar v)$ be its centre of mass, and write $\langle\cdot\rangle$ for $\langle\cdot\rangle_\nu$. As $J_2$ is an interval, $\bar v\in J_2$. For $1\le i<k\le4$ let
\[
R_{ik}=\langle\eta_iq_k-\eta_kq_i\rangle-\langle\eta_i\rangle\langle q_k\rangle+\langle\eta_k\rangle\langle q_i\rangle
\]
be the difference of the two sides of \eqref{eq:tartarcomm}. It is bilinear and alternating in the two pairs, and it vanishes if one of the pairs is constant. If we replace $u$, $v$, $a(v)$ and $F(v)$ by $u-\bar u$, $v-\bar v$, $a(v)-a(\bar v)$ and $F(v)-F(\bar v)-a(\bar v)(v-\bar v)$, each of the pairs \eqref{eq:fourpairs} changes by a linear combination of $(\eta_1,q_1)$, $(\eta_2,q_2)$ and a constant pair. So the relations $R_{ik}=0$ remain true, and we may assume that $\bar u=\bar v=0$ and $a(0)=F(0)=0$; then $|u|,|v|\le d$ on the support of $\nu$.

Let $\alpha=a'(0)>0$, $\beta=a''(0)\ne0$ and $M=\langle u^4\rangle+\langle v^4\rangle$. By Taylor's formula, $a(v)=\alpha v+\frac12\beta v^2+O(|v|^3)$ and $F(v)=\frac12\alpha v^2+\frac16\beta v^3+O(v^4)$; here and below, the constants in $O$ depend only on the maxima of $a'$, $|a''|$, $|a'''|$, $1/a'$ and $1/|a''|$ on $J_2$ for the original $a$, and not on $(\bar u,\bar v)$. By H\"older's inequality, a moment of order at least five, or a product of two moments of total order at least five, is $O(dM)$. We insert the two expansions in \eqref{eq:fourpairs} and use $\langle u\rangle=\langle v\rangle=0$:
\[
\begin{aligned}
R_{12}&=\langle u^2\rangle-\alpha\langle v^2\rangle+O(\langle|v|^3\rangle),\\
R_{24}&=-\tfrac12\langle u^2v\rangle+\tfrac12\alpha\langle v^3\rangle+\tfrac13\beta\langle v^4\rangle+O(dM),\\
R_{13}&=\tfrac12\alpha\langle u^2v\rangle-\tfrac12\alpha^2\langle v^3\rangle+\tfrac14\beta\langle u^2v^2\rangle-\tfrac5{12}\alpha\beta\langle v^4\rangle+\tfrac14\beta\langle v^2\rangle\big(\langle u^2\rangle+\alpha\langle v^2\rangle\big)+O(dM),\\
R_{34}&=\tfrac14\big\langle(u^2-\alpha v^2)^2\big\rangle-\tfrac14\big(\langle u^2\rangle+\alpha\langle v^2\rangle\big)^2+\alpha\langle uv\rangle^2+O(dM).
\end{aligned}
\]
In $\alpha R_{24}+R_{13}$ the moments of order three cancel, and
\[
4R_{34}+\frac{8\alpha}\beta\big(\alpha R_{24}+R_{13}\big)+\big(\langle u^2\rangle+\alpha\langle v^2\rangle\big)R_{12}=\langle u^4\rangle+\tfrac13\alpha^2\langle v^4\rangle+4\alpha\langle uv\rangle^2+O(dM).
\]
The left side is $0$. As $\alpha\ge\min_{J_2}a'>0$, this gives $M\le C'dM$ with a constant $C'$ that depends only on $a$ and $J_2$. So $M=0$ if $d<d_0=\min\{1,1/(2C')\}$, that is, $\nu$ is a Dirac mass.
\end{proof}

\begin{corollary}[additional entropy condition]\label{cor:muL}
Let $a\in C^3(I)$ with $a'(v)>0$ for $v\in I$, let $u_*\in\R$ and $v_*\in I$ with $a''(v_*)\ne0$, and put
$X_*=X(u_*,v_*)$. There exists
$\varepsilon_1>0$ such that if $\Omega$ is nonempty, bounded and open, $X_0\in\R^{3\times2}$, $\psi:\overline\Omega\to\R^3$ is Lipschitz,
$D\psi\in\K_a\cap B_{\varepsilon_1}(X_*)$ a.e., $\psi=X_0(t,x)^{\mathsf T}$ on $\partial\Omega$ and
$X_0\notin\K_a$ (e.g.\ in Theorem~\ref{thm:main}(a) with $\varepsilon\le\varepsilon_1$), then $u=(D\psi)_{12}$ and $v=(D\psi)_{22}$ satisfy $\mu_L\ne0$ in $\mathcal D'(\Omega)$.
\end{corollary}

\begin{proof}
	\emph{The choice of $\varepsilon_1$.} As {the function $a''(v)$} is continuous and $a''(v_*)\ne0$, choose $\varepsilon_2>0$ with $J_2=[v_*-\varepsilon_2,v_*+\varepsilon_2]\subset I$ and {$a''(v)\ne0$ for $v\in J_2$}. Let $d_0$ be the number of Lemma~\ref{lem:dirac} for this $J_2$, and put $\varepsilon_1=\min\{\varepsilon_2,d_0/3\}$.

	\emph{The measure.} Let $\Omega$, $X_0$ and $\psi$ be as in the statement, and let $\nu_{uv}$ be the image of $\mathcal L^2\llcorner\Omega/|\Omega|$ under $(t,x)\mapsto(u(t,x),v(t,x))$, so that
	\begin{equation*}
	\langle g\rangle_{\nu_{uv}}=\frac1{|\Omega|}\int_\Omega g(u(t,x),v(t,x))\dd t\dd x .
	\end{equation*}
	Since $D\psi\in\K_a$ a.e., $D\psi=X(u,v)$ a.e.; {so the rows of $D\psi$ are} $D\psi_i=(q_i,\eta_i)$, $i=1,2,3$, evaluated at $(u,v)$. Since $|D\psi-X_*|<\varepsilon_1$ a.e.\ and $(u-u_*)^2+(v-v_*)^2\le|D\psi-X_*|^2$, $\nu_{uv}$ is supported in $\overline B_{\varepsilon_1}((u_*,v_*))\subset\overline B_{\varepsilon_2}((u_*,v_*))$, and its support has diameter at most $2\varepsilon_1<d_0$. By Lemma~\ref{lem:affinebd}(b), $\int_\Omega D\psi=|\Omega|X_0$, that is,
	\begin{equation*}
	(X_0)_i=(\langle q_i\rangle_{\nu_{uv}},\langle\eta_i\rangle_{\nu_{uv}}),\qquad i=1,2,3.
	\end{equation*}

	\emph{The commutation relations.} Suppose that $\mu_L=0$, and let $1\le i\le3$ and $i<k\le4$. Then $\partial_t\eta_k-\partial_xq_k=0$ in $\mathcal D'(\Omega)$: for $k\le3$, $(q_k,\eta_k)=(\partial_t\psi_k,\partial_x\psi_k)$ a.e., and $\partial_t\partial_x\psi_k-\partial_x\partial_t\psi_k=0$ in $\mathcal D'(\Omega)$; for $k=4$, $\partial_t\eta_4-\partial_xq_4=\mu_L=0$. The function $f_i$, $f_i(t,x)=\psi_i(t,x)-(X_0)_i(t,x)^{\mathsf T}$, is Lipschitz, vanishes on $\partial\Omega$ and satisfies, a.e.\ in $\Omega$,
	\begin{equation}\label{eq:partial_f}
	\partial_tf_i=q_i-\langle q_i\rangle_{\nu_{uv}},
	\qquad
	\partial_xf_i=\eta_i-\langle\eta_i\rangle_{\nu_{uv}};
	\end{equation}
	testing $\partial_t\eta_k-\partial_xq_k=0$ with $\operatorname{sign}f_i\,(|f_i|-\tau)_+$ and letting $\tau\downarrow0$ gives
	\begin{equation}\label{eq:testingL}
	\int_\Omega\bigl(\eta_{k}\,\partial_tf_i-q_{k}\,\partial_xf_i\bigr)=0 .
	\end{equation}
	Indeed, the truncated test functions are Lipschitz and compactly supported in $\Omega$, so they are admissible by smooth approximation, as $q_k,\eta_k$ are bounded; their gradients converge a.e.\ to $Df_i$, since $Df_i=0$ a.e.\ on $\{f_i=0\}$, and the limit follows by dominated convergence. Dividing \eqref{eq:testingL} by $|\Omega|$ and substituting \eqref{eq:partial_f}, we obtain
	\begin{equation*}
	\langle\eta_kq_i-q_k\eta_i\rangle_{\nu_{uv}}=\langle\eta_k\rangle_{\nu_{uv}}\langle q_i\rangle_{\nu_{uv}}-\langle q_k\rangle_{\nu_{uv}}\langle\eta_i\rangle_{\nu_{uv}},
	\end{equation*}
	which is \eqref{eq:tartarcomm} for $\nu=\nu_{uv}$ and the pair $(i,k)$, multiplied by $-1$.

	\emph{Conclusion.} So $\nu_{uv}$ satisfies \eqref{eq:tartarcomm} for all $1\le i<k\le4$, and by the choice of $\varepsilon_1$ it is a Dirac mass, at some point $(u_1,v_1)$. Then $(u,v)=(u_1,v_1)$ a.e.\ in $\Omega$, so $D\psi=X(u_1,v_1)$ a.e., and $X_0=|\Omega|^{-1}\int_\Omega D\psi=X(u_1,v_1)\in\K_a$, a contradiction.
\end{proof}

\begin{remark}[no BV]\label{rem:noBV}
Let $a''(v_*)\ne0$ and let $\psi$ be a solution of Theorem~\ref{thm:main}(a) with $\varepsilon\le\varepsilon_1$, with $\varepsilon_1$ as chosen in the proof of Corollary~\ref{cor:muL}, so that $a''\ne0$ on the range of $(D\psi)_{22}$. We claim that its state $(u,v)=\big((D\psi)_{12},(D\psi)_{22}\big)$ is not in $\mathrm{BV}_{\mathrm{loc}}(\Omega)$. To see this, suppose that it is.  For bounded $(u,v)\in \mathrm{BV}_{\mathrm{loc}}$, Vol'pert's chain rule~\cite[Thm~3.96]{AFP} and the equations \eqref{eq:psystem} put every entropy production on the jump set.  At a jump the one-sided limits of $D\psi$ are rank-one connected elements of $\K_a$, and these do not exist where {$a''(v)$} has one sign (\cite[Prop.~4]{LP20} for {$a''(v)>0$}; the case $a''(v)<0$ follows with the map $N\mapsto\Phi N$ of Lemma~\ref{lem:sym}(b), which preserves the rank, maps $\K_a$ onto $\K_{\hat a}$ and has $\hat a''(y)=-a''(-y)$).  So every entropy production would vanish; in particular the entropy production $\mu_L$ of the dual pair $(\eta_L,q_L)$ would vanish, which Corollary~\ref{cor:muL} excludes. This proves the claim. We also claim that $\partial_tu$ and $\partial_xu$ are not both bounded from one side in $\mathcal D'(\Omega)$. To see this, note that a distribution with a sign is a locally finite measure.  So if $\partial_tu$ and $\partial_xu$ are each bounded from one side in $\mathcal D'(\Omega)$, then $\partial_xu$ and $\partial_xa(v)=\partial_tu$ are locally finite measures.  Since, for some $\lambda_0>0$, $a'\ge\lambda_0$ on an interval that contains the range of $v$, on almost every line in the $x$-direction the variation of $v$ is at most $1/\lambda_0$ times that of $a(v)$ (chain rule in one variable), so by slicing~\cite[Thm~3.103]{AFP} also $\partial_xv$ is a locally finite measure; so is $\partial_tv=\partial_xu$, and $(u,v)\in \mathrm{BV}_{\mathrm{loc}}$.  The same holds if the $x$-derivatives of both Riemann invariants $u\pm\int\sqrt{a'}\dd v$ are bounded from one side.  So, in each of these two pairs of derivatives, at least one is bounded neither from below nor from above in $\mathcal D'(\Omega)$.
\end{remark}

\end{document}